\documentclass[11pt,leqno]{amsart}
\usepackage{amsmath,amssymb,amsthm,mathtools,mathrsfs}
\usepackage[colorlinks=true,linkcolor=black,citecolor=black,urlcolor=black]{hyperref}
\numberwithin{equation}{section}
\allowdisplaybreaks[1]
\newcommand{\step}[1]{\par\smallskip\noindent\textit{#1.}\enspace}
\newcommand{\PP}{\mathbb P}
\newcommand{\QQ}{\mathbb Q}
\newcommand{\HH}{\mathcal H}
\newcommand{\ee}{\mathbf{e}}
\newcommand{\Div}{\operatorname{div}}
\newtheorem{theorem}{Theorem}[section]
\newtheorem{definition}[theorem]{Definition}
\newtheorem{lemma}[theorem]{Lemma}
\newtheorem{proposition}[theorem]{Proposition}
\newtheorem{corol}[theorem]{Corollary}
\theoremstyle{definition}
\newtheorem{example}[theorem]{Example}
\ifdefined\pdfgentounicode \input{glyphtounicode.tex}\pdfgentounicode=1\fi
\hypersetup{pdftitle={Axisymmetric stability of static helical magnetic fields and nonlinear growth from a localized twist},
 pdfauthor={Wenpei Wu},
 pdfkeywords={Ideal incompressible magnetohydrodynamics, helical magnetic fields, axisymmetric stability, instability index, weak axial field limit, nonlinear instability, localized angular twist}}
\begin{document}
\title[Static magnetic fields in a cylinder]{Axisymmetric stability of static helical magnetic fields and nonlinear growth from a localized twist}

\author{Wenpei Wu}
\address{
School of Mathematics and Computational Science, Xiangtan University, 411105, Xiangtan, Hunan, P. R. China}
\email{wenpeiwu16@163.com}

\date{}

\begin{abstract}
We consider axisymmetric perturbations of a static helical magnetic field in an axially periodic cylinder. For the ideal incompressible magnetohydrodynamic equations, we determine the instability index and the critical axial field amplitude by a family of radial quadratic forms. At a positive critical amplitude, some solutions of the linearized equations grow linearly in time. For smooth profiles with nonzero axial field amplitude below the threshold, a localized angular twist can select any direction in the space of fastest-growing displacements. The twist can be supported in any open patch of the meridional~$(r,z)$-domain that meets the set where the azimuthal field is nonzero. With the fluid initially at rest, the particles in a fixed set of positive volume move radially outward by at least a fixed positive distance in a time logarithmic in the inverse perturbation size. Given any nonempty open observation region in the meridional domain, even one disjoint from the twist patch, we can choose the direction so that the~$(r,z)$-coordinates of these particles stay in that region throughout this time. As the axial field tends to zero, the maximal growth rate may have a positive limit even when the rate at each fixed nonzero axial frequency tends to zero. For a constant nonzero azimuthal field on a bounded annulus, we compute the first correction to the maximal squared rate and prove exponential concentration of the fastest displacements near the inner~wall. Above the threshold, we prove conditional nonlinear stability under an energy inequality and finitely many conservation laws. At a finite outer wall the initial and equilibrium axial fluxes may differ.
\end{abstract}
\maketitle

\section{Introduction}
Consider the ideal incompressible magnetohydrodynamic (MHD) system
\begin{equation}\label{EPM}
\begin{cases}
 \partial_t v+v\cdot\nabla v+\nabla p=H\cdot\nabla H\,,\\
 \partial_t H+v\cdot\nabla H=H\cdot\nabla v\,,\\
 \Div v=\Div H=0\,,
\end{cases}
\end{equation}
where~$v$, $H$, and~$p$ are the velocity, the magnetic field in Alfv\'en units, and the total pressure, respectively. The unknowns depend on time~$t$ and position~$x=(x_1,x_2,z)$, and~$\nabla$ denotes the spatial gradient.
We write~$x_h=(x_1,x_2)=r(\cos\theta,\sin\theta)$, where~$r=|x_h|$. The axial coordinate~$z$ is periodic on~$\mathbb T_{2\pi}=\mathbb R/(2\pi\mathbb Z)$. For~$0\le R_1<R_2\le\infty$ set
\begin{equation*}
 \Omega=
 \begin{cases}
   \{x_h\in\mathbb R^2:r<R_2\}\times\mathbb T_{2\pi},&\quad\text{if }R_1=0\,,\\
   \{x_h\in\mathbb R^2:R_1<r<R_2\}\times\mathbb T_{2\pi},&\quad\text{if }R_1>0\,.
 \end{cases}
\end{equation*}
At each wall of positive finite radius, we impose~$v\cdot n=H\cdot n=0$, where~$n$ is the outward unit normal. The subscripts~$r,\theta,z$ denote components in the cylindrical frame~$(\ee_r,\ee_\theta,\ee_z)$. We consider axisymmetric solutions, for which these components are independent of~$\theta$. For a radial function on~$I=(R_1,R_2)$, a prime denotes differentiation with respect to~$r$.

Let~$\eta,\epsilon$ be real constants with~$\eta\ne0$. For radial profiles~$h,b$ with~$0<c\le b\le C$, we set~$q=\eta h$ and~$a=\epsilon b$. We study the stability of the static equilibrium
\begin{equation}\label{steady1}
\begin{cases}
 v_0=0\,,\\
 H_0=q(r)\ee_\theta+a(r)\ee_z\,,\\
 \displaystyle p_0'=-\frac{q^2}{r}\,.
\end{cases}
\end{equation}
The azimuthal component~$q$ may change sign. We assume~$\epsilon\ne0$ unless we take a limit or compare with a purely toroidal field.

Let~$u=v$, $B=H-H_0$, and~$W=p-p_0$. We write~$U=(u,B)$ and~$dx=r\,dr\,d\theta\,dz$. In each result we specify the space for the initial perturbation~$U(0)$.
For perturbations in physical variables we require~\mbox{$u,B\in L^2(\Omega)^3$}, even when the equilibrium has infinite energy. In Theorem~\ref{linearstability} we also consider the completion in magnetic potential variables.
We call an~$L^2$ field solenoidal and tangent if it is orthogonal to the gradients of all smooth periodic test functions of bounded radial support, including those whose support meets a wall. Let~$\PP$ be the~$L^2$ orthogonal projection onto these fields and~\mbox{$\QQ=\mathrm{Id}-\PP$} the projection onto gradients. Both projections preserve axisymmetry.

The axial current is~$j_z=(rq)'/r$. We write~$\omega_B=q/r$ and define
\begin{equation}\label{eq:drives}
 K_B=\omega_B^2=\left(\frac{q}{r}\right)^2,\qquad A_B=rK_B',\qquad
 G=A_B+4K_B=\frac{(r^2q^2)'}{r^3}=2\frac{q}{r}j_z\,.
\end{equation}
We call~$0$ and~$\infty$ singular ends when present. For the linear theory in magnetic potential variables, we assume that~$q,b\in C^1(I)$ have bounded first derivatives near each positive finite wall and satisfy
\begin{equation}\label{eq:weakends}
 0<c\le b\le C,\qquad \sup_I(|q|+r|b'|)<\infty,\qquad
 r^2G(r)\longrightarrow0\quad\text{at each singular end}\,.
\end{equation}
For instance, at zero it suffices that~$q=O(r^{\beta/2})$, $(r^2q^2)'=O(r^{1+\beta})$, and~$b'=O(r^{\beta-1})$ with~$\beta>0$. At infinity the corresponding bounds are $O(r^{-\alpha})$, $O(r^{1-2\alpha})$, and~$O(r^{-1-2\alpha})$ with~$\alpha>0$. The estimate for~$(r^2q^2)'$ follows as well from~$q=O(r^{-\alpha})$ and~\mbox{$(r^3q^2)'=O(r^{1-2\alpha})$} since~$(r^2q^2)'=(r^3q^2)'/r-rq^2$.

Under these assumptions, the equilibrium~\eqref{steady1} solves~\eqref{EPM} classically on~$I$. If~$R_1=0$, it also solves the equations distributionally across the axis, even if~$b$ has no limit there. Indeed~$H_0$ is bounded and~$|p_0(\rho)|\le C(1+|\log\rho|)$. If we exclude~$r<\rho$, the magnetic boundary term vanishes since~$H_0\cdot\ee_r=0$, and the pressure term is~$O(\rho(1+|\log\rho|))$ for each fixed test.

For a purely toroidal field,~$A_B$ governs exponential growth of axisymmetric modes. For axial wave number~$k$ with~$ka\ne0$, the axial field resists bending. The coupling of radial and angular displacements is proportional to~$kaq/r$ and vanishes where~$q=0$. Minimizing the energy in~\eqref{eq:dwave} over the angular displacement gives~$G=A_B+4K_B$ in~\eqref{eq:radforms}.

\subsection{Previous work}
Bernstein, Frieman, Kruskal, and Kulsrud~\cite{BFKK} developed the energy principle for static equilibria. Newcomb~\cite{Newcomb} applied a variational approach to radial perturbations of a diffuse linear pinch. Meir~\cite{MR1216012} studied stationary incompressible MHD with mixed boundary conditions, and Tasso and Throumoulopoulos~\cite{TT1988} studied axisymmetric equilibria with incompressible flows.

Michael~\cite{Michael} and Howard and Gupta~\cite{HG} studied the stability of rotating conducting fluids. Under the hypotheses of Theorem~\ref{thm:weaklimit},~\eqref{eq:fixedlimit} shows that~$A_B\le0$ excludes exponentially growing axisymmetric modes for a purely toroidal field. Tayler~\cite{Tayler} and Bonanno and Urpin~\cite{BU3D} studied nonaxisymmetric instabilities of magnetic fields.

For a uniform purely axial field, the two Alfv\'en waves propagate in opposite directions along the field. He, Xu, and Yu~\cite{HXY2018} used localization to prove global small-data estimates in the whole space. Axial periodicity allows the two families to meet repeatedly. For a varying axial field, Vladimirov, Moffatt, and Ilin~\cite[Example~3.1]{VMI} gave a sufficient condition for stability which, in the rest frame at zero flow, requires~$(b'/r)'/(rb)\ge0$. If~$q=0$, we obtain a positive definite form in~\eqref{eq:square} for any axial profile satisfying the assumptions of Theorem~\ref{linearstability}.

For helical fields, the pointwise criterion in~\cite{VMI} involves the potential~$\mathfrak F$ in~\eqref{defn-F-r}. After Example~\ref{ex:disk} we compare this criterion with the threshold at the first nonzero axial frequency. Bonanno and Urpin~\cite{BU} derived the radial equation for growing modes. We recover their equation in~\eqref{eq:pencil} and use the magnetic potential to count unstable directions and maximize the growth rate over axial frequencies. After proving Theorem~\ref{thm:weaklimit}, we compare the resulting limit with the local analysis of Begelman~\cite{Begelman}. For compressible plasma columns with a moving plasma--vacuum interface, Bian, Guo, and Tice~\cite{BGT} studied the inviscid~$Z$-pinch instability, and Bian~\cite{BianNL} studied nonlinear instability. Here we consider fixed walls.

For a rotating flow~$r\omega(r)\ee_\theta$, the Rayleigh discriminant is~$(r^4\omega^2)'/r^3$~\cite{Rayleigh1917,Synge1933}. A weak vertical magnetic field brings the derivative of~$\omega^2$ into the stability criterion~\cite{BH1991,BH1998,CS1960Couette,VEP1959}. Lin, Wang, and Wu~\cite{LWWrot} studied the linear and nonlinear stability of this flow in a vertical field~$\epsilon b(r)\ee_z$. For the same axial field on a bounded annulus, the rotating and static problems have the same bending energy. Their respective coefficients at marginal stability are~$-r(\omega^2)'$ and~$G$. When these coefficients agree, the two problems have the same threshold, although their growth rates may differ. When~$q$ is constant and~$\omega=-q/r$, exchanging the azimuthal components of the velocity and magnetic perturbations gives an exact linear correspondence. We derive it in~\eqref{eq:exchange} and explain why it fails at quadratic order.

A volume-preserving displacement produces an isomagnetic perturbation in the sense of~\cite{Moffatt}. On axisymmetric solid tori with analytic boundary, a locally generic set of braided fields cannot relax topologically to smooth magnetohydrostatic equilibria~\cite{EPS}. Abe~\cite{Abe} proved orbital stability of a nonlinear force-free traveling wave in~$\mathbb R^3$. For axisymmetric data, he required small initial $L^2$ distances of the velocity from the constant axial flow and of the magnetic field from the orbit of axial translates, and a small generalized magnetic helicity difference. Each such datum admits a weak ideal limit of axisymmetric Leray--Hopf solutions that stays close to the orbit for almost every time. Theorem~\ref{nonlinearstable} controls the distance to the fixed equilibrium~\eqref{steady1} for every weak solution satisfying its hypotheses.

We address four questions for the equilibrium~\eqref{steady1}. What is the critical axial field amplitude for exponential growth, and how do solutions behave at equality? As the axial field tends to zero, which frequencies grow fastest and where do the corresponding displacements concentrate?

The other two questions concern the nonlinear evolution. Suppose that the fluid is initially at rest and we rotate each circular ring through an angle depending on its radius and height. Transporting the magnetic field by this map changes only its azimuthal component. Can a twist confined to a small region produce radial motion in a prescribed region disjoint from it? Above the threshold, how can we control the axial mean, which is stationary under the linearized evolution?

\subsection{Main results}
To express the instability index in terms of radial quadratic forms, we normalize the magnetic flux potential~$\psi$ at the inner end and use Fourier series in~$z$. For an axisymmetric scalar~$f$ and~$k\in\mathbb Z$, we set
\begin{equation*}
 \psi(r,z)=-\int_{R_1}^r sH_z(s,z)\,ds,\qquad
 \widehat f_k(r)=\frac1{2\pi}\int_0^{2\pi}f(r,z)e^{-ikz}\,dz\,.
\end{equation*}
Here~$\widehat f_k$ is the Fourier coefficient of~$f$ and~$\widehat f_0$ is its axial mean. We expand \mbox{vector fields} componentwise in the cylindrical frame. Replacing~$H_z$ by~$a$ defines~$\psi_0$. We recover the poloidal field~$H_r\ee_r+H_z\ee_z$ from solenoidality, using tangency at the inner wall or finite energy near the axis. This gives
\begin{equation}\label{eq:gauge}
 \psi(R_1,z)=0,\qquad
 H_r=\frac{\partial_z\psi}{r},\qquad H_z=-\frac{\partial_r\psi}{r}\,.
\end{equation}
Put~$\varphi=\psi-\psi_0$. In particular, $rB_r=\partial_z\varphi$ and~$\widehat B_{r,k}=ik\widehat\varphi_k/r$. We use the spaces
\begin{align*}
 H^1_{mag}&=\{\varphi(r,z):\varphi(R_1,z)=0,\quad
      \|\varphi\|_{H^1_{mag}}^2=\textstyle\int_\Omega|\nabla\varphi|^2/r^2\,dx<\infty\}\,,\\
 Z&=\{\varphi\in H^1_{mag}:\varphi(R_2,z)=0\ \text{if }R_2<\infty\},\qquad
 \|\varphi\|_Z=\|\varphi\|_{H^1_{mag}}\,.
\end{align*}
Thus~$\|\varphi\|_{H^1_{mag}}=\|(B_r,B_z)\|_{L^2}$. If~$R_2<\infty$, the axial flux through a cross section is~$2\pi\int_I H_z r\,dr=-2\pi\psi(R_2,z)$. For the potential~$\varphi$ of such a perturbation, we have~$\varphi\in Z$ if and only if~$H$ and~$H_0$ have the same axial flux. When~$R_2=\infty$, we impose no condition on the outer trace.

Let~$H^r_{mag}$ be the space of radial functions~$g$ with zero traces at the finite ends and
\begin{equation*}
 \|g\|_{H^r_{mag}}^2=\int_I(|g'|^2+|g|^2)\,\frac{dr}{r}<\infty\,.
\end{equation*}
The superscript~$r$ indicates the radial variable. For~$k\ne0$, the mode~$g(r)e^{ikz}$ lies in~$Z$ precisely when~$g\in H^r_{mag}$. For~$k=0$ we use the radial subspace of~$Z$ with squared norm~$\int_I|g'|^2\,dr/r$, omitting the factor~$4\pi^2$ from integration in~$\theta,z$. For each integer~$k\ge0$ we define the bending energy~$D_k$, the current term~$M$, and the quadratic form~$Q_k$ on the corresponding space by
\begin{equation}\label{eq:radforms}
 D_k(g)=\int_I b^2(|g'|^2+k^2|g|^2)\,\frac{dr}{r},\qquad
 M(g)=\int_I G|g|^2\,\frac{dr}{r},\qquad Q_k=\epsilon^2D_k-M\,.
\end{equation}
Since~$0<c\le b\le C$, the form~$D_k$ is equivalent to the one with~$b=1$, uniformly in~$k$. For the perturbation induced by a displacement~$\xi$ on a nonzero mode, we have~\mbox{$g=r\xi_r=\widehat\varphi_k/a$} by~\eqref{eq:correspond}. For fixed~$q,b$ we define the critical amplitude~$\epsilon_{\min}$ by
\begin{equation}\label{eq:dispthreshold}
 \epsilon_{\min}^2=\max\left\{0,\ \sup_{0\ne g\in H^r_{mag}}
             \frac{M(g)}{D_1(g)}\right\},\qquad \epsilon_{\min}\ge0\,.
\end{equation}
For a quadratic form, we denote by~$n^-$ the maximal dimension of a strictly negative subspace and by~$\ker$ the kernel of the polarized form. We use the same notation for a positive definite form and its induced inner product. We count complex dimensions on each mode and real dimensions for physical fields.

Let~$\mathcal Y$ be the real space of axisymmetric solenoidal tangent~$L^2$ fields. We set~$X=Z\times L^2(\Omega)$ with axisymmetric scalar entries and~$\mathbf X=X\times\mathcal Y$. We introduce the shifted azimuthal component~$\zeta$ and write the magnetic and velocity variables as~$u_1$ and~$u_2$, respectively, where
\begin{equation}\label{u1u2}
 \zeta=B_\theta+\frac{q+rq'}{ar^2}\varphi,\qquad
 u_1=(\varphi,\zeta),\qquad u_2=u\,.
\end{equation}
In forming the completion in~$\mathbf X$, we start with smooth~$\varphi,B_\theta,u$ compactly supported in~$r\in I$, with~$u$ solenoidal. We recover the poloidal perturbation from~$\varphi$ by~\eqref{eq:gauge}. Compact radial support of~$B$ alone would allow a nonzero constant tail in~$\varphi$.

We define the scalar energy operator~$L:Z\to Z^*$ by polarizing the quadratic form
\begin{equation*}
 \langle L\varphi,\varphi\rangle
 =\int_\Omega\left(a^2|\nabla(\varphi/a)|^2-G|\varphi/a|^2\right)\frac{dx}{r^2}\,.
\end{equation*}
We identify~$L^2$ and~$\mathcal Y$ with their duals. The magnetic energy block~$\mathbb L:X\to X^*$ and the induction block~$\mathbb B$ act by
\begin{equation*}
 \mathbb L u_1=(L\varphi,\zeta),\qquad
 \mathbb B u=(ar u_r,\,2(q/r)u_r+a\partial_z u_\theta)\,.
\end{equation*}
For the maximal domain of~$\mathbb B$, we first require $u\in\mathcal Y$ and $ar u_r\in Z$. Then $ru_r\in Z$ and $(q/r)u_r\in L^2$ by the multiplier bounds and~\eqref{eq:hardy}. We also require $2(q/r)u_r+a\partial_z u_\theta\in L^2$, with the axial derivative taken in distributions. The adjoint~$\mathbb B'$ is defined on those~$f\in X^*$ for which~$u\mapsto\langle f,\mathbb B u\rangle$ is~$L^2$ bounded on~$D(\mathbb B)$. We define the energy operator~$\mathbf L$ and the skew-adjoint structure operator~$\mathbf J$ by
\begin{equation*}
 \mathbf L(u_1,u)=(\mathbb L u_1,u),\qquad
 \mathbf J(f,u)=(\mathbb B u,-\mathbb B'f)
 \qquad (f,u)\in D(\mathbb B')\times D(\mathbb B)\,.
\end{equation*}
In Sect.~\ref{Linearstability}, we derive the Hamiltonian system~\eqref{hamiltonian-RS} with generator~$\mathbf J\mathbf L$ on~$\mathbf X$. At a singular end, the completion in~$\mathbf X$ may differ from the physical energy space.

\begin{theorem}[Instability index and evolution]\label{linearstability}
Assume that~$q,b\in C^1(I)$ satisfy~\eqref{eq:weakends} and have bounded first derivatives near each positive finite wall. Then~$\mathbf J\mathbf L$, with domain \mbox{$\{(u_1,u)\in\mathbf X:\partial_z(u_1,u)\in\mathbf X\}$}, generates a strongly continuous group~$S_0(t)$ on~$\mathbf X$. The unstable, center, and stable subspaces give a closed invariant splitting
\begin{equation*}
 \mathbf X=E^{\mathrm u}\oplus E^{\mathrm c}\oplus E^{\mathrm s}\,.
\end{equation*}
The spectrum off the imaginary axis consists of real eigenvalues. The positive and negative eigenspaces span $E^{\mathrm u}$ and~$E^{\mathrm s}$, respectively, with
\begin{equation}\label{eq:count}
 \dim E^{\mathrm u}=\dim E^{\mathrm s}=2\sum_{k\ge1} n^-(Q_k)<\infty\,.
\end{equation}
For~$k\ge1$, $n^-(Q_k)$ is nonincreasing in~$k$ and vanishes if~$k^2\ge\sup_I(G/a^2)$. The energy form of~$\mathbf L$ vanishes on each of~$E^{\mathrm u}$ and~$E^{\mathrm s}$ and is nondegenerate on their sum. The space $E^{\mathrm c}$ is the orthogonal complement of this sum with respect to the energy form. If~$E^{\mathrm u}\ne\{0\}$, then for the smallest positive eigenvalue~$\lambda_{\mathrm u}$ we have
\begin{equation}\label{estimate-stable-unstable}
 \max\{\|S_0(t)|_{E^{\mathrm s}}\|,\|S_0(-t)|_{E^{\mathrm u}}\|\}
 \le C e^{-\lambda_{\mathrm u}t}\qquad(t\ge0)\,.
\end{equation}
The center is the invariant direct sum~$E^{\mathrm c}=E^{\mathrm b}\oplus E^J$, where~$E^J$ is the generalized zero eigenspace on the nonzero axial modes. On these subspaces the group satisfies
\begin{equation}\label{eq:center}
 \sup_{t\in\mathbb R}\|S_0(t)|_{E^{\mathrm b}}\|<\infty,\qquad
 S_0(t)|_{E^J}=\mathrm{Id}+t\mathbf J\mathbf L|_{E^J},\qquad
 (\mathbf J\mathbf L)^2|_{E^J}=0\,.
\end{equation}
The space $E^J$ is finite dimensional and vanishes exactly when $\ker Q_k=0$ for every $k\ge1$.

We have~$\epsilon_{\min}>0$ if and only if~$G>0$ somewhere in~$I$. In this case the supremum in~\eqref{eq:dispthreshold} is attained. Exponential growth occurs if and only if~$0<|\epsilon|<\epsilon_{\min}$, or equivalently~$n^-(Q_1)>0$. If~\mbox{$|\epsilon|=\epsilon_{\min}>0$}, some solutions grow linearly in~$|t|$ and none grows exponentially. If~\mbox{$|\epsilon|>\epsilon_{\min}$}, then~$S_0(t)$ is uniformly bounded for~$t\in\mathbb R$.
\end{theorem}

In particular,~$G\le0$ gives bounded evolution for every nonzero axial amplitude. On a disk with~$q\not\equiv0$, $r^2q^2$ increases somewhere, so the threshold is positive. The axial mean is stationary and hence contributes nothing to~\eqref{eq:count}. Its negative and zero directions enter the nonlinear stability estimate.

We next state the corresponding result for the physical perturbation~$U=(u,B)$. The linearization of~\eqref{EPM} at~\eqref{steady1} is~$L_{mhd}U=(FB,Tu)$, where the force and induction operators are given by
\begin{align*}
 FB&=\PP(H_0\cdot\nabla B+B\cdot\nabla H_0)\,,\\*
 Tu&=H_0\cdot\nabla u-u\cdot\nabla H_0\,.
\end{align*}
We derive the cylindrical form~\eqref{linearized-cylindrical-general} in Sect.~\ref{Linearstability} and return to physical fields in Sect.~\ref{sec:physical}.
For~$s\ge0$, let~$H^s$ denote the Sobolev space of order~$s$ on~$\Omega$ unless another domain is indicated. We equip~\mbox{$\HH^s=(\mathcal Y\cap H^s(\Omega)^3)^2$} with the product Sobolev norm.

In the area coordinate~\mbox{$y=r^2/2$}, we set~$y_i=R_i^2/2$ for~$i=1,2$ and~$I_y=(y_1,y_2)$. For~$r>0$, write~$b_0(y)=b(r)$ and~\mbox{$w_0(y)=q(r)/r=\eta h(r)/r$}. In these variables we have
\begin{equation}\label{eq:profiles}
 a(r)=\epsilon b_0(y)=a_0(y),\quad q(r)=r w_0(y),\quad
 H_0=w_0(y)(-x_2,x_1,0)+a_0(y)\ee_z\,.
\end{equation}
Primes and superscripted derivative orders on functions of~$y$ refer to~$y$. We say the profiles are~$C^j$ if~$a_0,w_0$ are~$C^j$ in~$y$ up to every finite end and, when~$R_2=\infty$, there are~$\alpha>0$, $a_\infty\ne0$ and constants~$C_l>0$ such that for large~$y$ and~$0\le l\le j$,
\begin{equation}\label{eq:decay}
 |y^l w_0^{(l)}(y)|\le C_l y^{-(1+\alpha)/2},\qquad
 |y^l(a_0-a_\infty)^{(l)}(y)|\le C_l y^{-\alpha}\,.
\end{equation}
We call the profiles smooth if they are~$C^j$ in this sense for every~$j$, with one exponent~$\alpha$ for all~$j$ when~$R_2=\infty$. The~$C^1$ conditions imply~\eqref{eq:weakends} and boundedness of~$q/r,q',a',q+rq'$. By~\eqref{eq:shear}, the bound on~$q+rq'$ makes~\eqref{u1u2} a bounded change of variables, with zero perturbation flux required only when~$R_2<\infty$.

\begin{corol}\label{exp_dychotomy}
Let~$s\ge0$. If~$s=0$, assume~$C^1$ profiles. For~$s>0$, assume smooth profiles or, on a bounded annulus with~$R_1>0$, assume \mbox{$h,b\in H^{s+2}(I)$}. The physical linearization $L_{mhd}$ in~\eqref{linearized-cylindrical-general} with domain $\{U\in\HH^s:\partial_z U\in\HH^s\}$ generates a strongly continuous group $S(t)$ on~$\HH^s$. The four invariant summands of Theorem~\ref{linearstability} carry over by~\eqref{u1u2} and restriction to~$\HH^s$, with an extra stationary flux component in the bounded energy part if~$R_2<\infty$. The count~\eqref{eq:count} and estimates~\eqref{estimate-stable-unstable} persist. Let~$P_J$ be the projection onto the image of~$E^J$ along the other summands. For any center datum~$U_c$, we~have
\begin{equation}\label{eq:sharpcenter}
 \|S(t)U_c\|_{\HH^s}\le C_s\left((1+|t|)^s\|U_c\|_{\HH^s}
                   +|t|\,\|P_JU_c\|_{\HH^0}\right)\qquad(t\in\mathbb R)\,.
\end{equation}
The exponent $s$ is attained for a nonconstant smooth axial field with~$q=0$.
\end{corol}

For the rotating problem on a bounded annulus, the center bounds in~\cite[Theorem~1.2 and Corollary~1.3]{LWWrot} are of orders~$1+t^2$ in energy and~$1+|t|^{s+2}$ in~$H^s$ under the respective hypotheses there, including $H^{s+2}$ regularity of~$\omega,b$ and a positive lower bound on~$b$ for the Sobolev estimate. In the static problem,~\eqref{eq:center} separates a uniformly bounded part in energy from a finite-dimensional part with at most linear growth. The radius-dependent translations~$z\mapsto z\pm ta(r)$ account for the factor~$(1+|t|)^s$ in~\eqref{eq:sharpcenter}.

For~$k\ne0$, let~$\Lambda_k(\epsilon)$ denote the largest positive exponential growth rate on mode~$k$, with value zero if no such rate exists. For~$\epsilon\ne0$ set~$\Lambda(\epsilon)=\max_{k\ge1}\Lambda_k(\epsilon)$. By~\eqref{eq:count}, only finitely many modes can grow exponentially, so the maximum exists. At fixed amplitude we abbreviate these rates to~$\Lambda_k$ and~$\Lambda$.

We keep~$q,b$ fixed as~$\epsilon$ varies. When~$R_2=\infty$, we use~\eqref{eq:decay} for~$w_0$ and~$b_0-b_\infty$ with~$b_\infty>0$, so that~$a_\infty=\epsilon b_\infty$ for~$\epsilon\ne0$. Let~$X_k,Y_k$ be the complex Fourier modes of~$X,\mathcal Y$, respectively, and let~$\mathbb B_k:Y_k\to X_k$ be the restriction of~$\mathbb B$. On~$Y_k$ we use the inner product with measure~$r\,dr$. For~$k\ne0$ the displacement operator is
\begin{equation*}
 \mathcal A_k=\mathbb B_k'(\mathbb L|_{X_k})\mathbb B_k\,,
\end{equation*}
where the prime denotes the adjoint on the complex mode. We compute the quadratic form of~$\mathcal A_k$ in~\eqref{eq:dwave}.

\begin{corol}\label{cor:onset}
Fix~$q,b$ under the~$C^1$ profile assumptions and suppose~$\epsilon_{\min}>0$. At~$|\epsilon|=\epsilon_{\min}$, the only nonzero frequencies with~$\ker\mathcal A_k\ne0$ are~$k=\pm1$. Each kernel has complex dimension~$1$, and~$E^J$ has real dimension~$4$. For~$|\epsilon|$ sufficiently close to~$\epsilon_{\min}$ from below,~$L_{mhd}$ has exactly one positive eigenvalue, of real multiplicity~$2$. For any~$0\ne g_c\in\ker Q_1$ at threshold,
\begin{equation}\label{eq:onset}
 \Lambda(\epsilon)^2=
 \frac{D_1(g_c)(\epsilon_{\min}^2-\epsilon^2)}
 {\displaystyle\int_{R_1}^{R_2}\left[|g_c'|^2+
       \left(1+\frac{4K_B}{\epsilon_{\min}^2 b^2}\right)|g_c|^2\right]\frac{dr}{r}}
 +O\big((\epsilon_{\min}^2-\epsilon^2)^2\big)\,.
\end{equation}
\end{corol}

At a positive threshold, the equality case of the rotating criterion in~\cite{LWWrot} excludes exponentially growing modes. For a constant~$q$ on a bounded annulus with~$b\in C^3([R_1,R_2])$, the linear growth at the threshold transfers to the rotating problem by~\eqref{eq:exchange}.

If any mode grows exponentially, then so does the first nonzero axial mode. To determine which modes grow fastest as~$|\epsilon|\downarrow0$, we must also consider frequencies that depend on~$\epsilon$. For a rotating disk with a uniform vertical field, a positive Rayleigh discriminant throughout the closed radial interval, and~$(\omega^2)'<0$ somewhere, Lin, Wang, and Wu~\cite[Proposition~5.3(1)]{LWWrot} obtained an upper bound~$C_k\epsilon^2$ for the squared growth rate at each fixed~$k$ and a lower bound for the maximal squared growth rate. For the static field we compute both limits. We write~$x_+=\max\{x,0\}$.

\begin{theorem}[Weak axial field limit]\label{thm:weaklimit}
Fix~$q,b$ with~$0<c\le b\le C$ and with~$w_0,b_0$ in~\eqref{eq:profiles} of class~$C^1$ up to the finite ends. When~$R_2=\infty$, assume~\eqref{eq:decay} for~$w_0,b_0-b_\infty$ with~$l=0,1$ and~$b_\infty>0$. For~$k\ne0$, let~$\Lambda_k(0)$ denote the largest positive normal-mode growth rate of the purely toroidal linearization at frequency~$k$, with value zero if there is no such rate. Then
\begin{equation}\label{eq:fixedlimit}
 \lim_{|\epsilon|\downarrow0}\Lambda_k(\epsilon)=\Lambda_k(0)\quad(k\ne0)\,,
 \qquad \sup_{k\ge1}\Lambda_k(0)^2=\sup_{R_1<r<R_2}(A_B(r))_+\,.
\end{equation}
For~$r\in I$, let~$\mathcal M(r)$ be the maximal local squared rate, with~$\sigma\ge0$ the continuous parameter corresponding to~$|ka(r)|$. Then
\begin{equation}\label{eq:weaklimit}
\begin{aligned}
 \mathcal M(r)&=\sup_{\sigma\ge0}
 \left\{\frac{A_B}{2}+\sqrt{\frac{A_B^2}{4}+4K_B\sigma^2}-\sigma^2\right\}\,,\\
 \lim_{|\epsilon|\downarrow0}\Lambda(\epsilon)^2
 &=\sup_{R_1<r<R_2}\mathcal M(r)\,.
\end{aligned}
\end{equation}
If~$K_B=0$, then~$\mathcal M=0$. For~$K_B>0$, we have
\begin{equation*}
 \mathcal M=
 \begin{cases}
 0,&\quad\text{if }A_B\le-4K_B\,,\\
 \displaystyle\frac{(4K_B+A_B)^2}{16K_B},&\quad\text{if }-4K_B<A_B<4K_B\,,\\
 A_B,&\quad\text{if }A_B\ge4K_B\,.
 \end{cases}
\end{equation*}
\end{theorem}

Under the profile assumptions of Theorem~\ref{thm:weaklimit}, suppose that $\Lambda>0$ and let $\xi$ be the displacement of a fastest-growing mode. We interpret~$T\xi$ in distributions and require~$T\xi\in L^2$. The real space of fastest displacements is
\begin{equation}\label{eq:fastspace}
 \mathcal D_\Lambda=\{\xi\in\mathcal Y:
     (\Lambda\xi,T\xi)\in\ker(L_{mhd}-\Lambda)\}\,.
\end{equation}
We denote the orthogonal projection in~$L^2(\Omega)^3$ onto~$\mathcal D_\Lambda$ by~$P_\Lambda^\xi$.

On a bounded annulus with constant~$q=q_0\ne0$, each fixed-frequency rate tends to zero, whereas the maximum tends to~$|q_0|/(2R_1)$. For the corresponding rotation law on an exterior cylinder with a uniform vertical field, Rosin and Mestel~\cite{RM} and Latter, Fromang, and Faure~\cite{LFF} obtained Airy asymptotics at large axial wave number. For the static annulus we allow~$b$ to vary and determine the first correction to the maximal squared rate. We also bound the projection onto~$\mathcal D_\Lambda$ of displacements supported away from the inner wall.

\newcommand{\tscale}{t_*}
\begin{proposition}\label{prop:wall}
Let~$0<R_1<R_2<\infty$. Assume that~$q=q_0\ne0$ is constant and~$b$ satisfies the~$C^1$ profile assumptions. Set
\begin{equation*}
 K_1=\frac{q_0^2}{2y_1},\quad \mu=\frac{K_1}{4},\quad \tscale=\frac{\sqrt{3K_1}}{2b(R_1)},\quad
 d_{\rm kin}=\frac{K_1}{\tscale^2},\quad d_{\rm pot}=\frac{K_1}{2y_1^2}\,.
\end{equation*}
The Airy function~$\operatorname{Ai}$ solves~$u''=xu$ with the normalization at~$+\infty$ in~\cite{DLMF}. Let~$a_1$ be its largest real zero and set~$c_*=(y_1/2)d_{\rm kin}^{1/3}d_{\rm pot}^{2/3}|a_1|$. As~$|\epsilon|\downarrow0$, the following estimates hold uniformly for all maximizing wave numbers~$k$.
\begin{equation}\label{eq:wall}
 |k\epsilon|=\tscale+O(|\epsilon|^{2/3}),\qquad
 \Lambda(\epsilon)^2=\mu-c_*|\epsilon|^{2/3}+o(|\epsilon|^{2/3})\,.
\end{equation}
The coefficient~$c_*$ has the variational characterization
\begin{equation}\label{eq:wallcost}
 c_*=\frac{y_1}{2}\inf_{\substack{f\in C_c^\infty(0,\infty)\\\|f\|_{L^2}=1}}
 \int_0^\infty(d_{\rm kin}|f'|^2+d_{\rm pot}\,s|f|^2)\,ds\,.
\end{equation}
For any fixed~$0<\rho<y_2-y_1$, there exist~$c_\rho,C_\rho>0$ such that, for all sufficiently small~$|\epsilon|>0$ and every~$Y\in L^2(\Omega)^3$ supported in~$y\ge y_1+\rho$,
\begin{equation}\label{eq:wallprojection}
 \|P_\Lambda^\xi Y\|_{L^2}\le C_\rho e^{-c_\rho/|\epsilon|}\|Y\|_{L^2}\,.
\end{equation}
\end{proposition}

We next consider nonlinear instability. For smooth rotating profiles with~$R_2<\infty$, \mbox{$b\ge c>0$}, and a negative direction at~$k=1$, Lin, Wang, and Wu~\cite[Theorem~1.8 and Sect.~4]{LWWrot} state that perturbations of size at most~$\delta$ in~$H^s$, for large~$s$, can reach a fixed positive distance from equilibrium in~$L^2$ by time~$O(|\log\delta|)$. They give the proof for~$\epsilon=1$ and \mbox{constant~$b$}. They also state the extension to~$R_2=\infty$ under the additional assumptions~$\omega=O(r^{-1-\alpha})$ and~$b'=O(r^{-1-2\alpha})$ for some~$\alpha>0$.

In the static problem we start the fluid at rest and perturb the magnetic field by a volume-preserving map. Even when several axial frequencies attain the maximal growth rate, we can prescribe the direction of the fastest displacement. If we prescribe an observation region first, we can choose the direction to produce outward motion there.
For a volume-preserving diffeomorphism~$\Psi:\Omega\to\Omega$, the frozen-in field~$\Psi_*H_0$ satisfies
\begin{equation*}
  (\Psi_*H_0)(\Psi(x))=D\Psi(x)H_0(x)\,.
\end{equation*}
For smooth profiles and a smooth solenoidal tangent field~$Y$ generating a flow~$\Psi_\delta$ on all of~$\Omega$ for~$|\delta|$ small, the pointwise derivative of~$(\Psi_\delta)_*H_0$ at~$\delta=0$ is~\mbox{$TY=H_0\cdot\nabla Y-Y\cdot\nabla H_0$}. In particular, any smooth, compactly supported solenoidal generator defines such a volume-preserving flow. For smooth axisymmetric solenoidal~$Y$ compactly supported in the interior away from the axis, $Y,TY\in\mathcal Y$. Lemma~\ref{lem:coupling} expresses the fastest part of the solution from~$(0,TY)$ in terms of~$P_\Lambda^\xi Y$.

\begin{theorem}[Nonlinear instability with prescribed displacement]\label{nonlinearunstable}
Assume that the profiles are smooth,~$0<|\epsilon|<\epsilon_{\min}$, and~$s\ge3$.
For the angular twist in~(1), fix any open patch~$\mathcal O\subset I\times\mathbb T_{2\pi}$ meeting~$\{q\ne0\}$. For each~$0\ne e\in\mathcal D_\Lambda$ and each of the following two classes, there exist a smooth axisymmetric solenoidal field~$Y$ in that class, compactly supported in the interior away from the axis, and a constant~$\kappa>0$ such that
\begin{equation*}
 P_\Lambda^\xi Y=\kappa e,\qquad
 \|TY\|_{H^s}<\frac12\,.
\end{equation*}
\begin{enumerate}
\item An angular twist~$Y=rf(r,z)\ee_\theta$ with~$f$ supported in~$\mathcal O$. The twist leaves the initial poloidal field equal to~$a\ee_z$.
\item A meridional field~$Y=Y_r\ee_r+Y_z\ee_z$ whose flow preserves area in~$(r^2/2,z)$.
\end{enumerate}
Write~$\Psi_\delta$ for the time-$\delta$ flow of the chosen~$Y$. There exist constants~$\theta_*,c_s>0$, $0<\delta_s<\theta_*$ and a compact interior set~$K$ of positive volume, all independent of~$\delta$, with the following properties. For any~$0<\delta<\delta_s$, take the initial data for~$(v^\delta,H^\delta)$ to be
\begin{equation}\label{eq:initial}
 \begin{cases}
  v^\delta(0)=0\,,\\
  H^\delta(0)=(\Psi_\delta)_*H_0\,,\qquad \|H^\delta(0)-H_0\|_{H^s}\le\delta\,.
 \end{cases}
\end{equation}
The corresponding classical solution exists up to and including~$T_\delta$ and satisfies
\begin{equation}\label{eq:radialexit}
 T_\delta=\Lambda^{-1}\log\left(\frac{\theta_*}{\delta}\right),\qquad
 \min\{\|v_r^\delta(T_\delta)\|_{L^2},\|H_r^\delta(T_\delta)\|_{L^2}\}\ge c_s\,.
\end{equation}
For the particle flow~$X^\delta$ with~$X^\delta(0,x)=x$, we have
\begin{equation}\label{eq:particle}
 r(X^\delta(T_\delta,x))-r(x)\ge c_s\qquad(x\in K)\,.
\end{equation}

For the angular twist in~(1), we may also prescribe a nonempty open observation region~$\mathcal U\subset I\times\mathbb T_{2\pi}$, possibly disjoint from~$\mathcal O$, before choosing~$e$. We can then choose~$e$ so that the~$(r,z)$-coordinates of the particles starting in~$K$ remain in~$\mathcal U$ throughout~$[0,T_\delta]$. At time~$T_\delta$ these same particles satisfy
\begin{equation}\label{eq:observe}
 \min\{v_r^\delta,H_r^\delta\}(T_\delta,X^\delta(T_\delta,x))\ge c_s
 \qquad(x\in K)\,.
\end{equation}
\end{theorem}

The constants and~$K$ may depend on the equilibrium, the chosen generator, and the prescribed direction or regions. The map~$\Psi_\delta$ prescribes the initial field. The radial displacement in~\eqref{eq:particle} is due to the subsequent MHD evolution, during which~$H^\delta(t)=(X^\delta(t)\circ\Psi_\delta)_*H_0$.

\newcommand{\Qzero}{Q_0}
We now turn to nonlinear stability. The axial mean is stationary under the linearized evolution, but the nonzero modes interact in the nonlinear equations. For~$k=0$, the form in~\eqref{eq:radforms} on the real radial subspace of~$Z$ is
\begin{equation*}
 \Qzero(g)=\int_I\bigl(\epsilon^2 b^2|g'|^2-G|g|^2\bigr)\,\frac{dr}{r}\,.
\end{equation*}
We define the perturbation energy~$d(t)$ and the number~$N_0$ of scalar moments by
\begin{equation}\label{distance-function}
 d(t)=\frac12\big(\|v(t)\|_{L^2}^2+\|H(t)-H_0\|_{L^2}^2\big),\qquad
 N_0=n^-(\Qzero)+\dim\ker\Qzero\,.
\end{equation}
Set~$a_*=a(R_2)$ at a finite outer wall and~$a_*=a_\infty$ otherwise. The relative energy is
\begin{equation}\label{eq:relativeenergy}
 E_*=\frac12\int_\Omega \big(|v|^2+|H-a_*\ee_z|^2\big)\,dx\,.
\end{equation}
For~$C^1$ profiles, with~$\alpha>1$ in~\eqref{eq:decay} if~$R_2=\infty$, we fix~$C^1$ extensions of~$a_0,w_0$ to~$\mathbb R$ with~$0<c\le |a_0|\le C$ and~$(a_0,w_0)=(a_*,0)$ sufficiently far along each added half-line. Define the extended flux~$N_*$ and the area label~$\tau$ by
\begin{equation*}
 N_*(y)=-\int_{y_1}^y a_0(s)\,ds,\qquad \tau=N_*^{-1}(\psi)\,.
\end{equation*}
The fixed sign and bounds on~$a_0$ make~$N_*$ bi-Lipschitz onto~$\mathbb R$. For a real test~$\chi\in C_c^1(I_y)$ extended by zero, the combined flux integral~$\mathcal C_*$ and the scalar moment~$J_\chi^*$ are
\begin{align*}
 \mathcal C_*&=\int_\Omega\left[-\frac{2\tau w_0(\tau)H_\theta}{r}
 +\frac{a_0(\tau)^2-a_*^2}{2}+\tau w_0(\tau)^2
 -\int_\tau^\infty w_0(s)^2\,ds\right]dx\,,\\
 J_\chi^*&=-\int_\Omega\left(\int_\tau^\infty\chi(s)\,ds\right)dx\,.
\end{align*}
In Sect.~\ref{sec:flux}, we construct the extensions and express these integrals in terms of~\eqref{eq:label} and~\eqref{eq:labelcas}--\eqref{eq:labelintegrals}. By Lemma~\ref{lem:penalty}, we can choose~$N_0$ tests to control the nonpositive directions of~$\Qzero$. For time-dependent fields, $C_t$ and~$C_t^1$ denote continuity and continuous differentiability in time with values in the indicated space.
\newcommand{\solinterval}{I_T}
For~$0<T\le\infty$ set~$\solinterval=\{t\in\mathbb R:0\le t\le T\}$.
\begin{theorem}[Conditional nonlinear stability]\label{nonlinearstable}
Assume~$C^1$ profiles and~$|\epsilon|>\epsilon_{\min}$. If~\mbox{$R_2=\infty$}, assume also~$\alpha>1$ in~\eqref{eq:decay}. Fix the above extensions and the real tests \mbox{$\chi_i\in C_c^\infty(I_y)$}, $1\le i\le N_0$, of Lemma~\ref{lem:penalty}. There exist~$\rho,C>0$ independent of~$T$ such~that
\begin{equation}\label{eq:originalflux}
 d(0)<\rho\quad\Longrightarrow\quad \sup_{t\in \solinterval}d(t)\le C d(0)
\end{equation}
for every axisymmetric weak solution in the sense of Definition~\ref{weaksolution} satisfying the following conditions.
\begin{enumerate}
\item $E_*$ is nonincreasing. If~$R_2<\infty$, the total axial flux is conserved.
\item The integral~$\mathcal C_*$ and the~$N_0$ moments~$J_{\chi_i}^*$ in~\eqref{eq:labelintegrals} are conserved.
\end{enumerate}
If~$R_2<\infty$, the initial flux may differ from the equilibrium flux, and the total energy can replace~$E_*$ in (1). For smooth profiles these conditions hold throughout the lifespan of each classical solution with~$(v,H-H_0)\in C_t\HH^m\cap C_t^1\HH^{m-1}$, $m\ge3$ an integer.
\end{theorem}

\subsection{Comments on the proofs}
The derivative of~$b$ may oscillate near a singular end. We keep the radial derivative term in~\eqref{eq:square} in the form~$|\partial_r\varphi-(b'/b)\varphi|^2$ and prove that the current term is compact. The range of~$\mathbb B$ consists precisely of pairs with zero axial means. Thus the Hamiltonian index theorem~\cite{LWWrot,LZ2019} counts the negative directions of~$Q_k$ for~$k\ge1$. On each nonzero mode, the displacement equation~\eqref{eq:dwave} gives bounded motion on the positive spectral subspace and at most linear growth on the generalized zero eigenspace.

As~$|\epsilon|\downarrow0$, the product~$|k\epsilon|$ may stay away from zero if~$k$ varies. This explains why the limits in~\eqref{eq:fixedlimit} and~\eqref{eq:weaklimit} may differ. For constant~$q\ne0$ on a bounded annulus, the local squared growth rate is maximal at the inner wall, where the radial displacement vanishes. Rescaling near the wall gives the variational problem~\eqref{eq:wallcost}. We then compare neighboring integer wave numbers to locate all maximizers.

An angular twist initially changes only the azimuthal field. To prescribe the direction of~$P_\Lambda^\xi Y$, we use the finite Fourier expansion of the fastest displacements and uniqueness for the radial equation~\eqref{eq:pencil}. Pairing their angular components against a nonzero, nonnegative cutoff supported where~$q\ne0$ gives a positive definite form on~$\mathcal D_\Lambda$. The projection formula~\eqref{eq:direction} identifies the fastest-growing part of the initial perturbation. We use~\eqref{linearexponential} and~\eqref{eq:err} to control the error in the higher-order approximation. Integrating the radial velocity in~\eqref{eq:path} along particle trajectories gives~\eqref{eq:particle}. With the direction chosen for~$\mathcal U$, evaluating both radial components in~\eqref{eq:path} at time~$T_\delta$ along the same trajectories gives~\eqref{eq:observe}.

To control the axial mean, we use functions of the magnetic flux and a finite-dimensional correction as in~\cite{LWWrot}. For a~$C^1$ function~$\Phi$ of the flux, the angular densities are
\begin{equation*}
 r v_\theta\Phi(\psi)\quad\text{for rotation},\qquad
 \frac{H_\theta}{r}\Phi(\psi)\quad\text{for the static field}\,.
\end{equation*}
The factor~$1/r$ changes the estimates at the axis. On bounded cylinders, the axial amplitude in~\cite{LWWrot} was adjusted to match the initial flux. We use the inverse equilibrium flux to assign an area coordinate to the perturbed field. The exact identity~\eqref{eq:exactflux} separates the boundary term, whose quadratic expansion is given in~\eqref{eq:walltrace}. Thus the equilibrium and the functions of the flux remain fixed even when the fluxes differ. After eliminating the nonlinear errors containing derivatives, we control the nonpositive directions of~$\Qzero$ by finitely many moments. Lemma~\ref{lem:penalty} proves that~$N_0$ is minimal for the lower bound~\eqref{eq:penalty} using squared moment differences on a full energy ball.

For~$C^3$ profiles, Corollary~\ref{cor:extensions} allows the two magnetic functions to be extended independently. Theorem~\ref{nonlinearstable} applies throughout the existence interval of each weak solution satisfying the stated integral laws. Two questions remain open here. Under the profile and amplitude assumptions of Theorem~\ref{nonlinearstable}, does every sufficiently small initial perturbation in~$\HH^0$ admit a global weak solution satisfying conditions (1) and (2) of that theorem? At a positive critical amplitude, is the equilibrium Lyapunov stable in the perturbation energy~$d$? For smooth profiles and classical solutions, this asks whether~$\sup_{t\in\solinterval}d(t)$ tends to zero with~$d(0)$ uniformly over solutions and their intervals of existence. Such stability need not entail the bound proportional to~$d(0)$ in~\eqref{eq:originalflux}.

The paper is organized as follows. In Sect.~\ref{Linearstability}, we derive the instability index and analyze the growth rates. In Sect.~\ref{nonlinearinstability}, we prove Corollary~\ref{exp_dychotomy} and Theorem~\ref{nonlinearunstable}. In Sect.~\ref{nonlinearstability}, we derive the flux identity and prove Theorem~\ref{nonlinearstable} and Corollary~\ref{cor:extensions}.

\noindent{\textbf{Notation}}. Unless otherwise specified, $c$ and~$C$ denote positive constants that may change from line to line and depend on the fixed equilibrium and domain. In weak-field limits we fix $q,b$ and the domain, and the constants in uniform estimates are independent of~$\epsilon$ and of the maximizing wave number. For a normed space~$V$, we write~$O_V(\rho)$ for a remainder of norm at most~$C|\rho|$ in~$V$.

\section{The instability index and growth rates}\label{Linearstability}
Under the hypotheses of Theorem~\ref{linearstability}, we first derive the Hamiltonian form of the linearized equations. Keeping the squares in~\eqref{eq:square} separates the compact current term from the derivative terms that control the~$Z$ norm of~$\varphi$, even when~$b$ oscillates near an endpoint. We then return to the physical fields and study the growth rates near the threshold and in a weak axial field.

\subsection{Magnetic flux and the Hamiltonian form}\label{sec:hardy}
For smooth axisymmetric solutions, the potential and transport identities in~\cite{LWWrot} give~\eqref{eq:gauge} and
\begin{equation}\label{timeevolution}
 \partial_t\psi=r(v_rH_z-v_zH_r),\qquad
 (\partial_t+v\cdot\nabla)\psi=0,\qquad H\cdot\nabla\psi=0\,.
\end{equation}
Indeed, integrating the vertical induction equation from~$R_1$ to~$r$ gives the first identity since~$r(v_rH_z-v_zH_r)$ vanishes at the inner end. The other two follow from~\eqref{eq:gauge}. This calculation uses only the inner normalization and also applies on an unbounded cylinder. At a finite outer wall,~$\psi(R_2,z)$ is constant in~$z$ and~$t$.

For~$V\in\mathcal Y$ and~$k\in\mathbb Z$ set~$d_k=r\widehat V_{r,k}$. Solenoidality gives
\begin{equation}\label{eq:div}
 d_k'=-ikr\widehat V_{z,k},\qquad
 \int_I\big(|d_k|^2+|d_k'|^2\big)\,\frac{dr}{r}<\infty\,.
\end{equation}
Tangency gives zero traces at positive walls. At the axis,~$d_k'$ is locally integrable up to zero, and~$d_k\in L^2(dr/r)$ forces~$d_k(0)=0$. In particular,~$d_0=0$. Applying~\eqref{eq:div} to~$B$ and using the inner normalization, we have~$ik\widehat\varphi_k=r\widehat B_{r,k}$. This proves~\eqref{eq:gauge} at energy regularity. On a bounded cylinder,~$\varphi$ has constant outer trace and~$\int_\Omega B_z\,dx=-4\pi^2\varphi(R_2,\cdot)$.

Let~$f$ have zero inner trace and weak derivative~$f'\in L^2(I,dr/r)$. At the axis, the Cauchy--Schwarz inequality gives
\begin{equation*}
 \frac{|f(\rho)|^2}{\rho^2}\le\frac12\int_0^\rho |f'(r)|^2\,\frac{dr}{r}\longrightarrow0\,.
\end{equation*}
For~$R_1<\rho<M<R_2$, integration by parts gives
\begin{equation*}
 \int_\rho^M\frac{|f|^2}{r^3}\,dr
 =\frac{|f(\rho)|^2}{2\rho^2}-\frac{|f(M)|^2}{2M^2}
 +\operatorname{Re}\int_\rho^M\frac{\overline f f'}{r^2}\,dr\,.
\end{equation*}
We discard the nonpositive outer term and apply the Cauchy--Schwarz inequality to the last integral. The inner term also tends to zero at a positive inner wall. Solving the resulting quadratic inequality and then taking the limits, we obtain
\begin{equation}\label{eq:hardy}
 \int_I |f|^2\,\frac{dr}{r^3}\le\int_I|f'|^2\,\frac{dr}{r},\qquad
 \|\varphi/r^2\|_{L^2}\le\|\varphi\|_{H^1_{mag}}\,.
\end{equation}
We obtain the second estimate by integrating in~$\theta,z$. For a cutoff~$\chi_R$ which varies only on~$R<r<2R$ and satisfies~$|\chi_R'|\le C/R$, we have
\begin{equation*}
 \int_\Omega |\varphi|^2|\nabla\chi_R|^2\,\frac{dx}{r^2}
 \le C\int_{R<r<2R}|\varphi/r^2|^2\,dx\longrightarrow0
\end{equation*}
at either singular end. By zero-trace approximation at positive walls and interior smoothing, smooth functions with radial support compactly contained in~$I$ are dense in both~$Z$ and~$H^r_{mag}$. Completeness follows by local~$H^1$ convergence in~$(y,z)$ on bounded strips and convergence of the weighted gradients in~$L^2$. Thus each~$\varphi\in Z$ determines a solenoidal tangent poloidal field by density.

For~$c_0=b$ or~$1/b$, the product rule and~\eqref{eq:hardy} give
\begin{equation*}
 \|c_0\varphi\|_Z\le\bigl(\|c_0\|_\infty+\|r c_0'\|_\infty\bigr)\|\varphi\|_Z\,.
\end{equation*}
The same bound holds in the radial spaces, including the mean. If~$q+rq'$ is bounded, then~\eqref{eq:hardy} also gives
\begin{equation}\label{eq:shear}
 \left\|\frac{q+rq'}{ar^2}\varphi\right\|_{L^2}
 \le \left\|\frac{q+rq'}a\right\|_\infty \|\varphi\|_{H^1_{mag}}\,.
\end{equation}
Under this condition the change of variables~\eqref{u1u2} and its inverse are bounded on the energy spaces, with zero perturbation flux required only for~$R_2<\infty$.

We now derive the Hamiltonian form of the linearized equations. Recall that~$\PP$ is the Leray projection and~$\QQ=\mathrm{Id}-\PP$ is the projection onto gradients. On the test fields specified after~\eqref{u1u2}, the physical linearization~$L_{mhd}(u,B)=(FB,Tu)$ of~\eqref{EPM} at~\eqref{steady1} takes the form
\begin{equation}\label{linearized-cylindrical-general}
\begin{cases}
 \partial_t u=FB=\PP\left[a\partial_z B-2(q/r)B_\theta\ee_r
               +(q'+q/r)B_r\ee_\theta+a' B_r\ee_z\right]\,,\\
 \partial_t B=Tu=a\partial_z u+(q/r-q')u_r\ee_\theta-a'u_r\ee_z\,.
\end{cases}
\end{equation}
The unprojected force is~$H_0\cdot\nabla B+B\cdot\nabla H_0$. The angular derivative of~$\ee_\theta$ in each term accounts for the factor~$2$ in the radial component. The pressure gradient~$\nabla W$ is the~$\QQ$ projection of the unprojected force.

Linearizing~\eqref{timeevolution} gives~$\partial_t\varphi=ar u_r$. By~\eqref{u1u2} and~\eqref{linearized-cylindrical-general}, we have
\begin{equation}\label{eq:blockB}
 \partial_t u_1=\mathbb B u,\qquad
 \mathbb B u=(ar u_r,\,2(q/r)u_r+a\partial_z u_\theta)\,.
\end{equation}
Let~$\kappa_b=b'/b$. Since~$a=\epsilon b$, expanding~$a\nabla(\varphi/a)$ in the definition of~$L$ gives
\begin{equation}\label{eq:square}
 \langle L\varphi,\varphi\rangle
 =\int_\Omega\left(|\partial_r\varphi-\kappa_b\varphi|^2+
             |\partial_z\varphi|^2-\frac{G}{a^2}|\varphi|^2\right)\frac{dx}{r^2}\,.
\end{equation}
The boundedness of the form follows from~\eqref{eq:hardy} and~\eqref{eq:weakends}. For~$b\in C^2(I)$, integration by parts on interior tests gives the scalar potential~$\mathfrak F$ and the differential expression for~$L$,
\begin{equation}\label{defn-F-r}
 \mathfrak F=-\frac{G}{a^2r^2}+\frac{b''}{r^2b}-\frac{b'}{r^3b},\qquad
 L=-\frac1r\partial_r\left(\frac1r\partial_r\right)
     -\frac1{r^2}\partial_z^2+\mathfrak F\,.
\end{equation}
In general, the potential pairing is the difference between the polarized form in~\eqref{eq:square} and the~$Z$ inner product. This pairing need not be an absolutely convergent integral. For example, on the unit disk take~$q=0$ and~$b=2+r^2\sin(r^{-2})$. Then~$rb'$ is bounded, but~\mbox{$b''-b'/r=-4r^{-4}\sin(r^{-2})$}. For~$\varphi=\chi(r)r^2$ with a smooth cutoff~$\chi$ equal to one near the axis and zero near the wall, we have~$\varphi\in Z$. By~\eqref{defn-F-r}, we have~$|\mathfrak F|\varphi^2 r=4|\sin(r^{-2})|/(rb)$ near zero. The substitution~$u=r^{-2}$ gives divergence since~$\int_1^\infty|\sin u|\,du/u=\infty$.

For interior tests and~$b\in C^2(I)$, subtract the gradient of~$(-a\partial_r\varphi+a'\varphi)/r$ from the unprojected force in~\eqref{linearized-cylindrical-general}. The axial component vanishes. The radial and angular components become
\begin{align*}
 \frac{a}{r}\partial_z^2\varphi+
 \partial_r\left(\frac{a\partial_r\varphi-a'\varphi}{r}\right)
       -\frac{2q}{r}B_\theta
 &=-ar L\varphi-\frac{2q}{r}\zeta\,,\\
 a\partial_z B_\theta+(q'+q/r)\frac{\partial_z\varphi}{r}
 &=a\partial_z\zeta\,.
\end{align*}
Here~$r^2G=2q(q+rq')$. Testing against a solenoidal field and integrating by parts in~$z$, we obtain the projected force~$-\mathbb B'(L\varphi,\zeta)$ by~\eqref{eq:blockB}. At~$C^1$ regularity the same pairing follows by local~$C^1$ approximation in~\eqref{eq:square}.

Thus the two equations are
\begin{equation*}
\begin{cases}
 \partial_t u_1=\mathbb B u\,,\\
 \partial_t u=-\mathbb B'\mathbb L u_1\,.
\end{cases}
\end{equation*}
Equivalently, we have the Hamiltonian system
\begin{equation}\label{hamiltonian-RS}
 \begin{gathered}
 \partial_t\binom{u_1}{u}=\mathbf J\mathbf L\binom{u_1}{u}\,,\\[3pt]
 \mathbf J=\begin{pmatrix}0&\mathbb B\\-\mathbb B'&0\end{pmatrix},\quad
 \mathbf L=\begin{pmatrix}\mathbb L&0\\0&\mathrm{Id}\end{pmatrix},\quad
 \mathbb L=\begin{pmatrix}L&0\\0&\mathrm{Id}\end{pmatrix}\,.
 \end{gathered}
\end{equation}
As in the introduction, we first require $u\in\mathcal Y$ and $ar u_r\in Z$. Then $(q/r)u_r\in L^2$ by~\eqref{eq:hardy} and the multiplier bounds. In~\eqref{eq:blockB} we interpret $a\partial_z u_\theta$ as $\partial_z(a u_\theta)$ and require the second component to lie in~$L^2$. The adjoint has domain
\begin{equation*}
 D(\mathbb B')=\{f\in X^*:|\langle f,\mathbb B u\rangle|\le C_f\|u\|_{L^2}
                                     \ \text{for all }u\in D(\mathbb B)\}\,.
\end{equation*}
For smooth axisymmetric tests with radial support compactly contained in~$I$, we have
\begin{equation*}
 \mathbb B'(f_1,f_2)
 =\PP\big[(ar f_1+2(q/r) f_2)\ee_r-a\partial_z f_2\,\ee_\theta\big]\,.
\end{equation*}
For general~$f$, we use the dual action. Thus~$D(\mathbf J)=D(\mathbb B')\times D(\mathbb B)$ in~$\mathbf X^*$.

\subsection{Compactness and the radial forms}
Recall that~$X_k,Y_k$ denote the complex Fourier modes of~$X,\mathcal Y$. We omit the factor~$4\pi^2$ in each modal pairing. Let~$\mathbb L_k$ be the~$k$th block of the scalar form~$L$ in the~$r\,dr$ pairing, so that~$\mathbb L|_{X_k}=\operatorname{diag}(\mathbb L_k,\mathrm{Id})$. In particular,~$\mathbb L_0$ acts on the radial subspace of~$Z$. Since~$\partial_r(ag)-\kappa_b ag=ag'$, we have
\begin{equation}\label{eq:congruence}
 \langle\mathbb L_k(ag),ag\rangle=Q_{|k|}(g),\qquad
 \langle L\varphi,\varphi\rangle=4\pi^2\sum_{k\in\mathbb Z}
                      Q_{|k|}(\widehat\varphi_k/a)\,.
\end{equation}
With~$f=bg$, the denominator in~\eqref{eq:dispthreshold} is~$\int_I(|f'-\kappa_b f|^2+|f|^2)\,dr/r$, and the numerator is~$\int_I(G/b^2)|f|^2\,dr/r$. For~$b=1$, no change of variable is needed.

\begin{lemma}\label{le2.1}
Let~$w\ge0$ be a measurable radial weight with~$r^4w$ bounded and~$r^4w\to0$ at the singular ends. The natural maps
\begin{equation*}
 Z\longrightarrow L^2(w\,dx),\qquad H^r_{mag}\longrightarrow L^2(wr\,dr)
\end{equation*}
are compact. The Riesz representative of~$L$ is a compact perturbation of a positive coercive operator. Its nonpositive spectral subspace is finite dimensional and its positive spectrum has a gap above zero. If~$rb'\to0$ at the singular ends, the representative is the identity plus a compact operator.
\end{lemma}
\begin{proof}
On any radial set~$J$,~\eqref{eq:hardy} gives
\begin{equation*}
 \int_{\{r\in J\}}w|\varphi|^2\,dx\le\sup_J(r^4w)\|\varphi\|_Z^2\,.
\end{equation*}
This makes the tails arbitrarily small. On the remaining bounded annulus the~$Z$ norm controls $H^1$, so Rellich compactness applies. Taking $\varphi=g\cos z$ proves the radial assertion.

Use~$w=|G|/(a^2r^2)$ for the current. With~$c,C$ as in~\eqref{eq:weakends}, the derivative part of~\eqref{eq:square} satisfies
\begin{equation*}
 c^2\|\varphi/b\|_Z^2
 \le\int_\Omega b^2|\nabla(\varphi/b)|^2\,\frac{dx}{r^2}
 \le C^2\|\varphi/b\|_Z^2\,.
\end{equation*}
By Sect.~\ref{sec:hardy}, multiplication by~$b$ and by~$1/b$ is bounded on~$Z$. Hence the Riesz representative of~$L$ has the form~$A+K$, where~$A\ge c_0\mathrm{Id}$ for some~$c_0>0$ and~$K$ is compact and self-adjoint. The spectral subspace for~$(-\infty,c_0/2]$ is finite dimensional. Otherwise an orthonormal sequence~$(e_j)$ in this subspace would satisfy~$(Ke_j,e_j)_Z\le-c_0/2$, whereas~$Ke_j\to0$ in~$Z$. This proves the spectral assertions.

If~$rb'\to0$ at the singular ends, the weight~$\kappa_b^2/r^2$ also satisfies the hypothesis. Hence the map~\mbox{$\varphi\mapsto\kappa_b\varphi/r$} is compact from~$Z$ to~$L^2$. The cross terms against~$\partial_r\varphi/r$ define compact operators by composition and adjunction.
\end{proof}

In particular, the lemma applies to~$w=|\mathfrak F|$ whenever~$r^4|\mathfrak F|$ is bounded and tends to zero at the singular ends. To see why we keep the square in~\eqref{eq:square} under the weaker hypothesis~\eqref{eq:weakends}, take a disk with~$q=0$ and~$b=2+\sin(\log r)$. Then
\begin{equation*}
 r^4\mathfrak F=\frac{-\sin(\log r)-2\cos(\log r)}{2+\sin(\log r)}\,.
\end{equation*}
For~$s_n=e^{-2\pi n}$ and~$0\ne f\in C_c^\infty(1,2)$, the sequence~$s_nf(r/s_n)$ lies in~$Z$ for large~$n$ and converges weakly to zero since it is bounded and its support shrinks to the axis. After the substitution~$r=s_n u$, the potential pairing of each term with itself is independent of~$n$ and strictly negative since~$0<\log u<\pi/2$ on the support of~$f$. Thus the potential alone need not be compact.

\step{Five-dimensional representation}
For~$x'\in\mathbb R^4$ with~$R=|x'|\in I$, set~$U_5\varphi=\varphi(R,z)/R^2$ as in~\cite{LWWrot} (see also~\cite{FLJ2015,Ni1980}). Write~$\nabla_5$ and~$\Delta_5$ for the gradient and Laplacian in~$(x',z)$. Since~$|\mathbb S^3|/|\mathbb S^1|=\pi$, we take~$d_5x=\pi^{-1}dx'\,dz$. For interior tests the radial part satisfies
\begin{equation*}
 R^3|\partial_R U_5\varphi|^2
 =\frac{|\partial_R\varphi|^2}{R}-2\partial_R\left(\frac{|\varphi|^2}{R^2}\right)\,.
\end{equation*}
The boundary term vanishes. Thus~$U_5$ is an isometry, and we use it to define the five-dimensional form~$L^e$ by
\begin{equation*}
 \|\nabla_5 U_5\varphi\|_{L^2(d_5x)}^2=\|\varphi\|_Z^2,\qquad
 \langle L^e U_5\varphi,U_5\varphi\rangle:=\langle L\varphi,\varphi\rangle\,.
\end{equation*}
Multiplication by~$R^2$ inverts~$U_5$ on interior tests radial in~$x'$. By the density argument in Sect.~\ref{sec:hardy}, the range of~$U_5$ is the completion of these tests in the gradient norm, including the case~$R_1=0$. This defines~$L^e$ as a form for~$b\in C^1(I)$. For~$b\in C^2(I)$, by~\eqref{defn-F-r}, we have on interior tests
\begin{equation*}
 L^e=-\Delta_5+R^2\mathfrak F(R)\,.
\end{equation*}
When $R_1=0$, smooth radial tests can be cut off near the axis at vanishing cost in the gradient norm. Indeed, if $\chi_\delta$ changes from zero to one on $\delta<R<2\delta$ with $|\chi_\delta'|\le C/\delta$, then $\int_\delta^{2\delta}|\chi_\delta'|^2R^3\,dR=O(\delta^2)$. The Dirichlet square root~$(-\Delta_5)^{1/2}$ with periodic~$z$ has trivial kernel and hence dense range in radial~$L^2(d_5x)$. It maps the completion unitarily onto this space. Thus
\begin{equation*}
 n^-(\mathbb L)=n^-(L)=n^-(L^e)
 =n^-\big((-\Delta_5)^{-1/2}L^e(-\Delta_5)^{-1/2}\big)\,.
\end{equation*}
Here~$(-\Delta_5)^{-1/2}$ on the right maps into the completion, and the factor on the left is its dual.

\subsection{The instability index and the center}
To compute the instability index, we restrict the energy to the range of~$\mathbb B$. On~$X_k$ and~$Y_k$, we use the norms
\begin{equation*}
 \|(\varphi,\zeta)\|_{X_k}^2
 =\int_I (|\varphi'|^2+k^2|\varphi|^2)\,\frac{dr}{r}+\int_I|\zeta|^2r\,dr,\qquad
 \|\xi\|_{Y_k}^2=\int_I|\xi|^2r\,dr\,.
\end{equation*}

\begin{lemma}\label{ragab}
The range of~$\mathbb B$ is the closed subspace of~$X$ on which both axial means vanish. Its domain consists of the~$u\in\mathcal Y$ with~$\partial_z u\in\mathcal Y$. For~$k\ne0$ the block $\mathbb B_k:Y_k\to X_k$ is bijective. There exist $c_1,C_1>0$ independent of~$k$ such that
\begin{equation}\label{eq:modalB}
 c_1|k|\|\xi\|_{Y_k}\le\|\mathbb B_k\xi\|_{X_k}\le C_1|k|\|\xi\|_{Y_k}\,.
\end{equation}
\end{lemma}
\begin{proof}
The zero-mean restriction also occurs in~\cite{LWWrot}. For the present coupling we use the isomorphism
\begin{equation*}
 \mathcal U_B:X\longrightarrow L^2\times Z,\qquad
 \mathcal U_B(m_1,m_2)=
 \left(\frac{m_2-2q m_1/(ar^2)}{a},\frac{m_1}{a}\right)\,.
\end{equation*}
By~\eqref{eq:hardy} and the multiplier bounds in Sect.~\ref{sec:hardy}, this map is bounded in both directions. It preserves zero means. By~\eqref{eq:blockB} and~\eqref{eq:div}, we have
\begin{equation*}
 \mathcal U_B\mathbb B u=(\partial_z u_\theta,ru_r),\qquad
 \|\mathcal U_B\mathbb B u\|_{L^2\times Z}^2=\|\partial_z u\|_{L^2}^2\,.
\end{equation*}
Both means vanish. The norm identity, first on finite sums and then by Parseval, gives the domain and~\eqref{eq:modalB}. For mean-free $(p,d)\in L^2\times Z$, set~$\widehat u_0=0$ and
\begin{equation*}
 \widehat u_{\theta,k}=\frac{\widehat p_k}{ik},\qquad
 \widehat u_{r,k}=\frac{\widehat d_k}{r},\qquad
 \widehat u_{z,k}=-\frac{\widehat d_k'}{ikr}\qquad(k\ne0)\,.
\end{equation*}
The traces give tangency, the last two formulas give solenoidality, and the norm identity gives summability since~$|k|\ge1$. These formulas invert~$\mathcal U_B\mathbb B$ on mean-free fields. Since~$\mathcal U_B$ is an isomorphism preserving each Fourier mode, the assertion follows.
\end{proof}

\begin{proof}[Proof of Theorem~\ref{linearstability}]
\step{Generation and index}
For generation and the index, we use the separable Hamiltonian theorem in~\cite[Theorem~2.1]{LZ2019} in the formulation of~\cite[Theorem~2.2(i)--(iii)]{LWWrot}. We denote the four operator hypotheses by (G1)--(G4). By the graph norm identity in the proof of Lemma~\ref{ragab} and the density of Fourier polynomials,~$\mathbb B$ is closed and densely defined. Hence~$\mathbb B'$ is also closed and densely defined. The velocity block is the Riesz map. Lemma~\ref{le2.1} gives boundedness, a positive spectral gap and finite negative index for~$\mathbb L$.

This verifies (G1)--(G3). Let~$X_\pm$ be the positive and negative spectral spaces of the Riesz representative of~$\mathbb L$, and let~$R_X$ be the Riesz map. For a subspace~$V$ write~$V^\circ$ for its annihilator in the corresponding dual. The finite-dimensional kernel of~$\mathbb L$ is invariant under all modal projections and hence has finite Fourier support. By~\eqref{eq:modalB}, we have
\begin{equation*}
  (X_+\oplus X_-)^\circ=R_X\ker\mathbb L\subset D(\mathbb B')\,,
  \qquad \mathcal Y^\circ=\{0\}\subset D(\mathbb B)\,.
\end{equation*}
This is (G4). Under the Riesz identifications $\mathbf J$ is skew-adjoint and~$\mathbf L$ bounded and self-adjoint.

Write~$R(\mathbb B)$ for the range of~$\mathbb B$. The Hamiltonian theorem now gives generation, the invariant splitting, energy orthogonality, and
\begin{equation*}
 \dim E^{\mathrm u}=\dim E^{\mathrm s}
 =n^-(\mathbb L|_{R(\mathbb B)})
 =2\sum_{k\ge1}n^-(\mathbb L_k)=2\sum_{k\ge1}n^-(Q_k)\,.
\end{equation*}
By Lemma~\ref{ragab}, restriction to the range excludes exactly the axial mean. The factor two counts the real phases, and the last equality follows from~\eqref{eq:congruence}. The identity
\begin{equation*}
 Q_{k+1}(g)-Q_k(g)=\epsilon^2(2k+1)\int_I b^2|g|^2\,\frac{dr}{r}
\end{equation*}
shows that the negative indices are nonincreasing for~$k\ge1$. The cutoff in the theorem follows from~\eqref{eq:radforms}. For~$b\in C^2(I)$ the alternative sufficient cutoff $k^2\ge\sup_I(-r^2\mathfrak F)$ follows from~\eqref{defn-F-r} on compactly supported tests and then by density.

\step{Displacement}
We apply~\cite[Theorem~2.2(i),(ii)]{LZ2019} to estimate the group on the center. Under the Riesz identification the velocity block is the identity, hence injective. The first part of the theorem gives a quadratic bound on the full center. Fourier averaging commutes with the blocks, so (G1)--(G4) persist on the mean-free subspace. There~$\mathbb B$ is also onto by Lemma~\ref{ragab}, and the second part of the same theorem gives a linear center bound.

To identify the solutions that grow linearly, write~\mbox{$\widehat u_{1,k}=\mathbb B_k\xi$} for~$k\ne0$ and set~\mbox{$g=r\xi_r$}. We suppress hats on the velocity. Let~$\mathbb B_k'$ denote the dual action, identified with the Hermitian adjoint on complex modes, and recall the displacement operator~$\mathcal A_k$ on~$Y_k$. Using~\mbox{$\xi_z=-g'/(ikr)$} in~\eqref{hamiltonian-RS}, we have
\begin{equation}\label{eq:dwave}
\begin{aligned}
 &\partial_t\xi=u,\qquad \partial_tu=-\mathcal A_k\xi,\qquad
       \mathcal A_k=\mathbb B_k'\mathbb L|_{X_k}\mathbb B_k\,,\\
 &(\mathcal A_k\xi,\xi)_{Y_k}
   =Q_{|k|}(g)+\int_I |ika\xi_\theta+2(q/r)\xi_r|^2\,r\,dr\,.
\end{aligned}
\end{equation}
For each fixed~$k\ne0$, the change of variables
\begin{equation*}
 (g,\xi_\theta)\longmapsto
 \left(g,\xi_\theta+\frac{2q}{ikar}\xi_r\right)
\end{equation*}
is bounded and invertible by~\eqref{eq:hardy}. In these variables the two terms in~\eqref{eq:dwave} act on separate components. Projection onto~$g$ is injective on every negative subspace of the displacement form. Conversely, each negative subspace of~$Q_{|k|}$ lifts to one for~$\mathcal A_k$ by setting the shifted angular component to zero. Thus the bounded self-adjoint operator~$\mathcal A_k$ has the negative index of~$Q_{|k|}$, and polarization gives equality of their nullities. Lemmas~\ref{le2.1} and~\ref{ragab} give a gap on the positive spectral subspace of~$\mathcal A_k$.

At high frequencies we need uniform control. Splitting the radial interval as in Lemma~\ref{le2.1} gives, for any~$\delta>0$,
\begin{equation*}
 |M(g)|\le\delta\int_I |g'|^2\,\frac{dr}{r}
              +C_\delta\int_I |g|^2\,\frac{dr}{r}\,.
\end{equation*}
With $M$ omitted the form in~\eqref{eq:dwave} is equivalent to~$\|\mathbb B_k\xi\|_{X_k}^2$ uniformly in~$k$. The relative bound of~$M$ is at most $C(\delta+C_\delta/k^2)$. Choosing $\delta$ small and then~$|k|$ large yields
\begin{equation}\label{eq:highwave}
 c_2 k^2\|\xi\|_{Y_k}^2\le(\mathcal A_k\xi,\xi)_{Y_k}
                      \le C_2 k^2\|\xi\|_{Y_k}^2\,.
\end{equation}
For~$m\in X_k$, $\mathbb B_k'\mathbb L|_{X_k}m=\mathcal A_k\mathbb B_k^{-1}m$. For sufficiently large~$|k|$, self-adjointness and~\eqref{eq:highwave} bound the spectrum of~$\mathcal A_k$ between~$c_2 k^2$ and~$C_2 k^2$. Hence~\eqref{eq:modalB} gives
\begin{equation*}
 \frac{c_2}{C_1}|k|\,\|m\|_{X_k}
 \le\|\mathcal A_k\mathbb B_k^{-1}m\|_{Y_k}
 \le\frac{C_2}{c_1}|k|\,\|m\|_{X_k}\,.
\end{equation*}
Fourier truncations converge in the graph norm of~$\mathbb B$, so $f\in D(\mathbb B')$ exactly when the modal adjoint values are square summable. Together with Lemma~\ref{ragab} this proves the domain assertion for~$\mathbf J\mathbf L$ and equivalence of its graph norm with~$\|(u_1,u)\|_{\mathbf X}+\|\partial_z(u_1,u)\|_{\mathbf X}$.

The tests following~\eqref{u1u2} form a core for the generator. We first truncate the axial Fourier series. On these finitely many modes approximate $\varphi$ and~$ru_r$ in the magnetic norm, recovering $u_z$ from~\eqref{eq:div} on~$k\ne0$. Approximate $u_\theta$ and the mean of~$u_z$ in~$L^2$. For each smooth radially compact approximant $\varphi_n$, choose $B_{\theta,n}$ smooth of compact radial support within $1/n$ in~$L^2$ of
\begin{equation*}
 \zeta-\frac{q+rq'}{ar^2}\varphi_n\,.
\end{equation*}
All approximants can use the same truncated frequencies. This gives graph convergence without a global bound on~$q+rq'$.

\step{The center}
On $\ker(\mathcal A_k+\lambda^2)$, $\lambda>0$, the graphs $u=\pm\lambda\xi$ give $e^{\pm\lambda t}$. The energy pairing of~$(\xi,\lambda\xi)$ and~$(\widetilde\xi,-\lambda\widetilde\xi)$ in these coordinates equals $-2\lambda^2(\xi,\widetilde\xi)_{Y_k}$. These graphs account for the whole index~\eqref{eq:count}. The branch~$u=-\lambda\xi$ decays forward in time and~$u=\lambda\xi$ decays backward. Taking the smallest positive~$\lambda$ and using equivalence of norms on the finite-dimensional sum gives~\eqref{estimate-stable-unstable}. The other spectral subspaces of~$\mathcal A_k$ are energy-orthogonal to these graphs.

On the positive spectral subspace of~$\mathcal A_k$ the conserved energy defines a norm
\begin{equation*}
 \bigl(\|u\|_{Y_k}^2+(\mathcal A_k\xi,\xi)_{Y_k}\bigr)^{1/2}
 \quad\text{equivalent to}\quad
 \bigl(\|u\|_{Y_k}^2+\|\mathbb B_k\xi\|_{X_k}^2\bigr)^{1/2}\,.
\end{equation*}
The equivalence is uniform in~$k\ne0$ by~\eqref{eq:modalB},~\eqref{eq:highwave} and the spectral gaps at the finitely many remaining frequencies. The solutions on these positive spectral subspaces and the stationary mean~$(\mathbb B_0=0)$ form~$E^{\mathrm b}$. On the kernel of the displacement operator, we have
\begin{equation*}
 (\xi(t),u(t))=(\xi(0)+tu(0),u(0)),\qquad \xi(0),u(0)\in\ker\mathcal A_k\,.
\end{equation*}
In real variables these pairs form~$E^J$. Only finitely many modes contribute, proving~\eqref{eq:center}. The Laplace transforms of the forward and backward center groups give the center resolvent off the imaginary axis, leaving only the real eigenvalues found above.

\step{Threshold}
A nonzero test supported where~\mbox{$G>0$} has~\mbox{$M(g)>0$}, while~\mbox{$G\le0$} implies~\mbox{$M\le0$}. By Lemma~\ref{le2.1}, the form~$M$ is compact in the~$D_1$ inner product. If the supremum in~\eqref{eq:dispthreshold} is positive, it is the largest eigenvalue of the operator representing~$M$ in this inner product. At threshold a maximizer lies in~$\ker Q_1$. Canceling the angular square gives a nonzero element of~$\ker\mathcal A_1$. For zero initial displacement, we obtain linear growth by taking this kernel element and its conjugate mode as the initial velocity. Below threshold~\mbox{$n^-(Q_1)>0$}. Above threshold,
\begin{equation}\label{eq:strictQ}
 Q_k(g)\ge(\epsilon^2-\epsilon_{\min}^2)D_k(g)\qquad(k\ge1)
\end{equation}
since~$D_k\ge D_1$. This excludes both exponential and linear growth.
\end{proof}

\subsection{Physical variables and the critical mode}\label{sec:physical}
For the analysis in physical variables, we assume~$C^1$ profiles and keep~$q,b$ fixed as~$\epsilon$ varies. When~$R_2=\infty$, including the case~$R_1=0$, we impose~\eqref{eq:decay} on~$w_0$ and~$b_0-b_\infty$ for some~$b_\infty>0$, with~$a_0=\epsilon b_0$ and~$a_\infty=\epsilon b_\infty$ for~$\epsilon\ne0$. By~\eqref{eq:shear}, the change of variables~\eqref{u1u2} identifies~$\mathbf X$ with the subspace of~$\HH^0$ of zero perturbation flux when~$R_2<\infty$, and with all of~$\HH^0$ when~$R_2=\infty$.

Let~$F_k$ and~$T_k$ be the restrictions of the force and induction operators in~\eqref{linearized-cylindrical-general} to the~$k$th mode. For~$k\ne0$, we have
\begin{equation*}
 B=T_k\xi=ika\xi+(q/r-q')\xi_r\ee_\theta-a'\xi_r\ee_z,\qquad
 (rB_r)'+ikrB_z=ika\big[(r\xi_r)'+ikr\xi_z\big]\,.
\end{equation*}
Thus~$\xi$ is solenoidal and tangent if and only if~$B$ is solenoidal and tangent. We first solve for~$\xi_r=B_r/(ika)$ and then for~$\xi_\theta,\xi_z$. For fixed~$\epsilon\ne0$, the coefficients~$a$,~$1/a$,~$q/r-q'$ and~$a'$ are bounded. Using~$T_k$ and its triangular inverse, we have
\begin{equation*}
 c|k|\,\|\xi\|_{Y_k}\le\|T_k\xi\|_{Y_k}\le C|k|\,\|\xi\|_{Y_k}
 \qquad (|k|\ge1,\ \xi\in Y_k)\,,
\end{equation*}
with~$c,C$ independent of~$k$. In particular,
\begin{equation}\label{eq:correspond}
 g=r\xi_r,\qquad \varphi=ag,\qquad
 \zeta=ika\xi_\theta+2(q/r)\xi_r,\qquad u_1=\mathbb B_k\xi\,.
\end{equation}
In the product~$F_kT_k$ the terms containing~$a'$ cancel, and we obtain the negative of the static displacement operator
\begin{equation}\label{eq:FT}
 F_kT_k=\PP
 \begin{pmatrix}
 A_B-k^2a^2&-2ikaq/r&0\\
 2ikaq/r&-k^2a^2&0\\
 0&0&-k^2a^2
 \end{pmatrix}\Big|_{Y_k}=-\mathcal A_k\,.
\end{equation}
To prove the last equality, we use the fact that the matrix is Hermitian. Its quadratic form on~$Y_k$ is
\begin{equation}\label{eq:horizontal}
 \int_I\left[A_B|\xi_r|^2+4\operatorname{Re}\big(ika(q/r)\xi_r\overline{\xi_\theta}\big)
                       -k^2a^2|\xi|^2\right]r\,dr=-(\mathcal A_k\xi,\xi)_{Y_k}
\end{equation}
by~\eqref{eq:drives} and~\eqref{eq:dwave}. On the axial mean,~$u_r=B_r=0$. The projection~$\PP$ annihilates the remaining radial force since every solenoidal tangent test has zero mean radial component after rotation averaging. Thus the mean is stationary. On a bounded cylinder, a constant axial magnetic field accounts for any perturbation flux.

The change of variables~\eqref{u1u2} and its inverse commute with axial differentiation. Thus the domain of the generator, the instability index, and the invariant splitting carry over to the physical variables. When~$R_2<\infty$, the bounded part also contains the stationary flux component. The finite-dimensional summand in~\eqref{eq:center} gives~\eqref{eq:sharpcenter} for~$s=0$. This proves the~$L^2$ part of Corollary~\ref{exp_dychotomy}. We prove the higher-order bounds in Sect.~\ref{nonlinearinstability}.

Under~\eqref{eq:weakends} alone, the change of variables~\eqref{u1u2} can be unbounded. On a disk, take~\mbox{$a=b=1$} and, for~$r>0$,~$q=r^2(2+\sin r^{-3})>0$. Then
\begin{equation*}
 q+rq'=3q-3r^{-1}\cos r^{-3},\qquad r^2G=2q(q+rq')=O(r)\,.
\end{equation*}
For a smooth cutoff~$\chi$ equal to one near zero and zero near the outer wall,~$\varphi=\chi r^2\cos z$ lies in~$Z$. However,~$\int_0^c\cos^2(r^{-3})\,dr/r=\infty$. Thus~$(\varphi,0)\in X$ with~$\zeta=0$ gives~$B_\theta\notin L^2$ upon inverting~\eqref{u1u2}.

Invertibility of~$T_k$ also depends on axisymmetry. On a bounded annulus, take~$q=r$,~$a=1$ and~$\chi=f(r)\cos(z-\theta)$ with~$0\ne f\in C_c^\infty(I)$. Since~$H_0\cdot\nabla\chi=0$, the field~$\chi H_0$ is solenoidal and tangent. It has nonzero axial frequencies and satisfies~$T(\chi H_0)=0$.

\step{The radial equation}
To study the critical mode, we reduce the displacement equation to a scalar radial equation. For~$k\ne0$ and~$\nu\ge0$, put~$\mathscr D_\nu=\nu+k^2a^2$. With~$g=r\xi_r\in H^r_{mag}$ fixed, we minimize the form of~$\mathcal A_k+\nu$ over~$\xi_\theta$. Denote the minimizer by~$\xi_\theta^{\min}$ and the minimum by~$\mathcal S_{k,\nu}(g)$. Then
\begin{equation}\label{eq:reduction}
\begin{aligned}
 \xi_\theta^{\min}&=\frac{2ika(q/r)}{\mathscr D_\nu}\xi_r\,,\\
 \mathcal S_{k,\nu}(g)&=\int_I\left[\frac{\mathscr D_\nu}{k^2}|g'|^2+
        \left(\mathscr D_\nu-A_B-\frac{4k^2a^2K_B}{\mathscr D_\nu}\right)|g|^2\right]\frac{dr}{r}\,.
\end{aligned}
\end{equation}
Indeed, completing the square gives
\begin{equation*}
 ((\mathcal A_k+\nu)\xi,\xi)_{Y_k}
 =\mathcal S_{k,\nu}(g)+\int_I\mathscr D_\nu|\xi_\theta-\xi_\theta^{\min}|^2\,r\,dr\,.
\end{equation*}
By polarization, $\ker(\mathcal A_k+\nu)$ corresponds bijectively to~$\ker\mathcal S_{k,\nu}$ with~$\xi_\theta=\xi_\theta^{\min}$. The identity~$\mathcal S_{k,0}=Q_{|k|}$ follows without division by the growth rate. For~$\nu\ge0$ the spectral theorem and the completed square give
\begin{equation}\label{eq:maxroot}
 \Lambda_k^2=\left(\sup_{\xi\in Y_k\setminus\{0\}}
                 \frac{-(\mathcal A_k\xi,\xi)_{Y_k}}{\|\xi\|_{Y_k}^2}\right)_+\,,
 \qquad \mathcal S_{k,\nu}\ge0\ \Longleftrightarrow\ \nu\ge\Lambda_k^2\,.
\end{equation}
The kernel condition~$g\in\ker\mathcal S_{k,\nu}$ takes the weak radial form
\begin{equation}\label{eq:pencil}
 r\left(\mathscr D_\nu\frac{g'}r\right)'
 =k^2\left(\mathscr D_\nu-G+\frac{4K_B\nu}{\mathscr D_\nu}\right)g\,,
 \qquad g\in H^r_{mag}\,.
\end{equation}
At~$\nu=\lambda^2>0$, the angular displacement amplitude of a mode~$e^{ikz+\lambda t}$ is~$\xi_\theta^{\min}$ from~\eqref{eq:reduction}. The other amplitudes are
\begin{equation*}
 \xi_r=\frac{g}{r},\quad \xi_z=-\frac{g'}{ikr},\quad u=\lambda\xi,\quad B=T_k\xi,\quad
 W=-\frac{\mathscr D_\nu g'}{k^2r}\,.
\end{equation*}
The axial equation gives~\mbox{$ikW=-\mathscr D_\nu\xi_z$}, and the radial equation reduces to~\eqref{eq:pencil}. In the notation of Bonanno and Urpin~\cite[(11)--(12)]{BU}, the radial velocity amplitude satisfies~\mbox{$v_{1s}=\lambda g/r$} and \mbox{$v_{1s}'+v_{1s}/r=\lambda g'/r$}. Expanding~\eqref{eq:pencil} now gives their radial equation with the squared frequencies~$\omega_A^2,\omega_B^2$ and coefficients
\begin{equation*}
 \omega_A^2=k^2a^2,\qquad \omega_B^2=K_B,\qquad
 \mathscr D_\nu'=2k^2aa',\qquad A_B=2K_B(rq'/q-1)\quad(q\ne0)\,.
\end{equation*}
Equation~\eqref{eq:pencil} also holds at zeros of~$q$. For real~$g$, the real part of the mode has radial velocity proportional to~$\cos kz$ and angular and axial velocities proportional to~$\sin kz$. Smooth profiles give smooth amplitudes in the interior and up to positive finite walls.

\step{Comparison with rotation}
On a bounded annulus take~$b=1$ and a mode~$e^{ikz+\lambda t}$ with~$k\ne0$ and~$\lambda>0$. Put~$D=\lambda^2+k^2\epsilon^2$ and~$g=\widehat\varphi_k/\epsilon$. The rotating equation in~\cite{LWWrot} and the static equation~\eqref{eq:pencil} have the common form
\begin{equation}\label{eq:commonradial}
 \begin{cases}
  \displaystyle D r\left(\frac{g'}r\right)'=k^2\left[D-\mathcal G+\frac{4\lambda^2}{D}\mathcal K\right]g\,,\\[3pt]
  g(R_1)=g(R_2)=0\,.
 \end{cases}
\end{equation}
The table gives the coefficients $\mathcal G$ and $\mathcal K$ for the two equilibria.
\begin{equation*}
 \renewcommand{\arraystretch}{1.18}
 \begin{array}{c|cc}
 (v_0,H_0)&\mathcal G&\mathcal K\\ \hline
 (r\omega\ee_\theta,\epsilon\ee_z)&-r(\omega^2)'&\omega^2\\[2pt]
 (0,q\ee_\theta+\epsilon\ee_z)&r((q/r)^2)'+4(q/r)^2&(q/r)^2
 \end{array}
\end{equation*}
As~$\lambda\downarrow0$, the term containing~$\mathcal K$ in~\eqref{eq:commonradial} tends to zero. Solid rotation gives zero drive, whereas the static field with~$q=\omega_*r$ for a constant~$\omega_*$ gives~$4\omega_*^2$. For positive growth rates we must also compare~$\mathcal K$. Taking~$\omega=-q/r$ makes the two values of~$\mathcal K$ equal and gives
\begin{equation*}
  \mathcal G_{\rm static}-\mathcal G_{\rm rot}=2A_B+4K_B=\frac{4qq'}{r}\,.
\end{equation*}
With this choice of~$\omega$, the radial equations coincide for all~$\lambda>0$ if and only if~$q$ is constant.

On the same annulus, allow~$b$ to vary and set~$\omega=-q/r$. Let~$L_{\rm rot}$ be the projected linearization of~\eqref{EPM} at~$(r\omega\ee_\theta,a\ee_z)$ on perturbations~$(v-r\omega\ee_\theta,H-a\ee_z)$. We recover this operator from~\cite{LWWrot} by reconstructing the poloidal field via~\eqref{eq:gauge} and applying~$\PP$ to the velocity equation. Let~$\Pi$ exchange only~$u_\theta$ and~$B_\theta$. For smooth axisymmetric solenoidal pairs tangent to the walls, we have
\begin{equation}\label{eq:exchange}
  \Pi L_{mhd} U-L_{\rm rot}\Pi U
       =2q'(-u_r\ee_\theta,B_r\ee_\theta)\,.
\end{equation}
The shear coefficients in the rotating equations are~\mbox{$-(r^2\omega)'/r=q/r+q'$} and~\mbox{$r\omega'=q/r-q'$}. The radial forces agree since~\mbox{$2\omega=-2q/r$}. For~$C^1$ profiles on this annulus, both linearizations are bounded on~$Y_k\times Y_k$ at each fixed~$k$. Thus~\eqref{eq:exchange} extends to this space by density.

For constant~$q=q_0$, the shifted azimuthal velocity in~\cite{LWWrot} becomes~\mbox{$B_\theta+q_0\varphi/(ar^2)$} after the exchange, exactly the shifted variable of~\eqref{u1u2}. If also~$b\in C^3([R_1,R_2])$ and the perturbed field has the same axial flux as the equilibrium, then~$\varphi(R_1,z)=\varphi(R_2,z)=0$, and the linear trichotomy and the index follow from~\cite[Theorem~1.2]{LWWrot}. At quadratic order~$\Pi$ reverses the radial force~$(u_\theta^2-B_\theta^2)/r$. Its~$z$-dependent part cannot be absorbed into the pressure, so the nonlinear correspondence fails.

We now drop the restriction~$\omega=-q/r$ and compare only the marginal forms. For general~$q,b$, put~$g=\widehat\varphi_k/a$ on a nonzero mode. For an interior test at frequency~$k\ge1$, substituting~$\widehat\varphi_k=\epsilon b g$ in the rotating form of~\cite{LWWrot} gives the bending energy~$\epsilon^2 D_k(g)$ in~\eqref{eq:radforms} with drive~$-r(\omega^2)'$. On a bounded annulus with smooth profiles, it follows by density that the two marginal forms agree on the zero-trace radial space for every~$k\ge1$ if
\begin{equation*}
  \omega(r)^2=C-\int_{R_1}^r G(s)\,\frac{ds}{s}>0
\end{equation*}
with~$C$ sufficiently large. The two problems then have the same thresholds and negative indices. In general, this choice changes~$\mathcal K$, so growth rates require a separate calculation.

\begin{proof}[Proof of Corollary~\ref{cor:onset}]
For two kernel elements $g,h$ of~$\mathcal S_{k,\nu}$, equation~\eqref{eq:pencil} in the area variable~$y=r^2/2$ gives
\begin{equation*}
 \partial_y(\mathscr D_\nu\partial_y g)
   =\frac{k^2}{2y}\left(\mathscr D_\nu-G+
                 \frac{4K_B\nu}{\mathscr D_\nu}\right)g,\qquad
 \partial_y\big[\mathscr D_\nu(h\partial_y g-g\partial_y h)\big]=0\,.
\end{equation*}
The fluxes~$\mathscr D_\nu\partial_y g$ and~$\mathscr D_\nu\partial_y h$ are locally~$H^1$ in the interior. At an axis the inner trace and~$g_y\in L^2$ give~$g=O(\sqrt y)$. Since~$G,K_B$ are bounded and~$\mathscr D_\nu$ is bounded away from zero,~$(\mathscr D_\nu g_y)_y=O(y^{-1/2})$. Thus the flux has a finite limit at the axis. Since~$\mathscr D_\nu$ is continuous and positive there,~$g_y$ has a finite limit as~$y\downarrow0$ and~$g=O(y)$. In particular, the reconstructed radial and angular displacements are~$O(r)$ there.

On $J=(y_1,y_1+\ell)$ the constant Wronskian satisfies
\begin{equation*}
 |\mathscr D_\nu(h\partial_y g-g\partial_y h)|
 \le C\|\partial_y h\|_{L^2(J)}\|\partial_y g\|_{L^2(J)}\longrightarrow0
 \quad(\ell\downarrow0)
\end{equation*}
by averaging and the zero inner traces. By uniqueness for the first-order system in~$(g,\mathscr D_\nu\partial_y g)$, the two solutions are linearly dependent. At threshold, a maximizer in~\eqref{eq:dispthreshold} gives a nontrivial kernel at~$k=1$. The strict increase of~$Q_k$ excludes a nontrivial kernel for~$|k|\ge2$. Displacement and velocity each contribute two real phases in~\eqref{eq:dwave}.
For~$k=1$, take~$0\ne\xi\in\ker\mathcal A_1$. By~\eqref{eq:FT} and the injectivity of~$T_1$, we have
\begin{equation*}
 L_{mhd}(\xi,0)=(0,T_1\xi)\ne0,\qquad
 L_{mhd}^2(\xi,0)=(-\mathcal A_1\xi,0)=0\,.
\end{equation*}
Adding the conjugate mode gives a real solution growing linearly in time. On a bounded annulus with constant~$q$ and~$b\in C^3([R_1,R_2])$, \eqref{eq:exchange} transfers the chain to the rotation~\mbox{$\omega=-q/r$}.

Set~$s_0=\epsilon_{\min}^2$ and~$s=\epsilon^2$. Let~$C(s,\nu)$ represent~$\mathcal S_{1,\nu}$ in the~$D_1$ inner product. Since~$K_B,G$ are bounded and~$\nu+sb^2$ stays away from zero near~$(s_0,0)$, this operator depends analytically on~$(s,\nu)$ in operator norm. By Lemma~\ref{le2.1},~$C(s_0,0)$ is~$s_0\mathrm{Id}$ minus a compact self-adjoint operator. It is nonnegative with kernel spanned by~$g_c$, hence coercive on~$g_c^\perp$. Let~$P$ be the orthogonal projection onto~$g_c^\perp$. Solving the complementary equation, we set
\begin{equation*}
 w=-\big(PC(s,\nu)|_{g_c^\perp}\big)^{-1}PC(s,\nu)g_c,\qquad
 H(s,\nu)=(C(s,\nu)(g_c+w),g_c)_{D_1}\,.
\end{equation*}
Then~$w(s_0,0)=0$. Since~$C(s_0,0)g_c=0$, the terms containing derivatives of~$w$ vanish in the first derivatives of~$H$ at that point. Formula~\eqref{eq:pencil}, or equivalently~\eqref{eq:reduction}, gives
\begin{equation*}
 H_s=D_1(g_c),\qquad
 H_\nu=\int_I\left[|g_c'|^2+\left(1+\frac{4K_B}{s_0b^2}\right)|g_c|^2\right]\frac{dr}{r}>0\,.
\end{equation*}
The implicit function theorem applied to~$H=0$ gives the expansion in~\eqref{eq:onset} for~$\nu$, which is positive just below threshold. At threshold~$Q_2$ is strictly positive. In the~$D_2$ inner product the same compactness argument gives coercivity, which persists for~$s$ near~$s_0$. Monotonicity excludes all higher modes. The gap on~$g_c^\perp$ allows at most one negative direction for~$Q_1$. Hence~$\nu=\Lambda(\epsilon)^2$.
\end{proof}

\subsection{Growth rates in a weak axial field}
By Theorem~\ref{linearstability}, if~$\Lambda_k>0$ for some~$k\ne0$, then~$\Lambda_1>0$. The index alone does not determine which wave number grows fastest. We therefore compare the limit at fixed~$k$ with the limit of the maximum over~$k$. At~$\epsilon=0$ we use the purely toroidal linearization directly, since~\eqref{u1u2} requires a nonzero axial field.

\begin{proof}[Proof of Theorem~\ref{thm:weaklimit}]
\step{Fixed frequency}
At~$\epsilon=0$ direct differentiation in~\eqref{linearized-cylindrical-general} gives
\begin{equation*}
 (B_r)_t=(B_z)_t=0,\qquad (B_\theta)_t=(q/r-q')u_r,\qquad
 u_{tt}=\PP(A_B u_r\ee_r)\,.
\end{equation*}
The operator on the right of the velocity equation is compact and self-adjoint on~$Y_k$. Indeed, for~$g=ru_r$ the map $g\mapsto A_Bg$ from~$H^r_{mag}$ to~$L^2(dr/r)$ is compact. At the axis use
\begin{equation*}
 \int_0^\rho |g|^2\,\frac{dr}{r}\le
 \frac{\rho^2}{4}\int_0^\rho|g'|^2\,\frac{dr}{r}
\end{equation*}
from Sect.~\ref{sec:hardy}. At infinity $A_B\to0$ by~\eqref{eq:decay}, and elsewhere Rellich compactness applies. A velocity eigenvector at~$\lambda^2>0$ gives a growing mode with~$B_r=B_z=0$, $B_\theta=(q/r-q')u_r/\lambda$, and conversely.

At fixed $k$ the matrix in~\eqref{eq:FT} gives
\begin{equation*}
 \|-\mathcal A_k-\PP(A_B(\,\cdot\,)_r\ee_r)\|_{Y_k\to Y_k}
 \le C(|k\epsilon|+k^2\epsilon^2)\,.
\end{equation*}
The positive part of the spectral supremum in~\eqref{eq:maxroot} is continuous in the operator norm. This proves the first equality in~\eqref{eq:fixedlimit}. For the second, take~\mbox{$0\ne\chi\in C_c^\infty(I)$} and set~\mbox{$u=(\chi,0,-(r\chi)'/(ikr))$}. As~$|k|\to\infty$, its Rayleigh quotient converges to the weighted~average
\begin{equation*}
 \frac{\int_I A_B|\chi|^2r\,dr}{\int_I|\chi|^2r\,dr}\le\sup_I(A_B)_+\,.
\end{equation*}
All quotients obey this upper bound. Shrinking the support about any point where~$A_B>0$ proves the reverse bound.

\step{Varying frequency}
For~$\sigma=|ka(r)|$ the larger horizontal eigenvalue in~\eqref{eq:FT} is the expression in braces in~\eqref{eq:weaklimit}. It dominates the vertical eigenvalue $-\sigma^2$. Hence~\eqref{eq:horizontal} bounds every trial quotient by~$\sup_I\mathcal M\ge0$.

Complex conjugation gives~$\Lambda_{-k}(\epsilon)=\Lambda_k(\epsilon)$. For the lower bound fix an interior point~$r_0$ and~$\sigma\ge0$. Write~$\lceil x\rceil$ for the least integer greater than or equal to~$x$. Choose integers~$k$ with~$|k|\to\infty$ and~$k\epsilon\to\sigma/b(r_0)$, taking~$|k|=\lceil|\epsilon|^{-1/2}\rceil$ when~$\sigma=0$. Let~$(c_1,c_2)$ be a unit eigenvector for the larger horizontal eigenvalue at~$r_0$ with~$ka$ replaced by~$\sigma$. Choose a real smooth cutoff~$\chi$ supported near~$r_0$ with~$\int|\chi|^2 r\,dr=1$ and set
\begin{equation*}
 \xi_r=c_1\chi,\qquad \xi_\theta=c_2\chi,\qquad
 \xi_z=-\frac{c_1(r\chi)'}{ikr}\,.
\end{equation*}
For fixed $\chi$, $|k|$ tends to infinity and
\begin{equation*}
 \|\xi\|_{Y_k}^2=1+O_\chi(k^{-2}),\qquad
 \int_I k^2a^2|\xi_z|^2r\,dr=O_\chi(k^{-2}),\qquad
 ka\longrightarrow\sigma b/b(r_0)
\end{equation*}
with uniform convergence in the last limit. Letting~$|\epsilon|\downarrow0$ and then shrinking the support to~$r_0$, we obtain the chosen eigenvalue as the limit of the quotient. Since the quotient is at most $\Lambda(\epsilon)^2$, taking the supremum over $r_0,\sigma$ proves the lower bound without assuming an interior maximizer.

If~$K_B=0$, then~$A_B=0$. For~$K_B>0$, the maximum in~\eqref{eq:weaklimit} occurs at
\begin{equation*}
 \sigma^2=\left(K_B-\frac{A_B^2}{16K_B}\right)_+\,.
\end{equation*}
Substitution gives the three cases in the theorem.
\end{proof}

For a uniform axial profile on a bounded annulus, the fixed-frequency limit under Michael's stability condition agrees with the result of Howard and Gupta~\cite[p.~475]{HG}. To compare~\eqref{eq:weaklimit} with Begelman's local analysis~\cite[(4.10)]{Begelman}, put~$\alpha_B=rq'/q$ and~$s=\sigma^2/K_B$ where~$q\ne0$. The expression in braces in~\eqref{eq:weaklimit} divided by~$K_B$ is
\begin{equation*}
 \alpha_B-1-s+\sqrt{(\alpha_B-1)^2+4s}\,.
\end{equation*}
In Begelman's notation, let~$\nu_{\rm loc}$ denote the smaller root for the dimensionless squared frequency,~$\gamma$ the adiabatic index and~$\beta$ the plasma beta. Put~$d_{\rm loc}=\gamma\beta/2$. For axisymmetric modes,~$s=(kar/q)^2$ when~$\sigma=|ka|$. For fixed~$s>0$, the expression above is the leading term of~$-d_{\rm loc}\nu_{\rm loc}$ for large~$\beta$ and a small ratio of radial to axial wave numbers. The upper bound and localized solenoidal tests in the proof of Theorem~\ref{thm:weaklimit} give the global limit in the periodic cylinder.

\begin{example}\label{ex:disk}
On the disk~$0\le r<R<\infty$, take~$b=1$ and~$q=\omega_*r$ with~$\omega_*\ne0$. The axial current~$j_z=2\omega_*$ is constant. For~$\epsilon\ne0$,~$k\ne0$ and~$\nu=\lambda^2$, let~$\mu$ denote the radial spectral parameter. With~$g(0)=0$ as required by~$H^r_{mag}$, the kernel equation of~\eqref{eq:reduction} on~$0<r<R$ becomes
\begin{equation*}
 -g''+\frac{g'}r=\mu g,\qquad
 \mu=k^2\left(\frac{4k^2\epsilon^2\omega_*^2}{(\lambda^2+k^2\epsilon^2)^2}-1\right)\,,
 \qquad g(R)=0\,.
\end{equation*}
For~$g\ne0$, testing in~$dr/r$ gives~$\mu\int |g|^2\,dr/r=\int |g'|^2\,dr/r>0$. With~$g=rf$, the equation for~$f$ is Bessel's equation of order one in~$\sqrt\mu\,r$.
The singular solution violates~$g(0)=0$~\cite{DLMF}. Thus~$g$ is proportional to~$rJ_1(\sqrt\mu\,r)$, where~$J_1$ is the Bessel function of the first kind of order~one. Let~$j_{1,n}$ be its~$n$th positive zero and set~$\mu_n=j_{1,n}^2/R^2$. Let~$\lambda_{k,n}>0$ denote the growth rate on the~$n$th radial branch at frequency~$k$ when it exists. The rates and threshold are
\begin{equation}\label{eq:disk}
 \lambda_{k,n}^2=\frac{2k^2|\epsilon\omega_*|}{\sqrt{k^2+\mu_n}}-k^2\epsilon^2
 \quad\text{when positive},\qquad
 \epsilon_{\min}=\frac{2|\omega_*|}{\sqrt{1+\mu_1}}\,.
\end{equation}
Indeed the largest cutoff in~$|\epsilon|$ occurs at~$|k|=n=1$. The axis condition replaces the inner wall condition in the annular dispersion relation of~\cite{BU}.

For $0<|\epsilon|<\epsilon_{\min}$, the first radial branch at $k=1$ satisfies $\lambda_{1,1}^2=|\epsilon|(\epsilon_{\min}-|\epsilon|)$. Since~$4\omega_*^2/\epsilon_{\min}^2=1+\mu_1$, the denominator in~\eqref{eq:onset} is~$2D_1(g_c)$. In the weak-field limit, taking~$n=1$ and~$|k\epsilon|\to|\omega_*|$ in~\eqref{eq:disk} realizes the limit~$\omega_*^2$ in~\eqref{eq:weaklimit}, even though every fixed wave number has limiting rate zero.

At~$\epsilon=0$, $q'=q/r$ and~$A_B=0$, so~\eqref{linearized-cylindrical-general} gives~$B_t=0$ and~$u_{tt}=0$. A nonzero purely azimuthal magnetic perturbation on~$k\ne0$ gives linear growth since~$u_t=-2\omega_*\PP(B_\theta\ee_r)\ne0$. Indeed, a nonzero radial field at this frequency cannot be a gradient.

On the same disk, two distinct positive axial wave numbers can attain the maximal growth rate. Take
\begin{equation*}
 |\epsilon|=\frac{2|\omega_*|}{3}
 \left(\frac4{\sqrt{4+\mu_1}}-\frac1{\sqrt{1+\mu_1}}\right)\,.
\end{equation*}
Write~$x=k^2$. Let~$\mathscr R(x)$ denote the right side of the formula for~$\lambda_{k,1}^2$ in~\eqref{eq:disk}. Then
\begin{align*}
 \mathscr R(x)&=\frac{2|\epsilon\omega_*|x}{\sqrt{x+\mu_1}}-\epsilon^2x\,,\\
 \mathscr R''(x)&=-\frac{|\epsilon\omega_*|(x+4\mu_1)}{2(x+\mu_1)^{5/2}}<0
 \qquad (x\ge0)\,.
\end{align*}
We have~$\mathscr R(1)=\mathscr R(4)$ and~$\mathscr R(0)=0$. By strict concavity, the common value is positive and~$\mathscr R(x)<\mathscr R(4)$ for~$x>4$. At each fixed $k\ne0$, the right-hand side of~\eqref{eq:disk} for $\lambda_{k,n}^2$ decreases strictly with~$n$. Thus~$\dim_{\mathbb R}\mathcal D_\Lambda=4$. To prescribe the direction in Theorem~\ref{nonlinearunstable}, we must control both phases of the displacement at both wave numbers.
\end{example}

Take~$\epsilon\ne0$ and keep~$R,\mu_1$ from Example~\ref{ex:disk}, allowing smooth variable profiles. Vladimirov, Moffatt, and Ilin studied periodic variations and variations decaying in~$z$. For $v_0=0$ and $H_0=q\ee_\theta+a\ee_z$, their pointwise test in the latter case~\cite[Example~3.2, (3.62)]{VMI} reads
\begin{equation*}
 \frac{\mu_1}{r^2}
 +\frac{1}{2ra^2}\left(\frac{(a^2)'}r\right)'
 -\frac{(a')^2}{r^2a^2}-\frac{(r^2q^2)'}{r^5a^2}
 =\frac{\mu_1}{r^2}+\mathfrak F(r)\ge0\,.
\end{equation*}
For the periodic problem, set~$f=ag$. By~\eqref{defn-F-r},~\eqref{eq:congruence} and the Rayleigh quotient for~$\mu_1$, we obtain, first on interior tests and then by density,
\begin{equation*}
 Q_1(g)=\int_0^R\left[|f'|^2+(1+r^2\mathfrak F)|f|^2\right]\frac{dr}{r}
 \ge\int_0^R(1+\mu_1+r^2\mathfrak F)|f|^2\,\frac{dr}{r}\,.
\end{equation*}
Thus the pointwise test gives~$Q_1(g)\ge\int_0^R|f|^2\,dr/r$. For~$q=\omega_*r$, $b=1$ and~$\epsilon\ne0$, comparison with~\eqref{eq:disk} gives
\begin{align*}
 \text{the pointwise test holds}
   &\quad\Longleftrightarrow\quad \epsilon^2\mu_1\ge4\omega_*^2\,,\\
 \text{no exponential growth in the periodic cylinder}
   &\quad\Longleftrightarrow\quad \epsilon^2(1+\mu_1)\ge4\omega_*^2\,.
\end{align*}
The extra~$1$ is~$k^2$ at the first axial frequency. Equality in the second line gives linear growth by Corollary~\ref{cor:onset}.

\subsection{Concentration at the inner wall}
On a bounded annulus, the profile~$q=C/r$ gives zero axial current and~\mbox{$G=0$}. For constant~$q=q_0\ne0$, we have \mbox{$A_B=-2K_B$}, \mbox{$G=2K_B$}, and \mbox{$\mathcal M=K_B/4$}. Theorem~\ref{thm:weaklimit} gives
\begin{equation*}
 \sup_{k\ge1}\lim_{|\epsilon|\downarrow0}\Lambda_k(\epsilon)=0,\qquad
 \lim_{|\epsilon|\downarrow0}\Lambda(\epsilon)=\frac{|q_0|}{2R_1}\,.
\end{equation*}
The maximum of~$\mathcal M$ on the closed interval occurs at the inner wall, where~$g$ must vanish. This boundary condition determines the first correction to the maximal squared rate. We also estimate the projection of displacements supported away from the wall onto the space of fastest displacements.

For general profiles as in Theorem~\ref{thm:weaklimit}, the following description of~\eqref{eq:fastspace} will also be useful in Sect.~\ref{sec:access}. When~$\Lambda>0$,~\eqref{eq:FT} and stationarity of the mean give
\begin{equation*}
 \mathcal D_\Lambda=
 \left\{2\operatorname{Re}\sum_{\substack{k>0\\\Lambda_k=\Lambda}}
       \xi_k(r)e^{ikz}:\ \xi_k\in\ker(\mathcal A_k+\Lambda^2)\right\}\,.
\end{equation*}
The coefficients at~$-k$ are the conjugates of those at~$k$.

\begin{proof}[Proof of Proposition~\ref{prop:wall}]
In the area coordinate~$y=r^2/2$, write~$K_B=q_0^2/(2y)$. In this proof we use~$t$ for the scaled wave number and set
\begin{equation*}
 t=|k\epsilon|,\qquad \ell=|\epsilon|^{2/3},\qquad p=\Lambda(\epsilon)^2\,.
\end{equation*}
By~\eqref{eq:horizontal} and Theorem~\ref{thm:weaklimit},~$p\le\mu$ and~$p\to\mu$. We take~$|\epsilon|>0$ small enough that~$p\ge\mu/2>0$. For~$\nu$ near~$\mu$, write~$\mathscr D_\nu=\nu+t^2b_0^2$ and set
\begin{equation*}
 V_\nu(y,t)=\mathscr D_\nu+2K_B-\frac{4K_B t^2 b_0^2}{\mathscr D_\nu}\,,
 \qquad
 \mathcal S_\nu(t,g)=\int_{I_y}
 \left(\frac{\epsilon^2}{t^2}\mathscr D_\nu|\partial_y g|^2+
              \frac{V_\nu}{2y}|g|^2\right)dy\,.
\end{equation*}
At~$t\in|\epsilon|\mathbb N$, $t>0$, this is~\eqref{eq:reduction} in the new variable. By~\eqref{eq:maxroot}, $\mathcal S_p(t,g)\ge0$ at every such point, with equality for some nonzero~$g$ at every maximizing frequency. By direct calculation, we~have
\begin{equation}\label{eq:wallfactor}
 \mathscr D_\mu V_\mu=(\mathscr D_\mu-K_B)^2+K_B(K_1-K_B),\qquad
 \partial_\nu V_\nu=1+\frac{4K_B t^2 b_0^2}{\mathscr D_\nu^2}\,.
\end{equation}
Thus on~$\overline{I_y}\times[0,\infty)$ the only zero of~$V_\mu$ is~$(y_1,\tscale)$, where~$\partial_\nu V_\nu|_{\nu=\mu}=4$.

\step{Upper bound for the deficit}
Take a lattice point nearest~$\tscale$ and set~$g(y)=\ell^{-1/2} f((y-y_1)/\ell)$ for a test function~$f$ in~\eqref{eq:wallcost}. On the support of the rescaled function, with~$s=(y-y_1)/\ell$, we have
\begin{equation*}
 (\mathscr D_\mu-K_B)^2=O((\ell+|\epsilon|)^2),\qquad
 \frac{K_1-K_B}{\ell}\to\frac{K_1 s}{y_1},\qquad
 \frac{\epsilon^2}{\ell^2}=\ell\,.
\end{equation*}
The limits are uniform there. By~\eqref{eq:wallfactor}, we have
\begin{equation*}
 \frac{\mathcal S_\mu(t,g)}{\ell}\to\int_0^\infty(d_{\rm kin}|f'|^2+d_{\rm pot}\,s|f|^2)\,ds\,,
 \qquad \partial_\nu\mathcal S_\nu(t,g)\to\frac{2}{y_1}
 \quad(p\le\nu\le\mu)
\end{equation*}
uniformly in~$\nu$. Since~$\mathcal S_p(t,g)\ge0$,
\begin{equation*}
 (\mu-p)\inf_{\nu\in[p,\mu]}\partial_\nu\mathcal S_\nu(t,g)
 \le\mathcal S_\mu(t,g)\,.
\end{equation*}
Taking the infimum over $f$ after passage to the limit gives $\limsup(\mu-p)/\ell\le c_*$.

\step{Location of the maximizing wave number}
Take any maximizing~$t$ and choose~$g\in\ker\mathcal S_p(t,\cdot)$ with~$\int_{I_y}|g|^2dy=1$. By the cutoff in Theorem~\ref{linearstability},~$t^2\le\sup_I(G/b^2)$. On this compact range,
\begin{equation*}
 V_\mu(y,t)\ge c\big(y-y_1+|t-\tscale|^2\big)\,.
\end{equation*}
Indeed,~$K_1-K_B$ controls~$y-y_1$, and the positivity and Lipschitz continuity of~$b_0$ give
\begin{equation*}
 |t-\tscale|\le C\big(|\mathscr D_\mu-K_B|+y-y_1\big)\,.
\end{equation*}
Since~$V_p\ge V_\mu-C\ell$ and~$\mathscr D_p\ge\mu/2$, the identity~$\mathcal S_p(t,g)=0$ implies
\begin{equation}\label{eq:wallmoment}
 \frac{\epsilon^2}{t^2}\int_{I_y}|\partial_y g|^2dy+
 \int_{I_y}(y-y_1)|g|^2dy+|t-\tscale|^2\le C\ell\,.
\end{equation}
This first gives~$|t-\tscale|=O(\sqrt\ell)$, so~$t$ stays away from zero. With~$g$ fixed, the derivative bound in~\eqref{eq:wallmoment} gives a uniform bound on~$\partial_t^2\mathcal S_p(\cdot,g)$ near~$\tscale$. Since~$\mathcal S_p(t,g)=0$ and~$\mathcal S_p(t\pm|\epsilon|,g)\ge0$, Taylor expansion about~$t$ at the two adjacent lattice points gives the first estimate below. We then differentiate the form with~$g$ fixed and obtain
\begin{align*}
 |\partial_t\mathcal S_p(t,g)|&\le C|\epsilon|\,,\\
 \partial_t\mathcal S_p(t,g)
 &=O(\ell)+\int_{I_y}\frac{\partial_t V_p(y,t)}{2y}|g|^2\,dy
 =\frac{\partial_t V_\mu(y_1,t)}{2y_1}+O(\ell)\,.
\end{align*}
In the last equality, the change in the multiplier is bounded by~\mbox{$C(y-y_1+\mu-p)$}, so we can apply~\eqref{eq:wallmoment}. By~\eqref{eq:wallfactor}, $\partial_t V_\mu(y_1,\tscale)=0$ and~$\partial_t^2 V_\mu(y_1,\tscale)=6b(R_1)^2>0$. Since~$t\to\tscale$, Taylor expansion at~$\tscale$ gives \mbox{$|t-\tscale|\le C(\ell+|\epsilon|)=O(\ell)$}. This proves the first estimate in~\eqref{eq:wall}.

\step{Lower bound for the deficit}
Set $f_\epsilon(s)=\ell^{1/2}g(y_1+\ell s)$ and extend by zero to the right. By~\eqref{eq:wallmoment},
\begin{equation*}
 \|f_\epsilon\|_{L^2}=1,\qquad
 \int_0^\infty(|f_\epsilon'|^2+s|f_\epsilon|^2)\,ds\le C,\qquad
 \int_M^\infty|f_\epsilon|^2\,ds\le C/M\,.
\end{equation*}
Take a subsequence realizing the lower limit of~$(\mu-p)/\ell$. After further extraction,~$f_\epsilon$ converges weakly in~$H^1_0(0,\infty)$ and strongly in~$L^2(0,\infty)$ by local compactness and the tail bound. In particular the limit has unit~$L^2$ norm. Since~$t-\tscale=O(\ell)$, on each bounded interval the rescaled coefficients of~$\mathcal S_\mu/\ell$ converge uniformly to those in~\eqref{eq:wallcost}. By lower semicontinuity on such intervals and nonnegativity of the integrands,
\begin{equation*}
 \liminf\frac{\mathcal S_\mu(t,g)}{\ell}\ge \frac{2c_*}{y_1}\,.
\end{equation*}
Cutoff and smoothing extend the infimum bound in~\eqref{eq:wallcost} to~$H_0^1$ functions with finite first moment of~$|f|^2$. By~\eqref{eq:wallmoment} the derivative term in~$\partial_\nu\mathcal S_\nu$ is~$O(\ell)$, and the zeroth-order term tends to~$2/y_1$ uniformly for~$p\le\nu\le\mu$. Thus
\begin{equation*}
 \mathcal S_\mu(t,g)=\mathcal S_\mu(t,g)-\mathcal S_p(t,g)
                    =(\mu-p)(2/y_1+o(1))\,.
\end{equation*}
This proves the second assertion of~\eqref{eq:wall}.

To evaluate the infimum, set~$x=(d_{\rm pot}/d_{\rm kin})^{1/3}s$. After unitary dilation the operator becomes $d_{\rm kin}^{1/3}d_{\rm pot}^{2/3}(-\partial_x^2+x)$. The function $h(x)=\operatorname{Ai}(x+a_1)$ satisfies~$h(0)=0$, is positive for~\mbox{$x>0$}, and decays exponentially together with its derivative by~\cite{DLMF}. Since~\mbox{$-h''+xh=|a_1|h$}, integration by parts on compactly supported tests gives
\begin{equation*}
 \int_0^\infty (|f'|^2+x|f|^2-|a_1||f|^2)\,dx
   =\int_0^\infty h^2 |(f/h)'|^2\,dx\ge0\,.
\end{equation*}
Approximating~$h/\|h\|_{L^2}$ in the form norm gives equality at the infimum.

\step{Projection away from the wall}
On~$y\ge y_1+\rho/2$ we have~$V_p/(2y)\ge d_\rho>0$. For~$\gamma>0$ put~$w=\exp(\gamma |k|(y-y_1-\rho/2)_+)$ and test the weak kernel equation with~$w^2g$. \mbox{Taking real parts gives}
\begin{equation*}
 \int_{I_y}\left[\frac{\mathscr D_p}{k^2}|\partial_y(wg)|^2+
 \left(\frac{V_p}{2y}-\frac{\mathscr D_p|\partial_y w|^2}{k^2w^2}\right)|wg|^2\right]dy=0\,.
\end{equation*}
Choose~$\gamma>0$ small enough to keep the second coefficient at least~$d_\rho/2$ in the outer region. Elsewhere~$w=1$ and the negative part is bounded. The identity therefore bounds~$\|wg\|_{L^2}$ and~$|k|^{-1}\|\partial_y(wg)\|_{L^2}$ by~$C_\rho\|g\|_{L^2}$. Since~$|\partial_y w|\le\gamma|k|w$, we obtain
\begin{equation*}
 \|wg\|_{L^2(I_y)}+|k|^{-1}\|w\partial_y g\|_{L^2(I_y)}
 \le C_\rho\|g\|_{L^2(I_y)}\,.
\end{equation*}
Recover~$\xi_r=g/r$, $\xi_z=-\partial_y g/(ik)$ and~$\xi_\theta$ from~\eqref{eq:reduction}. For every maximizing mode, $\|g\|_{L^2(I_y)}\le R_2\|\xi\|_{Y_k}$ and~\eqref{eq:wall} gives~$\tscale/2\le|k\epsilon|\le3\tscale/2$ for sufficiently small~$|\epsilon|>0$. The weight satisfies~$w\ge\exp(\gamma |k|\rho/2)$ on~$\Omega_\rho=\{y\ge y_1+\rho\}$. The modes are orthogonal there, so
\begin{equation*}
 \|P_\Lambda^\xi Y\|_{L^2}
 =\sup_{\xi\in\mathcal D_\Lambda,\ \|\xi\|_{L^2}=1}|(Y,\xi)_{L^2}|
 \le\|Y\|_{L^2}\sup_{\xi\in\mathcal D_\Lambda,\ \|\xi\|_{L^2}=1}
                  \|\xi\|_{L^2(\Omega_\rho)}
 \le C_\rho e^{-c_\rho/|\epsilon|}\|Y\|_{L^2}
\end{equation*}
for~$Y$ supported in~$\Omega_\rho$.
\end{proof}

\step{Comparison with the rotating annulus}
In the original radial coordinate, the first relation in~\eqref{eq:wall} reads
\begin{equation*}
 |k\epsilon|=\frac{\sqrt{3}\,|q_0|}{2R_1 b(R_1)}+O(|\epsilon|^{2/3})\qquad (|\epsilon|\downarrow0)\,.
\end{equation*}
For the rotation law~$\omega=-q_0/r$, the correspondence~\eqref{eq:exchange} gives the same asymptotics~\eqref{eq:wall}. When~$R_1=|q_0|=b=1$, we have~$\tscale=\sqrt3/2$ and~$c_*=12^{-1/3}|a_1|$.

For~$R_1=|q_0|=b=1$ and~$|\omega|=1/r$, we now require the perturbations to decay at infinity in place of an outer wall condition. The corresponding static field has~$r^2G=2$ and~$w_0=q_0/\sqrt{2y}$, violating~\eqref{eq:weakends} and~\eqref{eq:decay}. Write~$K_{i\nu}$ for the modified Bessel function of the second kind of order~$i\nu$. For~$k\ne0$ let~$0<\nu_1<\nu_2<\cdots$ be the positive roots of~$K_{i\nu}(|k|)=0$. Both references number the radial branches from zero. On branch~$n-1$ we denote the factor in equation~(15) of~\cite{RM} by~$A_n=k^2/(1+\nu_n^2)$. It equals~$\varepsilon_{n-1}^2$ in~\cite{LFF}. On the first branch set~$A=A_1$ and take $t=|k\epsilon|$ in the unstable interval. In this comparison, $p$ denotes the squared growth rate on this branch at a given~$k$. The dispersion relation and the large-$|k|$ expansion of~$A$ in both references give
\begin{equation*}
 p=-t^2-A+\sqrt{A^2+4At^2},\qquad
 A=1-2^{2/3}|a_1|\,|k|^{-2/3}+o(|k|^{-2/3})\,.
\end{equation*}
At~$(A,t)=(1,\tscale)$, the derivatives of~$p$ with respect to~$t$ and~$A$ are~$0$ and~$1/4$, respectively. Along the sequence $|\epsilon|=\tscale/|k|$ with $|k|\to\infty$, we have $t=\tscale$ and recover the coefficient of~$|\epsilon|^{2/3}$ in the deficit, namely
\begin{equation*}
 \frac{2^{2/3}}{4}\tscale^{-2/3}|a_1|=c_*\,.
\end{equation*}
For the bounded annulus, Proposition~\ref{prop:wall} also estimates the maximizing integer wave numbers and the projection of displacements supported away from the wall.

\section{The growing modes and their nonlinear evolution}\label{nonlinearinstability}
To prove Theorem~\ref{nonlinearunstable}, we first establish the sharp Sobolev bounds for the linear group in Corollary~\ref{exp_dychotomy}. We choose the initial deformation so that the projection of its generator onto the fastest displacement space has the prescribed direction. We then estimate the nonlinear error up to~$T_\delta$. Throughout this section, we use~$\|\cdot\|_m$ for the Cartesian~$H^m$ norm and the corresponding product norm on pairs. In particular,~$\|\cdot\|_0$ denotes the~$L^2$ norm.

\subsection{Sobolev estimates for the linear group}
If~$\Psi$ is a rotation about the axis, a reflection in a meridian plane or an axial translation, then~$\PP\Psi_*=\Psi_*\PP$ and~$\QQ\Psi_*=\Psi_*\QQ$. Thus both projections commute with~$\partial_z$ on its domain. In general neither commutes with~$\partial_r$. We need the following pressure estimate on both bounded and unbounded cylinders.

\begin{lemma}\label{lem:pressure}
For a vector field~$F\in L^2(\Omega)^3$ and integers~$m\ge1$,
\begin{equation}\label{eq:pressure}
 \|\QQ F\|_m\le C_m\left(\|F\|_0+\|\Div F\|_{m-1}
             +\|F\cdot n\|_{H^{m-1/2}(\partial\Omega)}\right)
\end{equation}
whenever the right side is finite. Omit the last term if there is no wall. In particular $\PP$ and~$\QQ$ are bounded on every $H^s$, $s\ge0$.
\end{lemma}

\begin{proof}
The range of~$\QQ$ is the~$L^2$ closure of gradients of smooth periodic tests with bounded radial support up to the walls. Normalize the approximating potentials to have zero mean on a fixed interior ball. Poincar\'e's inequality on a connected bounded exhaustion gives~$\QQ F=\nabla p$ with~$p$ locally in~$H^1$ up to the walls. By the definition of~$\QQ$, we have
\begin{equation*}
 \int_\Omega(\nabla p-F)\cdot\nabla\phi\,dx=0\qquad\text{for every such test function }\phi\,.
\end{equation*}
Thus~$\Delta p=\Div F$ in~$\Omega$ and~$\partial_n p=F\cdot n$ on the walls in the weak sense.

Conversely, every~$L^2$ gradient of a periodic potential lies in this closure. On an unbounded cylinder, take~$R$ large and let~$p_{A_R}$ be the mean of~$p$ on~$A_R=\{R<r<2R\}$. Subtract this mean before multiplying by a radial cutoff~$\chi_R$ equal to one up to~$R$ and zero past~$2R$, with~$|\nabla\chi_R|\le C/R$. The cutoff error satisfies
\begin{equation*}
 \|(p-p_{A_R})\nabla\chi_R\|_0
 \le CR^{-1}\|p-p_{A_R}\|_{L^2(A_R)}
 \le C\|\nabla p\|_{L^2(A_R)}\to0
\end{equation*}
by Poincar\'e's inequality on the fixed domain obtained by scaling~$x_h$ by~$1/R$ and keeping the axial period fixed. Smooth approximation finishes the argument.

On a unit interior chart or a smooth wall chart~$U$ with a smaller chart~$U'$, we have the local Neumann estimate
\begin{equation*}
 \|\nabla p\|_{H^m(U')}\le C\big(\|\nabla p\|_{L^2(U)}
 +\|\Div F\|_{H^{m-1}(U)}+\|F\cdot n\|_{H^{m-1/2}(U\cap\partial\Omega)}\big)\,.
\end{equation*}
Here one subtracts the mean on~$U$ and lifts the normal data by an $H^{m+1}$ trace extension. To see the derivative count for the homogeneous problem, write~$A$ for the smooth metric coefficients in boundary normal coordinates and~$f$ for the transformed source. The commutator of two operators is~${[S,T]=ST-TS}$. For an order-$j$ tangential derivative $D_T^j$, $1\le j\le m$, the commuted weak equation reads
\begin{equation*}
 \int A\nabla D_T^j p\cdot\nabla\phi
 =-\langle D_T^j f,\phi\rangle
  -\int [D_T^j,A]\nabla p\cdot\nabla\phi\,.
\end{equation*}
Take $\phi$ equal to~$D_T^jp$ times a squared cutoff and move one tangential derivative of~$f$ onto $\phi$. Ellipticity and Cauchy's inequality give
\begin{equation*}
 \|\nabla D_T^j p\|_{L^2(U')}\le
 C\big(\|f\|_{H^{j-1}(U)}+\|\nabla p\|_{H^{j-1}(U)}\big)\,.
\end{equation*}
Use tangential difference quotients to justify this test. Solving for the second normal derivative in the equation and differentiating in increasing order of normal multiplicity recovers the remaining derivatives. Interior charts allow all difference directions.

The finitely many wall charts and a cover by interior charts of bounded overlap have uniform constants. When~$R_1=0$, the axis is covered by interior charts. Summing squares and using $\|\nabla p\|_0\le\|F\|_0$ proves~\eqref{eq:pressure}. The trace theorem and interpolation yield the last assertion.
\end{proof}

For an axisymmetric field~$V$, let~$V_{\rm tor}=V_\theta\ee_\theta$ be its azimuthal part and~$V_{\rm rad}=V_r\ee_r$ the horizontal part of~$V-V_{\rm tor}$. Let~$J$ be the positive quarter turn in the horizontal plane, extended by~$J\ee_z=0$. For integers~$m\ge1$ and a field or pair of fields~$V$, set
\begin{equation*}
 N_m(V)=\|V\|_{m-1}+\|\partial_z V\|_{m-1}\,.
\end{equation*}
To estimate the radial component of a solenoidal field, we use the divergence constraint. To estimate the solenoidal projection of a radial field, we also use the fact that the pressure term is a gradient.

\begin{lemma}\label{lem:gain}
If~$V$ is axisymmetric and solenoidal, and~$F$ is an axisymmetric radial vector, then
\begin{equation}\label{eq:gain}
 \|V_{\rm rad}\|_m\le C_m N_m(V),\qquad
 \|\PP F\|_m\le C_m N_m(F)\,.
\end{equation}
\end{lemma}

\begin{proof}
On axisymmetric fields reflection in a meridian plane, acting on both the coordinates and the vector, reverses precisely the toroidal component. Hence all three component projections are bounded in Cartesian Sobolev spaces. Away from the axis, the identity $\partial_r V_r=-V_r/r-\partial_z V_z$ controls transverse derivatives. All derivatives of the frame are bounded on~$r\ge r_0>0$.

If the axis is present, localize with a smooth radial cutoff~$\chi$ equal to one near it and supported away from the walls. Let the subscript~$h$ denote differentiation in~$(x_1,x_2)$ and set~$\operatorname{curl}_h V=\partial_1V_2-\partial_2V_1$ in Cartesian components. Then
\begin{equation*}
 \Div_h V_{\rm rad}=-\partial_z V_z,\qquad
 \operatorname{curl}_h V_{\rm rad}=0\,.
\end{equation*}
The second equality holds distributionally since the pairing against a rotated gradient is an integral of an angular derivative. For the first, the azimuthal part has zero divergence by the same reasoning. For~$Y=\chi V_{\rm rad}$ extended by zero to the horizontal plane, apply the two-dimensional Fourier identity
\begin{equation*}
 \|\nabla_h Y\|_{m-1}^2=
 \|\Div_h Y\|_{m-1}^2+\|\operatorname{curl}_h Y\|_{m-1}^2
\end{equation*}
using the sum of squared derivative norms. Cutoff terms require only $m-1$ derivatives and~$\partial_zY$ is already controlled. This proves the first bound.

Set $V=\PP F$. Reflection symmetry gives $V_{\rm tor}=0$, and~$N_m(V)\le C_m N_m(F)$ by Lemma~\ref{lem:pressure}. Since~$V-F$ is a gradient and~$F_z=0$,
\begin{equation*}
 \nabla_h V_z=\partial_z(V_{\rm rad}-F)\,.
\end{equation*}
This controls the missing derivatives of~$V_z$ and proves the second estimate. All identities are distributional, so the bounds also give the asserted regularity when only the right sides are finite.
\end{proof}

\begin{proof}[Proof of Corollary~\ref{exp_dychotomy}]
The~$L^2$ assertion was proved after~\eqref{eq:horizontal}. As in~\cite{LWWrot}, we first estimate the axial derivatives. We separate the growth due to radius-dependent axial translations from that on the finite-dimensional generalized zero eigenspace on nonzero axial modes.

\step{The lower-order terms}
Recall~$U=(u,B)$ and~$\omega_B=q/r$. Let~$\mathcal J(u,B)=(B,u)$ exchange the fields. Set~$F_0=2\omega_B J B_{\rm tor}$ and~$D=(\nabla a\cdot B_{\rm rad})\ee_z$. In~\eqref{linearized-cylindrical-general} the pressure gradient is~$\QQ(F_0+2D)$. Indeed,~$a\partial_z B-D$ is solenoidal and tangent, and the azimuthal force is already solenoidal. Write the terms other than~$a\mathcal J\partial_z U$ as~$\mathcal K_0 U$. In components,~$\partial_t U=a\mathcal J\partial_z U+\mathcal K_0 U$ becomes
\begin{equation}\label{eq:decomp}
\begin{cases}
 \partial_t u=a\partial_z B+\PP F_0+D-2\QQ D+(2\omega_B+r\omega_B')J B_{\rm rad}\,,\\
 \partial_t B=a\partial_z u-r\omega_B'J u_{\rm rad}-(\nabla a\cdot u_{\rm rad})\ee_z\,.
\end{cases}
\end{equation}
For smooth profiles, all scalar coefficients are smooth with bounded derivatives by~\mbox{$\omega_B=w_0(y)$}, \mbox{$r\omega_B'=2yw_0'(y)$} and~\eqref{eq:decay}. By~\eqref{eq:gain}, we have
\begin{equation}\label{eq:lower}
 \|\mathcal K_0 U\|_m\le C_m N_m(U)\qquad (U\text{ solenoidal})\,.
\end{equation}
For arbitrary axisymmetric pairs, we define~$\mathcal K_0 U$ by the terms on the right of~\eqref{eq:decomp} other than~$a\mathcal J\partial_z U$. This extension is bounded on~$H^m$.

For~$h,b\in H^{s+2}(I)$ on a bounded annulus with~$R_1>0$ we need the estimates through $m=\lceil s\rceil\ge1$. Since~$s+2\ge m+1$, we have~$a,\omega_B\in H^{m+1}(I)\subset W^{m,\infty}(I)$. For any radial multiplier~$c\in H^j(I)$ and axisymmetric field~$V\in H^j$, with~$1\le j\le m$ an integer, we have
\begin{equation*}
 \|cV\|_j\le C_j\|c\|_{H^j(I)}\|V\|_j\,.
\end{equation*}
Here and below subscripts~$r,z$ on Lebesgue norms specify the integration variables. The term with~$j$ derivatives on~$c$ is bounded by~$C_j\|\partial_r^j c\|_{L^2_r}\|V\|_{L_r^\infty L_z^2}$, since~$r$ is bounded above and away from zero. The embedding~$H^1_r(L_z^2)\hookrightarrow L_r^\infty L_z^2$ controls the second factor. Lower derivatives of~$c$ are bounded. Apply the multiplier estimate to~$a',\omega_B'$ after the radial gain in Lemma~\ref{lem:gain}. For~$\PP F_0$ use the second bound of that lemma. This proves~\eqref{eq:lower} also at finite regularity.

\step{Generation and the projections}
On the ambient space of axisymmetric pairs, the group generated by~$a\mathcal J\partial_z$ acts on~$u\pm B$ by~$z\mapsto z\pm ta(r)$. It is unitary in~$L^2$ and locally bounded and strongly continuous on~$H^m$ by the chain rule and density. An axisymmetric pair~$U\in H^m$ belongs to the generator domain exactly when~$\partial_z U\in H^m$. Necessity follows by distributional differentiation since~$1/a$ is a multiplier, and sufficiency by axial Fourier truncation. Since~$\mathcal K_0$ is bounded,~$a\mathcal J\partial_z+\mathcal K_0$ generates a group on the same space with the same domain.

On each fixed axial mode the generator is bounded in~$L^2$. By uniqueness the group on constrained data agrees with the evolution in~\eqref{linearized-cylindrical-general} and preserves~$\HH^m$. Its generator on~$\HH^m$ is the part of~$a\mathcal J\partial_z+\mathcal K_0$ in this invariant subspace.

By Lemma~\ref{lem:pressure}, rotation averaging followed by~$\PP$ in each component gives a common bounded projection onto the constrained spaces~$\HH^s$. After complexification, Sobolev extension and interpolation of the ranges give
\begin{equation*}
 [\HH^{m-1},\HH^m]_\vartheta=\HH^{m-1+\vartheta},\qquad 0<\vartheta<1\,.
\end{equation*}
Restricting to real fields gives the asserted spaces. The multiplier $1/a$ and the operator $\mathcal K_0$ remain bounded on the intermediate ambient spaces. Distributional differentiation and axial truncation give the same domain characterization there.

On the finitely many modes in the growing, decaying and~$E^J$ components one has $k\ne0$. For real $\lambda$ the multiplier
\begin{equation*}
 (\lambda-ika\mathcal J)^{-1}=\frac{\lambda+ika\mathcal J}{\lambda^2+k^2a^2}
\end{equation*}
is bounded through the orders considered, including at~$\lambda=0$. The equations
\begin{equation*}
 U=(\lambda-ika\mathcal J)^{-1}\mathcal K_0U
 \quad(L_{mhd}U=\lambda U),\qquad
 U=(-ika\mathcal J)^{-1}(\mathcal K_0U-L_{mhd}U)
 \quad(L_{mhd}^2U=0)
\end{equation*}
give one derivative at a time by~\eqref{eq:lower} since~$\partial_z=ik$. For a generalized zero mode, first apply the eigenvector formula to~$L_{mhd}U\in\ker L_{mhd}$, then the second formula to~$U$. Since the corresponding projections are bounded on~$\HH^0$ and have finite-dimensional ranges in~$\HH^s$, they are bounded from~$\HH^0$ into $\HH^s$. They commute with axial translations by the modal construction.

\step{The two sources of center growth}
Let~$P_b$ project onto the bounded center component~$E^{\mathrm b}$ in physical variables, including the stationary mean and any stationary flux component. Take~$U_b$ in its range. The estimate at order zero follows from~\eqref{eq:center}. Assume inductively that, for every~$t\in\mathbb R$, $\|S(t)P_b\|_{\HH^{m-1}\to\HH^{m-1}}\le C_{m-1}(1+|t|)^{m-1}$. Applying the induction hypothesis to~$U_b=P_bU_b$ and~$\partial_z U_b$ gives
\begin{equation*}
 N_m(S(t)U_b)\le C_m(1+|t|)^{m-1}\|U_b\|_m,\qquad U_b=P_b U_b\,.
\end{equation*}
For~$U=S(t)U_b$, applying the horizontal Cartesian derivative~$\partial_h^\beta$, $|\beta|=m$, to~\eqref{eq:decomp} gives
\begin{equation*}
 (\partial_t-a\mathcal J\partial_z)\partial_h^\beta U
 =[\partial_h^\beta,a]\mathcal J\partial_z U+\partial_h^\beta\mathcal K_0 U\,.
\end{equation*}
In each commutator term at least one derivative falls on~$a$, leaving at most~$m-1$ derivatives on~$\partial_z U$. Thus by~\eqref{eq:lower} the right-hand side is bounded in~$L^2$ by~$C_m N_m(U)$. The translations are unitary on all~$L^2$ pairs, including horizontal derivatives that need not be axisymmetric. Integration in time gives
\begin{equation*}
 \|S(t)U_b\|_m\le C_m(1+|t|)^m\|U_b\|_m\,.
\end{equation*}
Derivatives involving $z$ were already included in~$N_m$. The calculation holds first for finite axial sums and then by continuity. Interpolate $S(t)P_b$ and add $P_JU_c+tL_{mhd}P_JU_c$ to obtain~\eqref{eq:sharpcenter}. The norms on the finite-dimensional stable and unstable spaces are equivalent, so~\eqref{estimate-stable-unstable} persists. When~$\Lambda>0$, the unstable space is spanned by eigenvectors with rates at most~$\Lambda$. Together with the center and stable estimates this gives
\begin{equation}\label{linearexponential}
 \|S(t)\|_{\HH^s\to\HH^s}\le C_s e^{\Lambda t}\qquad(t\ge0)\,.
\end{equation}

The exponent~$s$ on the bounded energy part is attained even for a purely axial field. Let~$q=0$ and take a smooth nonconstant~$a$. Choose~$0\ne f\in C_c^\infty(R_1,R_2)$ supported in an interval where~$|a'|$ is bounded away from zero. Then~$u=B=f(r)\cos(z+ta(r))\mathbf e_\theta$ solves~\eqref{linearized-cylindrical-general} with zero pressure perturbation. Here~$P_J=0$ by~\eqref{eq:strictQ}. The energy norm is constant, whereas
\begin{equation*}
 \|\partial_r u(t)\|_{L^2}^2=\|\partial_r u(0)\|_{L^2}^2+
 t^2\|a'(r)f(r)\sin z\|_{L^2}^2\,.
\end{equation*}
For arbitrary $s\ge0$ take the coefficient at~$k=1$ and use $\sigma=a(r)$ as a local coordinate. The amplitude becomes $F(\sigma)e^{it\sigma}$ for a nonzero smooth compactly supported $F$. With~$\widehat F$ the unitary Fourier transform of the zero extension, choose~$M$ with~$\int_{-M}^{M}|\widehat F(\omega)|^2\,d\omega>0$. For~$|t|>2M$,
\begin{equation*}
 \|F e^{it\sigma}\|_{H^s(\mathbb R)}^2
 \ge (|t|/2)^{2s}\int_{-M}^M|\widehat F(\omega)|^2\,d\omega\,.
\end{equation*}
Localization and the smooth coordinate change give the lower bound in~$\HH^s$.
\end{proof}

\subsection{Selecting the fastest displacement}\label{sec:access}
For the rest of this section we assume smooth profiles and~$\Lambda>0$. Let~$P_\Lambda$ be the spectral projection of~$L_{mhd}$ at~$\Lambda$ on pairs~$(u,B)$. The orthogonal projection~$P_\Lambda^\xi$ onto the displacement space~$\mathcal D_\Lambda$ in~\eqref{eq:fastspace} acts on a single field. We first relate these two projections.

\begin{lemma}\label{lem:coupling}
For any smooth axisymmetric solenoidal~$Y$ supported in a compact interior set away from the axis, put~$Y_\Lambda=P_\Lambda^\xi Y$. The velocity and magnetic components~$u_+,B_+$ of the fastest projection satisfy
\begin{equation}\label{eq:direction}
 (u_+,B_+):=P_\Lambda(0,TY)=\frac12(\Lambda Y_\Lambda,TY_\Lambda)\,.
\end{equation}
Before normalization, $Y\mapsto P_\Lambda^\xi Y$ maps each class of generators in Theorem~\ref{nonlinearunstable} onto~$\mathcal D_\Lambda$, even for twists in the prescribed patch. When~$Y_\Lambda\ne0$, both~$u_{+,r}$ and~$B_{+,r}$ are nonzero in~$L^2$.
\end{lemma}
\begin{proof}
By~\eqref{eq:div}, $\widehat Y_{r,0}=0$, so~\eqref{linearized-cylindrical-general} gives $\widehat{TY}_0=0$. On $k\ne0$ the datum $(0,TY)$ corresponds by~\eqref{eq:correspond} to displacement $\widehat Y_k$ and zero velocity. The orthogonal projection of~\eqref{eq:dwave} onto the fastest displacement space gives
\begin{equation*}
 P_\Lambda^\xi \xi(t)=\cosh(\Lambda t)Y_\Lambda,\qquad
 P_\Lambda^\xi u(t)=\Lambda\sinh(\Lambda t)Y_\Lambda\,.
\end{equation*}
Since~$B=T\xi$ on the nonzero modes, the coefficient of~$e^{\Lambda t}$ in~$(u,B)$ is the pair in~\eqref{eq:direction}. All other components have smaller forward growth exponents. In particular
\begin{equation}\label{eq:radlead}
 u_{+,r}=\frac12\Lambda(Y_\Lambda)_r,\qquad
 B_{+,r}=\frac12a\partial_z(Y_\Lambda)_r\,.
\end{equation}
On each contributing mode the displacement is determined by its radial part through~\eqref{eq:div} and~\eqref{eq:reduction}. Hence~$Y_\Lambda\ne0$ implies~$(Y_\Lambda)_r\not\equiv0$. Since only nonzero axial modes occur and~$a$ is bounded away from zero in absolute value, both fields in~\eqref{eq:radlead} have zero axial mean and positive~$L^2$ norm in this case.

\step{Angular twists}
Choose a rectangle compactly contained in~$\mathcal O$ where~$q\ne0$, and a nonnegative~$\chi\in C_c^\infty$ there, positive on a smaller rectangle. On the real space~$\mathcal D_\Lambda$ define the bilinear form
\begin{equation*}
 \mathcal G_\chi(\xi,\widetilde\xi)=\int_\Omega\chi\,\xi_\theta\widetilde\xi_\theta\,dx\,.
\end{equation*}
If~$\mathcal G_\chi(\xi,\xi)=0$, then at each radius of the smaller rectangle the finite Fourier series for~$\xi_\theta$ vanishes on an axial interval. All its coefficients vanish there. Since~$q\ne0$ on this rectangle,~\eqref{eq:reduction} implies that all the radial coefficients vanish there as well. Uniqueness for~\eqref{eq:pencil} on interior intervals yields $\xi=0$. For any~$e\in\mathcal D_\Lambda$ solve
\begin{equation*}
 \mathcal G_\chi(\xi,\widetilde\xi)=(e,\widetilde\xi)_{L^2}
 \quad(\widetilde\xi\in\mathcal D_\Lambda),\qquad
 Y=\chi\xi_\theta\ee_\theta\,.
\end{equation*}
Then~$P_\Lambda^\xi Y=e$, and~$f=\chi\xi_\theta/r$ is smooth and supported in~$\mathcal O$. A single patch suffices even when several modes attain the maximal growth rate, as in Example~\ref{ex:disk}.

\step{Meridional flows}
Suppose that~$0\ne\xi\in\mathcal D_\Lambda$ is orthogonal to the image of the meridional generators under~$P_\Lambda^\xi$. Choose a nonzero Fourier pair of~$\xi$ at~$\pm k$. By the density proved in Sect.~\ref{sec:hardy}, there exist~$g_n\in C_c^\infty(I)$ converging to~$g=r\widehat\xi_{r,k}$ in~$H^r_{mag}$. Define real fields~$Y_n$ by
\begin{equation*}
 (\widehat Y_{n,r,k},\widehat Y_{n,\theta,k},\widehat Y_{n,z,k})
   =\left(g_n/r,0,-g_n'/(ikr)\right)
\end{equation*}
and the conjugate coefficients at~$-k$, with all other coefficients zero. The squared~$L^2$ distance from~$Y_n$ to the poloidal part of this pair is~$8\pi^2\int_I(|g_n-g|^2+k^{-2}|g_n'-g'|^2)\,dr/r$, which tends to zero. The inner products~$(P_\Lambda^\xi Y_n,\xi)_{L^2}=(Y_n,\xi)_{L^2}$ tend to the strictly positive squared norm of this poloidal part, contradicting orthogonality. Since~$\mathcal D_\Lambda$ is finite dimensional, the range is closed.
\end{proof}

For the prescribed~$e$, choose~$Y^0$ in either class of Lemma~\ref{lem:coupling} with~$P_\Lambda^\xi Y^0=e$. Set~$Y=\kappa Y^0$ with~$\kappa>0$ small enough that~$\|TY\|_{H^s}<1/2$. Then~$Y_\Lambda=\kappa e$. Let~$\Psi_\delta$ be the flow of~$Y$. For~$Y=rf\ee_\theta$, we have
\begin{equation}\label{eq:twist}
 \Psi_\delta(r,\theta,z)=(r,\theta+\delta f(r,z),z),\qquad
 (\Psi_\delta)_*H_0=H_0+\delta r a\,\partial_z f\,\ee_\theta\,.
\end{equation}
Indeed, the twist preserves~$r\,dr\,d\theta\,dz$ and~$D\Psi_\delta$ acts on~$(q/r)\partial_\theta+a\partial_z$ by adding $\delta a\,\partial_z f\,\partial_\theta$. The added field has zero axial mean at every radius. Thus the change in magnetic energy is~$\delta^2\|TY\|_0^2/2$. Here we integrate the difference of energy densities on the compact support if~$R_2=\infty$.

The meridional flow preserves $r\,dr\,dz$ by solenoidality and fixes the angle. For both flows set~$\mathcal D_Y H=H\cdot\nabla Y-Y\cdot\nabla H$. Differentiation gives $\partial_\delta(\Psi_\delta)_*H_0=\mathcal D_Y((\Psi_\delta)_*H_0)$, so the Taylor coefficients~$B_j^{\rm in}=\mathcal D_Y^jH_0/j!$ satisfy~$B_1^{\rm in}=TY$. For all positive integers~$m,N$,
\begin{equation}\label{eq:curve}
 (\Psi_\delta)_*H_0-H_0
 =\sum_{j=1}^N\delta^j B_j^{\rm in}+O_{H^m}(\delta^{N+1})\,.
\end{equation}
All differentiated terms are solenoidal with fixed compact support. For the twist in~\eqref{eq:twist}, the series terminates at first order. For both flows the integrals of the two densities in~\eqref{eq:maglaws} are constant along the initial curve whenever defined. Indeed, the two identities use only the induction equation, with velocity~$Y$ and time variable~$\delta$ here. Both the field and its flux potential agree with their equilibrium values outside the support of~$Y$. For the potential this follows from~\eqref{timeevolution}, since~$\partial_\delta\psi=r(Y_rH_z-Y_zH_r)$ vanishes there.

By~\eqref{eq:curve} with~$N=1$ and~$m\ge s$, we have~$\|(\Psi_\delta)_*H_0-H_0\|_{H^s}\le\delta\|TY\|_{H^s}+C\delta^2\le\delta$ for small~$\delta$, proving~\eqref{eq:initial}. This normalization is for a fixed equilibrium. Under the hypotheses of Proposition~\ref{prop:wall}, fix~$0<\rho<y_2-y_1$. For all sufficiently small~$|\epsilon|>0$, any generator supported in~$y\ge y_1+\rho$ with~$\|Y_\Lambda\|_0=1$ must satisfy \mbox{$\|Y\|_0\ge C_\rho^{-1}e^{c_\rho/|\epsilon|}$} by~\eqref{eq:wallprojection}.

\subsection{Nonlinear growth and particle motion}
To estimate the nonlinear error, we set~$E^\pm=\pm H_0$ and write~$\mathbf Z=(Z^+,Z^-)$ for the Els\"asser perturbations~$Z^\pm=u\pm B$. Since~$(E^\mp\cdot\nabla)E^\pm=-\nabla p_0$, the perturbations satisfy
\begin{equation}\label{eq:elsasser}
 \partial_t Z^\pm+\PP\big((E^\mp+Z^\mp)\cdot\nabla Z^\pm+
                     Z^\mp\cdot\nabla E^\pm\big)=0\,.
\end{equation}
Write~$F^\pm$ for the expression inside~$\PP$ with the corresponding sign. The signs in~$\pm,\mp$ are paired throughout. For the Lie bracket~$[V,Y]=V\cdot\nabla Y-Y\cdot\nabla V$, the stationary terms cancel in the difference, giving
\begin{equation*}
 F^+-F^-=[E^-+Z^-,E^++Z^+],\qquad
 \nabla W=-\QQ F^+=-\QQ F^-\,.
\end{equation*}
The second identity holds because the Lie bracket is solenoidal and tangent. Thus~$W$ is unique up to a function of time. Taking the half-sum and half-difference recovers~\eqref{EPM}. Conversely, at the regularity of the next lemma, the momentum equation gives~$\nabla W\in L^2$, so the projection is valid also on unbounded cylinders.

\begin{lemma}\label{lem:local}
For integers~$m\ge3$, data in~$\HH^m$ give a unique local solution~$\mathbf Z$ of~\eqref{eq:elsasser} in~$C_t\HH^m\cap C_t^1\HH^{m-1}$, with~$\nabla W\in C_t H^{m-1}$. It continues as long as its~$\HH^m$ norm remains bounded on a finite interval. For an approximate solution~$\mathbf Z_a=(Z_a^+,Z_a^-)\in C_t\HH^{m+1}\cap C_t^1\HH^m$, let~$\mathbf R_a=(R_a^+,R_a^-)$ be the left side of~\eqref{eq:elsasser} evaluated at~$\mathbf Z_a$. The error~$\mathcal E_m=\|\mathbf Z-\mathbf Z_a\|_m$ satisfies
\begin{equation}\label{eq:err}
 \mathcal E_m'\le C_m(1+\|\mathbf Z_a\|_{m+1}+\mathcal E_m)\mathcal E_m+C_m\|\mathbf R_a\|_m
\end{equation}
in the integrated sense. Constants may depend on the background.
\end{lemma}
\begin{proof}
For local existence and error estimates in the rotating problem, see~\cite{LWWrot}. For both bounded and unbounded cylinders we obtain a local existence time controlled by the perturbation norm. We retain the initial error in the comparison with~$\mathbf Z_a$.

\step{Frozen transport}
Choose one sign in~\eqref{eq:elsasser}. Fix an axisymmetric solenoidal tangent field $D\in C_t H^m$ for the opposite component and set~$V=E^\mp+D$. For solenoidal tangent $X\in H^j$, $j=m,m-1$,
\begin{equation*}
 \Div(V\cdot\nabla X)=\sum_{i,\ell=1}^3\partial_i V_\ell\,\partial_\ell X_i,\qquad
 n\cdot(V\cdot\nabla X)=-X\cdot(V\cdot\nabla n)
\end{equation*}
in the interior and on the walls, respectively. The boundary identity follows by differentiating~$X\cdot n=0$ along~$V$. The pressure estimate~\eqref{eq:pressure} gives
\begin{equation}\label{eq:Qtransport}
 \|\QQ(V\cdot\nabla X)\|_j\le C_m(1+\|D\|_m)\|X\|_j\,.
\end{equation}
Indeed $H^{m-1}$ multiplies $H^{j-1}$ in the bulk and~$H^{m-1/2}$ multiplies $H^{j-1/2}$ on each wall. The background has bounded derivatives.

For the unconstrained equation~$(\partial_t+V\cdot\nabla)Y=f$ with~$Y(0)\in H^j$ and~$f\in C_t H^j$, we use the following estimate in integrated form
\begin{equation}\label{eq:transport}
 \frac{d}{dt}\|Y\|_j\le C_m(1+\|D\|_m)\|Y\|_j+\|f\|_j\,.
\end{equation}
For smooth data, tangency and solenoidality cancel the transport term. An exterior cutoff costs at most $CR^{-1}\|V\|_\infty\|Y\|_j^2$. The remaining terms obey
\begin{equation*}
 \sum_{|\gamma|\le j}\|[\partial^\gamma,V\cdot\nabla]Y\|_0
 \le C_m(1+\|D\|_m)\|Y\|_j\,,
\end{equation*}
by the product rule applied to derivatives of~$\nabla D$ and~$\nabla Y$ of total order at most $j-1$.

We first take~$j=m$. Approximate~$D$ by smooth solenoidal tangent fields using extension, mollification and projection. Approximate the initial data and source in~$H^m$ and~$C_t H^m$, respectively. The flows preserve the domain. For two such velocities~$V_i$ and sources~$f_i$, the solutions~$Y_i$ satisfy
\begin{equation*}
 (\partial_t+V_1\cdot\nabla)(Y_1-Y_2)
 =f_1-f_2-(V_1-V_2)\cdot\nabla Y_2\,.
\end{equation*}
At order~$m-1$ the last term is bounded by~$C_m\|V_1-V_2\|_{m-1}\|Y_2\|_m$. By~\eqref{eq:transport}, the approximations converge in~$C_t H^{m-1}$ and are uniformly bounded in~$H^m$. Thus the limit is weakly continuous in~$H^m$, since every weak limit as~$t\to t_0$ agrees with~$Y(t_0)$ in~$H^{m-1}$. Since $\partial_tY=f-V\cdot\nabla Y\in L^\infty_t H^{m-1}$ for the data under consideration, the squared $H^{m-1}$ norm of the difference of two such solutions is absolutely continuous. The transport estimate at order~$m-1$ gives uniqueness in both time directions. We restart at~$t_0$ and apply Gr\"onwall's inequality to the smooth approximations in each time direction before passing to the limit by weak lower semicontinuity. Hence
\begin{equation*}
 \limsup_{t\to t_0}\|Y(t)\|_m\le\|Y(t_0)\|_m
 \le\liminf_{t\to t_0}\|Y(t)\|_m\,,
\end{equation*}
which gives strong continuity. Restarting the approximations at the left endpoint of any subinterval gives the integrated estimate~\eqref{eq:transport} there by the same limit argument. At order $m-1$ the estimate extends to lower-order data and sources by density for fixed $D$.

\step{Iteration and constraints}
With the given constrained initial field solve
\begin{equation}\label{eq:iterate}
 (\partial_t+V\cdot\nabla)Y
  =\QQ(V\cdot\nabla\PP Y)-\PP(D\cdot\nabla E^\pm)
\end{equation}
by Duhamel iteration, using~\eqref{eq:Qtransport} for the bounded linear part. Applying $\QQ$ gives
\begin{equation*}
 \partial_t\QQ Y=-\QQ(V\cdot\nabla\QQ Y),\qquad
 \frac{d}{dt}\|\QQ Y\|_0^2=0\,.
\end{equation*}
Thus~$\QQ Y=0$. For axisymmetric initial data, rotation invariance of~$V,D,E^\pm$ and uniqueness give axisymmetric $Y$.

Iterate~\eqref{eq:iterate} for both signs with the preceding opposite component as~$D$, starting with~$\mathbf Z^{(0)}(t)=\mathbf Z(0)$. Denote the iterates by~$\mathbf Z^{(n)}$ and put~$M=2(1+\|\mathbf Z(0)\|_m)$. On a time interval~$[0,T]$ the preceding estimates give, under the inductive bound $\sup_{[0,T]}\|\mathbf Z^{(n)}\|_m\le M$,
\begin{align*}
 \sup_{[0,T]}\|\mathbf Z^{(n+1)}\|_m
 &\le e^{C_m(1+M)T}(\|\mathbf Z(0)\|_m+C_m MT)\,,\\
 \sup_{[0,T]}\|\mathbf Z^{(n+1)}-\mathbf Z^{(n)}\|_{m-1}
 &\le C_{m,M}T e^{C_{m,M}T}
        \sup_{[0,T]}\|\mathbf Z^{(n)}-\mathbf Z^{(n-1)}\|_{m-1}\,.
\end{align*}
For the second estimate, with~$n\ge1$, write~$(D,Y)$ and~$(\widetilde D,\widetilde Y)$ for the frozen fields and solutions in consecutive steps, and subtract the projected equations. The change of coefficient contributes $-\PP((D-\widetilde D)\cdot\nabla(\widetilde Y+E^\pm))$, bounded at order $m-1$ by~$C_m(1+M)\|D-\widetilde D\|_{m-1}$. Choose $T$ so the first bound is at most $M$ and the contraction factor is below $1/2$.

The iterates converge in~$C_t\HH^{m-1}$ to a limit~$\mathbf Z$. Weak compactness gives~$\|\mathbf Z(t)\|_m\le M$ for every~$t$. Since~$H^{m-1}$ multiplies~$H^{m-2}$, the nonlinear terms converge in~$C_t H^{m-2}$. Hence~$\mathbf Z$ solves~\eqref{eq:elsasser}, and the bound in~$\HH^m$ gives~$\partial_t\mathbf Z\in L^\infty_t\HH^{m-1}$. As above, continuity in~$\HH^{m-1}$ and the uniform bound in~$\HH^m$ imply weak continuity in~$\HH^m$.

Put~$M_0=2(1+M)$. For two solutions in this class bounded by~$M_0$ in~$\HH^m$, the difference~$\mathbf D=\mathbf Z-\widetilde{\mathbf Z}=(D^+,D^-)$ satisfies
\begin{equation*}
 \partial_t D^\pm+\PP\big[(E^\mp+Z^\mp)\cdot\nabla D^\pm+
 D^\mp\cdot\nabla(E^\pm+\widetilde Z^\pm)\big]=0\,.
\end{equation*}
Since~$\partial_t\mathbf D\in L^\infty_t\HH^{m-1}$, the squared norm at order~$m-1$ is absolutely continuous. The transport cancellation and the spatial bounds used in~\eqref{eq:Qtransport}--\eqref{eq:transport} give
\begin{equation*}
 \left|\frac{d}{dt}\|\mathbf D\|_{m-1}^2\right|\le C_{m,M_0}\|\mathbf D\|_{m-1}^2
 \qquad\text{for almost every }t\,.
\end{equation*}
Hence uniqueness holds in both time directions.

Restart the iteration in both time directions from~$\mathbf Z(t_0)$. The bound \mbox{$2(1+\|\mathbf Z(t_0)\|_m)\le M_0$} keeps all iterates bounded by~$M_0$ on a common interval. Uniqueness identifies both limits with~$\mathbf Z$. The first iteration bound and weak lower semicontinuity give, for~$t$ near~$t_0$,
\begin{equation*}
 \|\mathbf Z(t)\|_m\le e^{C_m(1+M_0)|t-t_0|}
 \big(\|\mathbf Z(t_0)\|_m+C_mM_0|t-t_0|\big)\,.
\end{equation*}
Thus~$\limsup_{t\to t_0}\|\mathbf Z(t)\|_m\le\|\mathbf Z(t_0)\|_m$. Together with weak continuity, this shows that the solution belongs to~$C_t\HH^m$ and hence, by~\eqref{eq:elsasser}, to~$C_t^1\HH^{m-1}$. The choice of~$T$ proves continuation.

\step{Residual}
For the errors~$Y^\pm=Z^\pm-Z_a^\pm$ and velocities~$V^\pm=E^\pm+Z^\pm$ we obtain
\begin{equation*}
 (\partial_t+V^\mp\cdot\nabla)Y^\pm
 =\QQ(V^\mp\cdot\nabla Y^\pm)
  -\PP\big(Y^\mp\cdot\nabla(Z_a^\pm+E^\pm)\big)-R_a^\pm\,.
\end{equation*}
For either sign the right-hand side is continuous in~$H^m$. Bound the first term by~\eqref{eq:Qtransport} and the second by~$C_m\mathcal E_m(1+\|\mathbf Z_a\|_{m+1})$. Since~$\|\mathbf Z\|_m\le\|\mathbf Z_a\|_m+\mathcal E_m$,~\eqref{eq:transport} gives~\eqref{eq:err}.
\end{proof}

\begin{proof}[Proof of Theorem~\ref{nonlinearunstable}]
Throughout this proof,~$t\ge0$. Fix~$m=\lceil s\rceil$ and choose~$Y$ as in Sect.~\ref{sec:access}. By~\eqref{eq:count} there are only finitely many positive growth rates. Choose~$0<\gamma<\Lambda$ larger than every positive rate below~$\Lambda$. By~\eqref{eq:direction} and Corollary~\ref{exp_dychotomy}, the linear response~$U_1$ to the datum~$(0,TY)$ satisfies
\begin{equation}\label{eq:lead}
 U_1(t)=S(t)(0,TY)=e^{\Lambda t}(u_+,B_+)+O_{H^m}(e^{\gamma t})\,.
\end{equation}
This estimate holds at every integer Sobolev order for the chosen smooth datum.

\step{High-order approximation}
We apply Grenier's expansion~\cite{GE2000} to the quadratic system~\eqref{eq:elsasser} as in~\cite{LWWrot}. The initial curve~\eqref{eq:curve} supplies the higher-order initial values. Put~\mbox{$\mathcal T(u,B)=(u+B,u-B)$} and \mbox{$S_Z(t)=\mathcal T S(t)\mathcal T^{-1}$}. For two pairs~$X$ and~$\widetilde X$ of Els\"asser perturbations define~$\mathcal N(X,\widetilde X)^\pm=-\PP(X^\mp\cdot\nabla\widetilde X^\pm)$. For~$j\ge1$ put
\begin{equation}\label{eq:approx}
 \mathbf Z_j(t)=S_Z(t)(B_j^{\rm in},-B_j^{\rm in})+
 \int_0^t S_Z(t-\sigma)\!
 \sum_{\substack{p+q=j\\p,q\ge1}}\mathcal N(\mathbf Z_p,\mathbf Z_q)(\sigma)\,d\sigma\,.
\end{equation}
The sum is empty for~$j=1$, so~$\mathbf Z_1=\mathcal T U_1$. For each integer $l\ge3$, Lemma~\ref{lem:pressure} and the algebra property give
\begin{equation*}
 \|\mathcal N(X,\widetilde X)\|_l\le C_l\|X\|_l\|\widetilde X\|_{l+1}\,,
 \qquad \|L_{mhd}U\|_l\le C_l\|U\|_{l+1}\,.
\end{equation*}
Induction on~$j$ at all orders, using~\eqref{linearexponential}, yields for~$j\ge2$
\begin{equation*}
 \|\mathbf Z_j(t)\|_l
 \le C_{j,l}\left(e^{\Lambda t}+
       \int_0^t e^{\Lambda(t-\sigma)}e^{j\Lambda\sigma}\,d\sigma\right)
 \le C'_{j,l} e^{j\Lambda t}\,.
\end{equation*}
The first term accounts for~$(B_j^{\rm in},-B_j^{\rm in})$ even when $j\ge2$. The bound~$\|L_{mhd}U\|_l\le C_l\|U\|_{l+1}$ justifies differentiation of~\eqref{eq:approx} in time. For an integer~$N\ge1$ put~$\mathbf Z_a=\sum_{j=1}^N\delta^j \mathbf Z_j$. In the residual, all coefficients of degree at most~$N$ cancel, leaving
\begin{equation*}
 \mathbf R_a=-\sum_{\substack{1\le p,q\le N\\p+q>N}}\delta^{p+q}\mathcal N(\mathbf Z_p,\mathbf Z_q)\,.
\end{equation*}
Thus for~$w(t)=\delta e^{\Lambda t}\le1$,
\begin{equation}\label{eq:apbound}
 \|\mathbf Z_a\|_{m+1}\le C_N w,\qquad
 \|\mathbf Z_a-\delta \mathbf Z_1\|_m\le C_N w^2,\qquad
 \|\mathbf R_a\|_m\le C_N w^{N+1}\,.
\end{equation}

\step{Comparison with the exact solution}
By~\eqref{eq:curve}, $\mathcal E_m(0)\le C_N\delta^{N+1}$. For a meridional flow this estimate uses the higher-order data in~\eqref{eq:approx}. While $\mathcal E_m,\|\mathbf Z_a\|_{m+1}\le1$, the coefficient of~$\mathcal E_m$ in~\eqref{eq:err} is at most $3C_m$, independent of~$N$. Fix~$N$ with~$(N+1)\Lambda>3C_m$. Integration gives
\begin{equation*}
 \mathcal E_m(t)\le C_N\delta^{N+1} e^{3C_m t}
    +C_N\int_0^t e^{3C_m(t-\sigma)} w(\sigma)^{N+1}\,d\sigma
 \le C'_N w(t)^{N+1}\,.
\end{equation*}
Indeed, the integral is bounded by~$w(t)^{N+1}/((N+1)\Lambda-3C_m)$. By~\eqref{eq:apbound} and the error bound, both~$\|\mathbf Z_a\|_{m+1}$ and~$\mathcal E_m$ are at most~$1/2$ as long as~$w(t)\le\theta_*$ for sufficiently small~$\theta_*$. Since~$\|\mathbf Z\|_m\le\mathcal E_m+\|\mathbf Z_a\|_{m+1}$, continuity and Lemma~\ref{lem:local} extend the solution up to and including the time~$T_\delta$ in~\eqref{eq:radialexit}, when~$w(T_\delta)=\theta_*$. Returning to physical variables and using~\eqref{eq:lead}, we obtain on~$[0,T_\delta]$
\begin{equation}\label{eq:path}
 (v,H-H_0)=w(t)(u_+,B_+)+
 O_{H^m}\big(w(t)^2+\delta e^{\gamma t}\big)\,.
\end{equation}
At~$T_\delta$, the remainder in this expansion is bounded by
\begin{equation*}
 C\big(\theta_*^2+\theta_*^{\gamma/\Lambda}\delta^{1-\gamma/\Lambda}\big)\,.
\end{equation*}
Since~$Y_\Lambda=\kappa e\ne0$, Lemma~\ref{lem:coupling} gives~$\min\{\|u_{+,r}\|_0,\|B_{+,r}\|_0\}>0$. We first choose~$\theta_*$ small and then choose~$\delta_s$ small to obtain~\eqref{eq:radialexit}.

\step{Motion of a fixed set of particles}
Write $X=X^\delta$. Incompressibility gives $\det D_xX=1$. Along each trajectory, $H^\delta(t,X(t,x))$ and~$D_x X(t,x)H^\delta(0,x)$ solve the same linear equation with the same initial value. Thus
\begin{equation*}
 H^\delta(t,X(t,x))=D_xX(t,x)H^\delta(0,x),\qquad
 H^\delta(t)=(X(t)\circ\Psi_\delta)_*H_0\,.
\end{equation*}
The continuous function~$u_{+,r}$ is not identically zero. Since it has zero axial mean by~\eqref{eq:radlead}, it is positive somewhere. Choose a compact set~$K$ of positive volume in the interior, away from the axis, with~$u_{+,r}\ge d_*>0$ on a neighborhood. Write~$C_b^1$ for the space of bounded continuously differentiable fields with bounded first derivatives. The embedding~$H^m\hookrightarrow C_b^1$ in~\eqref{eq:path} gives
\begin{align*}
 \sup_x\operatorname{dist}(X(t,x),x)
 &\le C\int_0^t w(\sigma)\,d\sigma\le C'w(t)\,,\\
 \frac{d}{dt}r(X(t,x))
 &=w(t)u_{+,r}(x)+O\big(w(t)^2+\delta e^{\gamma t}\big)
 \qquad(x\in K)\,.
\end{align*}
The first bound keeps the trajectories from~$K$ in that neighborhood for small~$\theta_*$. Replacing~$u_{+,r}(X(t,x))$ by~$u_{+,r}(x)$ in the leading term thus introduces an error of order~$w(t)^2$. Integrating the second identity and using~$\int_0^{T_\delta}w(t)^2\,dt\le\theta_*^2/(2\Lambda)$, we obtain uniformly on~$K$
\begin{equation*}
 r(X(T_\delta,x))-r(x)
 =\frac{\theta_*-\delta}{\Lambda}u_{+,r}(x)
       +O\big(\theta_*^2+\theta_*^{\gamma/\Lambda}\delta^{1-\gamma/\Lambda}\big)\,.
\end{equation*}
Choosing the parameters in the same order as for the radial norm bounds gives~\eqref{eq:particle}.

\step{Prescribed observation region}
Now fix the twist patch~$\mathcal O$ and the observation region~$\mathcal U$. We choose~$e$ according to~$\mathcal U$ before constructing the twist. Take a fastest pair $\pm k$, $k>0$, and a real nonzero element $g$ of~$\ker\mathcal S_{k,\Lambda^2}$. By uniqueness for~\eqref{eq:pencil}, every open rectangle in~$\mathcal U$ contains a point where~$g\ne0$. Write~$e_r=e\cdot\ee_r$ for the radial component of the displacement. Choose its phase~$\beta$ at this point so that
\begin{equation*}
 e_r=(g/r)\cos(kz+\beta)>0,\qquad
 a\partial_z e_r=-ka(g/r)\sin(kz+\beta)>0\,.
\end{equation*}
This works for either sign of~$\epsilon$. Complete $e$ by~\eqref{eq:reduction} and solenoidality. By Lemma~\ref{lem:coupling} and the normalization in Sect.~\ref{sec:access}, we can choose a twist supported in~$\mathcal O$ with~$Y_\Lambda=\kappa e$, $\kappa>0$. By~\eqref{eq:radlead} there are closed rectangles $K_0\subset\operatorname{int}K_1\subset K_1\subset\mathcal U$ of positive area with both leading radial fields bounded below by~$d_*>0$ on~$K_1$.

Let~$K$ consist of the full rings over~$K_0$. By the trajectory estimate, the particles in these rings stay over~$K_1$ for small~$\theta_*$. At~$T_\delta$, we apply~\eqref{eq:path} along these trajectories to obtain
\begin{equation*}
 \min\{v_r^\delta,H_r^\delta\}
 \ge \theta_* d_*-C(\theta_*^2+\theta_*^{\gamma/\Lambda}\delta^{1-\gamma/\Lambda})
 \ge \frac12\theta_* d_*
\end{equation*}
after decreasing~$\theta_*$ and then~$\delta_s$. This proves~\eqref{eq:observe}. Since~$u_{+,r}\ge d_*$ on a neighborhood of~$K$, the integrated displacement estimate above gives~\eqref{eq:particle} for the same particles.
\end{proof}

\section{Magnetic constraints and nonlinear stability}\label{nonlinearstability}
We prove Theorem~\ref{nonlinearstable} by controlling the axial mean with conserved integrals of the magnetic flux. Above the threshold,~\eqref{eq:congruence} and~\eqref{eq:strictQ} give coercivity of~$L$ on the mean-free subspace of~$Z$. Since the Fourier modes are orthogonal for both the~$Z$ inner product and~$L$, the nonpositive spectral subspace of the Riesz representative of~$L$ lies in the zero mode. By Lemma~\ref{ragab}, both components of every element in the range of~$\mathbb B$ have zero axial mean. We use the energy--Casimir method~\cite{MR794110} with finite-dimensional constraints as in~\cite{GL2008,LWWrot}. For a related constrained energy argument in a stellar model, see~\cite{LinWangZhu2025}.

Throughout this section we impose the profile and threshold assumptions of Theorem~\ref{nonlinearstable}. If~$R_2=\infty$, we use the same exponent~$\alpha>1$ in~\eqref{eq:decay} for all derivative orders required in each result. All fields are real. Constants and remainder estimates may depend on the fixed extensions and test functions. For a functional~$\mathcal F$ of~$(v,H)$ we write~$\Delta\mathcal F=\mathcal F(v,H)-\mathcal F(0,H_0)$. At a fixed time we write~$d$ for~$d(t)$.

\subsection{Weak solutions and conservation laws}
\begin{definition}\label{weaksolution}
Let~$0<T\le\infty$. An axisymmetric pair~$(v,H)$ is a weak solution on~$\solinterval$ if it attains the prescribed initial data, satisfies~$(v,H-H_0)\in C(\solinterval;\HH^0)$ and obeys the identities below. For vectors~$V,Y$ and matrices~$M,N$ we use~$(V\otimes Y)_{ij}=V_iY_j$, $(\nabla\xi)_{ij}=\partial_j\xi_i$ and~${M:N=\sum_{i,j}M_{ij}N_{ij}}$. Let~$\xi,\boldsymbol{\zeta}$ be smooth test fields of compact support in~$[0,\infty)\times\Omega$, restricted to~$\solinterval$. We require~$\Div\xi=0$ and impose no divergence constraint on~$\boldsymbol{\zeta}$. For every such pair of tests and every~$t\in\solinterval$ we require
\begin{align*}
\int_0^t\!\!\int_\Omega
 [\partial_s\xi\cdot v+\nabla\xi:(v\otimes v-H\otimes H)]\,dx\,ds
 &=\left[\int_\Omega \xi\cdot v\,dx\right]_{s=0}^{s=t}\,,\\*
\int_0^t\!\!\int_\Omega
 [\partial_s\boldsymbol{\zeta}\cdot H+\nabla\boldsymbol{\zeta}:(H\otimes v-v\otimes H)]\,dx\,ds
 &=\left[\int_\Omega \boldsymbol{\zeta}\cdot H\,dx\right]_{s=0}^{s=t}\,.
\end{align*}
Normal traces are understood as in the introduction.
\end{definition}

By Definition~\ref{weaksolution}, the perturbation energy~$d(t)$ is continuous. On a bounded cylinder, the outer trace of~$\psi$ is independent of~$z$ at each time by Sect.~\ref{sec:hardy}. Since the test fields are compactly supported in the spatial interior, we assume separately in Theorem~\ref{nonlinearstable} that this trace is constant in time, or equivalently that the total axial flux is conserved. For~$R_2<\infty$, we obtain from~\eqref{eq:relativeenergy}
\begin{equation*}
 E_*=\frac12\int_\Omega (|v|^2+|H|^2)\,dx
          -a_*\int_\Omega H_z\,dx+\frac12a_*^2|\Omega|\,.
\end{equation*}
Thus, when the total axial flux is conserved, the total energy is nonincreasing if and only if~$E_*$ is nonincreasing.

\step{Classical conservation laws}
For classical solutions on bounded cylinders, the integral of any~$C^1$ function of~$\psi$ is conserved as in~\cite{LWWrot}. Put~\mbox{$D_t=\partial_t+v\cdot\nabla$}. The angular component of the induction equation and~$D_t r=v_r$ give
\begin{equation*}
 D_t H_\theta=H\cdot\nabla v_\theta+\frac{H_\theta v_r-v_\theta H_r}{r},\qquad
 D_t(H_\theta/r)=H\cdot\nabla(v_\theta/r)\,.
\end{equation*}
Thus for~$C^1$ functions~$f,\Phi$, by~\eqref{timeevolution} and~$\Div H=0$, we have
\begin{equation}\label{eq:maglaws}
 D_t f(\psi)=0,\qquad
 D_t\big[(H_\theta/r)\Phi(\psi)\big]
       =\Div\big[H(v_\theta/r)\Phi(\psi)\big]\,.
\end{equation}
On bounded cylinders, tangency and periodicity imply that the integrals of both densities in~\eqref{eq:maglaws} are conserved. At the axis~$H_\theta,v_\theta=O(r)$ and the surface measure of a cylinder of radius~$r$ is~$O(r)$, so the boundary terms vanish as~$r\downarrow0$. For~$R_2=\infty$, the proof of Theorem~\ref{nonlinearstable} justifies integration at infinity for the specific densities in~\eqref{eq:labelintegrals}.

\subsection{The area label and magnetic integrals}\label{sec:flux}
We use the area coordinate~$y=r^2/2$, the volume element~$dx=dy\,d\theta\,dz$ and the profiles in~\eqref{eq:profiles}. In this section primes on~$a_0,w_0,K_B$ denote derivatives in~$y$, whereas~$q'$ and~$g'$ denote derivatives in~$r$. We use the same symbols for scalar fields in~$(r,z)$ and in~$(y,z)$, with~$r=\sqrt{2y}$. In particular, we view~$K_B$ in~\eqref{eq:drives} as a function of~$y$.

For the $C^1$ extensions in Theorem~\ref{nonlinearstable}, we continue~$\log|a_0|$ and~$w_0$ linearly across each finite endpoint and use a cutoff to make them equal to~$\log|a_*|$ and~$0$ farther along the added half-line. When $C^3$ extensions of $C^3$ profiles are needed, we use the third-order Taylor polynomials at the endpoints in place of the linear continuations. We recover~$a_0$ with its original sign, so that~$0<c\le |a_0|\le C$. Set~$K_B=w_0^2$ on the extended range. With the equilibrium flux~$N_*$ and area label~$\tau$ from the introduction, we define the label displacement~$\sigma$ and weighted gradient~$\nabla_*$ by
\begin{equation}\label{eq:label}
 N_*(y)=-\int_{y_1}^y a_0(s)\,ds,\qquad
 \tau=N_*^{-1}(\psi),\qquad \sigma=\tau-y,\qquad
 \nabla_*=(\partial_y,r^{-1}\partial_z)\,.
\end{equation}
We have~$N_*(y)=\psi_0(r)$ on~$I_y$. Since~$N_*$ is bi-Lipschitz onto~$\mathbb R$, the label~$\tau$ is defined even when~$\psi$ lies outside the equilibrium flux range. We invert only the equilibrium flux, so the perturbed axial field~$H_z$ may change sign.

For~$(v,H-H_0)\in\HH^0$,~\eqref{eq:gauge} and the weak chain rule give
\begin{equation}\label{eq:labelH}
 H_z=a_0(\tau)(1+\partial_y\sigma),\qquad
 H_r=-\frac{a_0(\tau)\partial_z\sigma}{r}\,.
\end{equation}
The inner trace of~$\sigma$ is zero. At a finite outer wall its trace is constant in~$z$. We prescribe no trace at infinity. Set~$S_\theta(y,\tau)=2\tau w_0(\tau)/r$. There exist constants~$c,C>0$, depending only on the domain, the equilibrium and the chosen extensions, such that
\begin{equation}\label{eq:labelmetric}
 2cd\le\|v\|_{L^2}^2+\|H_\theta-S_\theta(y,\tau)\|_{L^2}^2+
              \|\nabla_*\sigma\|_{L^2}^2\le 2Cd\,.
\end{equation}
Indeed, for all~$y\in I_y$ and~$\tau\in\mathbb R$,
\begin{equation}\label{eq:profilelip}
 |a_0(\tau)-a_0(y)|+|S_\theta(y,\tau)-q(r)|\le C|\sigma|/y\,.
\end{equation}
For bounded~$y$, use bounded derivatives of~$a_0(s)$ and~$s w_0(s)$, with~$1/r\le C/y$. For large~$y$ and~$|\sigma|\le y/2$, every~$s$ between~$y$ and~$\tau=y+\sigma$ satisfies~$y/2\le s\le3y/2$. We use~\eqref{eq:decay} to bound~$s|a_0'(s)|$ and~$\sqrt{s}\,|(s w_0(s))'|$ on this interval. In the remaining case~$|\sigma|/y>1/2$, both~$a_0(s)$ and~$s w_0(s)$ are bounded.

Since~$a_0$ has fixed sign and~$0<c\le|a_0|\le C$,~\eqref{eq:label} gives
\begin{equation*}
 c|\sigma|\le|\varphi|=\left|\int_y^\tau a_0(s)\,ds\right|\le C|\sigma|\,.
\end{equation*}
By~\eqref{eq:hardy},~\eqref{eq:labelH} and~\eqref{eq:profilelip}, we have
\begin{align*}
 \|\sigma/y\|_{L^2}&\le C\|\nabla_*\varphi\|_{L^2}=C\|(H_r,H_z-a)\|_{L^2}\,,\\
 \|\nabla_*\sigma\|_{L^2}&\le C\bigl(\|(H_r,H_z-a)\|_{L^2}+\|\sigma/y\|_{L^2}\bigr)\,.
\end{align*}
Conversely,~\eqref{eq:hardy} gives~$\|\sigma/y\|_{L^2}\le2\|\nabla_*\sigma\|_{L^2}$. Equations~\eqref{eq:labelH} and~\eqref{eq:profilelip} now give~\eqref{eq:labelmetric}.

The map~$B\mapsto\sigma$ is continuous from~$\mathcal Y$ with the~$L^2$ norm to~$H^1_{mag}$. Suppose that~$B_n\to B$ in~$\mathcal Y$ and let~$\tau_n,\sigma_n$ be given by~\eqref{eq:label} for~$H_0+B_n$. By~\eqref{eq:hardy} and the Lipschitz bound on~$N_*^{-1}$, we have~$(\sigma_n-\sigma)/y\to0$ in~$L^2$. From any subsequence we can extract a further subsequence along which the norms of these differences are summable. Then~$\tau_n\to\tau$ almost everywhere and~$|\sigma_n|/y$ has an~$L^2$ majorant. By~\eqref{eq:labelH},
\begin{equation*}
 \nabla_*\sigma_n
 =\frac{(B_{z,n}+a_0(y)-a_0(\tau_n),-B_{r,n})}{a_0(\tau_n)}\,.
\end{equation*}
By~\eqref{eq:profilelip} and dominated convergence, $a_0(y)-a_0(\tau_n)$ converges in~$L^2$. Since~$B_n\to B$ in~$L^2$, the numerator converges in~$L^2$ as well. The factors~$1/a_0(\tau_n)$ are uniformly bounded and converge almost everywhere to~$1/a_0(\tau)$. Thus~$\nabla_*\sigma_n\to\nabla_*\sigma$ in~$L^2$ along the extracted subsequence, and hence along the whole sequence.

For a real test~$\chi\in C_c^1(I_y)$ extended by zero, we define the functions~$\Phi_*,j_\chi,f_*$ of the area label by
\begin{equation}\label{eq:labelcas}
\begin{aligned}
 \Phi_*(s)&=-2s w_0(s),\qquad j_\chi(s)=-\int_s^\infty \chi(u)\,du\,,\\
 f_*(s)&=\frac12(a_0(s)^2-a_*^2)+sK_B(s)-\int_s^\infty K_B(u)\,du\,.
\end{aligned}
\end{equation}
The combined flux integral and the scalar moments introduced before Theorem~\ref{nonlinearstable} take the form
\begin{equation}\label{eq:labelintegrals}
 \mathcal C_*=\int_\Omega\left[\frac{H_\theta}{r}\Phi_*(\tau)+f_*(\tau)\right]dx,\qquad
 J_\chi^*=\int_\Omega j_\chi(\tau)\,dx\,.
\end{equation}
To express the integrands in terms of~$\psi$, we set
\begin{equation*}
 \widehat\Phi=\Phi_*\circ N_*^{-1},\qquad \widehat f=f_*\circ N_*^{-1}\,.
\end{equation*}
The hats here denote composition with~$N_*^{-1}$, while hats with mode indices denote Fourier coefficients. Primes on~$\widehat\Phi,\widehat f$ denote flux derivatives. Since~$N_*'=-a_0$, on the equilibrium range we have
\begin{equation}\label{eq:compat}
 \widehat\Phi(\psi_0)=-rq,\qquad
 \widehat\Phi'(\psi_0)=\frac{2(w_0+yw_0')}{a_0},\qquad
 \widehat f'(\psi_0)=-a_0'-w_0\widehat\Phi'(\psi_0)\,.
\end{equation}

Both integrals in~\eqref{eq:labelintegrals} are absolutely convergent. Indeed, $H_0-a_*\ee_z\in L^2$ by the profile assumptions, so~$H_\theta\in L^2$. By~\eqref{eq:labelmetric}, $\Phi_*(\tau)/r=-S_\theta(y,\tau)\in L^2$. Both~$f_*$ and~$j_\chi$ are bounded. If~$R_2=\infty$, then for large~$R$,
\begin{equation*}
 \int_{y>R}\big(|f_*(\tau)|+|j_\chi(\tau)|\big)\,dx
  \le C_\chi\left(\int_R^\infty y^{-\alpha}\,dy
          +\int_{\{y>R,\ |\sigma|>y/2\}}|\sigma/y|^2\,dx\right)\,,
\end{equation*}
since~$j_\chi(\tau)=0$ and~$f_*(\tau)=O(y^{-\alpha})$ when $y>R$ and~$|\sigma|\le y/2$. Even for constant~$a_0$ and~$w_0=(1+y)^{-(1+\alpha)/2}$, the angular energy at infinity is proportional to~$\int^\infty y(1+y)^{-1-\alpha}\,dy$, which diverges for~$0<\alpha\le1$.

\subsection{The flux identity and its quadratic expansion}
We retain the boundary term in the axial energy so that the functions of flux can be fixed independently of the data. The choice of~$a_*$ cancels the linear part of this term. With~$\sigma=\tau-y$ define the potential density
\begin{equation*}
 V(y,\tau)=\int_y^\tau [K_B(s)-K_B(\tau)]\,ds-\frac{\sigma^2}{y}K_B(\tau)\,.
\end{equation*}

\begin{lemma}\label{lem:flux}
Let~$F_*$ be any primitive of~$a_0(a_0-a_*)$. For~$y_2<\infty$ set~$\tau_2=\tau(y_2,\cdot)$ and~$\mathcal B=4\pi^2[F_*(\tau_2)-F_*(y_2)]$. For~$y_2=\infty$ put~$\mathcal B=0$. For~${(v,H-H_0)\in\HH^0}$, we have
\begin{equation}\label{eq:exactflux}
\begin{aligned}
 \Delta(E_*+\mathcal C_*)-\mathcal B
 &=\frac12\int_\Omega\left(|v|^2+|H_\theta-S_\theta(y,\tau)|^2+
                         a_0(\tau)^2|\nabla_*\sigma|^2\right)dx\\
 &\quad+\int_\Omega V(y,\tau)\,dx\,.
\end{aligned}
\end{equation}
At a finite outer wall~$\mathcal B$ is fixed by the total axial flux and satisfies~$|\mathcal B|\le C\|H_z-a\|_{L^2}^2$. With~$\varphi_2=\varphi(y_2,\cdot)$,
\begin{equation}\label{eq:walltrace}
 \mathcal B=2\pi^2\frac{a_0'(y_2)}{a_0(y_2)}\varphi_2^2+o(\varphi_2^2)
 \qquad(\varphi_2\to0)\,.
\end{equation}
\end{lemma}
\begin{proof}
Completing the square in~$H_\theta$ leaves~$-S_\theta^2/2=-\tau^2K_B(\tau)/y$. We add the angular terms in~$f_*$ and subtract the equilibrium value to obtain
\begin{equation*}
 -\frac{\tau^2}{y}K_B(\tau)+\tau K_B(\tau)+\int_y^\tau K_B(s)\,ds
 =V(y,\tau)\,.
\end{equation*}
By integration by parts, we have
\begin{equation}\label{eq:Vtwo}
\begin{aligned}
 V&=-\sigma^2\left(\int_0^1 tK_B'(y+t\sigma)\,dt+\frac{K_B(\tau)}{y}\right)\\
  &=\int_y^\tau K_B(s)\,ds-\frac{\sigma}{y}\tau K_B(\tau)\,.
\end{aligned}
\end{equation}
For bounded~$y$ or~$|\sigma|\le y/2$ the first formula gives~$|V|\le C\sigma^2/y^2$ by bounded derivatives and~\eqref{eq:decay}. Elsewhere the second gives the same bound since~$K_B\in L^1(\mathbb R)$ and~$sK_B(s)$ is bounded. Hence~$V$ is integrable.

For almost every~$z$, the chain rule on bounded intervals up to the finite ends and~\eqref{eq:labelH} give
\begin{align*}
 &\frac12\left[H_r^2+(H_z-a_*)^2-(a_0(y)-a_*)^2+a_0(\tau)^2-a_0(y)^2\right]\\*
 &=\frac12a_0(\tau)^2|\nabla_*\sigma|^2+F_*'(\tau)(1+\partial_y\sigma)-F_*'(y)\\*
 &=\frac12a_0(\tau)^2|\nabla_*\sigma|^2+
             \partial_y\big[F_*(\tau)-F_*(y)\big]\,.
\end{align*}
The last term is integrable since~$a_0(\tau)^2-a_0(y)^2$ has the same tail bounds as~$f_*(\tau)$. At the inner end~$F_*(\tau)-F_*(y)$ vanishes. For~$y_2<\infty$,
\begin{align*}
 \int_\Omega H_z\,dx&=-4\pi^2 N_*(\tau_2),&
 |\tau_2-y_2|&\le C_1|\varphi_2|\le C_2\|H_z-a\|_{L^2}\,,\\
 F_*'(y_2)&=0,& F_*''(y_2)&=a_0(y_2)a_0'(y_2)\,.
\end{align*}
Boundedness of~$F_*''$ gives $|\mathcal B|\le C\|H_z-a\|_{L^2}^2$. Substituting $\tau_2-y_2=-\varphi_2/a_0(y_2)+O(\varphi_2^2)$ gives~\eqref{eq:walltrace}.

If~$y_2=\infty$, then~$F_*'\in L^1(\mathbb R)$, so~$F_*$ is bounded and has a limit at~$+\infty$. For almost every~$z$,
\begin{equation*}
 |\sigma(y,z)|\le\sqrt{y-y_1}\,\|\partial_y\sigma(\cdot,z)\|_{L^2(I_y)}\,.
\end{equation*}
Hence~$\tau\to+\infty$ and bounded convergence in~$z$ removes the endpoint term. This proves~\eqref{eq:exactflux} without any condition on the limiting perturbation flux.
\end{proof}

We now expand~\eqref{eq:exactflux} in the magnetic perturbation. Smallness of~$d$ does not imply uniform smallness of~$\sigma$, so this bound alone does not justify replacing~$a_0(\tau)^2$ by~$a_0(y)^2$ in front of~$|\nabla_*\sigma|^2$. We first write~$a_0(\tau)\nabla_*\sigma$ as the sum of a linear term and an error involving no derivatives of~$\sigma$. With~$\zeta$ as in~\eqref{u1u2}, define the linearized label displacement~$w$ and its quadratic form~$\mathcal Q$ by
\begin{equation}\label{eq:physicalQ}
 w=-\varphi/a,\qquad
 \mathcal Q(w)=\int_\Omega\left(a^2|\nabla_*w|^2-\frac{G}{2y}w^2\right)dx\,.
\end{equation}
At equilibrium the directional derivatives of~$\sigma$ and~$H_\theta-S_\theta$ along~$B$ are~$w$ in~$H^1_{mag}$ and~$\zeta$ in~$L^2$, respectively. Indeed, replace~$B$ by~$tB$ in~\eqref{eq:label} and~\eqref{eq:labelH}. By~\eqref{eq:profilelip}, the difference quotients for~$\nabla_*\sigma$ and~$H_\theta-S_\theta$ are bounded by~$C(|B|+|\varphi|/y)$. Differentiation of~$N_*^{-1}$ and dominated convergence give the stated derivatives. For the angular term we use~$q+rq'=2r(w_0+yw_0')$. For the displacements in~\eqref{eq:correspond}, we have~$w=-g$.

By~\eqref{eq:hardy}, multiplication by~$a$ and by~$1/a$ is bounded on~$H^1_{mag}$. Together with~\eqref{eq:shear} this gives, uniformly in the perturbation even for a nonzero constant outer trace,
\begin{equation}\label{eq:metriclinear}
 2cd\le\|v\|_{L^2}^2+\|\zeta\|_{L^2}^2+\|\nabla_*w\|_{L^2}^2\le 2Cd\,.
\end{equation}

\begin{lemma}\label{lem:expansion}
Uniformly in the direction of the perturbation, as~$d\to0$ we have
\begin{align}
 \Delta(E_*+\mathcal C_*)-\mathcal B
 &=\frac12\left(\|v\|_{L^2}^2+\|\zeta\|_{L^2}^2+\mathcal Q(w)\right)+o(d),\label{eq:varC}\\
 \Delta J_\chi^*&=\int_\Omega\chi(y)w\,dx+O_\chi(d)\qquad
             (\chi\in C_c^1(I_y)).\label{eq:varJ}
\end{align}
If the profiles and their extensions in Sect.~\ref{sec:flux} are~$C^3$, the remainder in~\eqref{eq:varC} is~$O(d^{3/2})$. Here, for~$R_2=\infty$, we use~\eqref{eq:decay} through order three with the same~$\alpha>1$.
\end{lemma}
\begin{proof}
Let~$n=\|\nabla_*\varphi\|_{L^2}$ and~$Z_\varphi=\varphi/(r\sqrt{1+r^2})$. We use
\begin{equation}\label{eq:weightedphi}
 \|Z_\varphi\|_{L^3}+\|Z_\varphi\|_{L^4}\le C\|Z_\varphi\|_{H^1}\le Cn\,.
\end{equation}
On~$0<r\le R$, the product rule and~\eqref{eq:hardy} give
\begin{equation*}
 \|\varphi/r\|_{L^2(r\le R)}\le Rn,\qquad
 \|\nabla(\varphi/r)\|_{L^2(0<r\le R)}
 \le n+\|\varphi/r^2\|_{L^2}\le2n\,.
\end{equation*}
For~$R_1=0$, take a smooth radial cutoff~$\chi_\rho$ equal to zero on~$r<\rho$ and one on~$r>2\rho$, with~$|\nabla\chi_\rho|\le C/\rho$. By~\eqref{eq:hardy},
\begin{equation*}
 \|(\varphi/r)\nabla\chi_\rho\|_{L^2}
 \le C\|\varphi/r^2\|_{L^2(\rho<r<2\rho)}\longrightarrow0\qquad(\rho\downarrow0)\,.
\end{equation*}
Hence the gradient computed for~$r>0$ is the weak gradient on the whole cylinder. The preceding bounds extend the disk estimate for~$\varphi/r$ in~\cite{LWWrot} to any bounded cylinder using only the inner normalization. For large~$r$ the extra weight gives
\begin{equation*}
 |Z_\varphi|\le |\varphi|/(2y),\qquad
 |\nabla Z_\varphi|\le C\bigl(|\nabla_*\varphi|+|\varphi|/y\bigr)\,.
\end{equation*}
Now~\eqref{eq:hardy} and the three-dimensional Sobolev embedding give~\eqref{eq:weightedphi}.

\step{Cancellation of differentiated errors}
Write~$R_a,R_\theta,R_V$ for the remainders in the axial profile, the azimuthal reference field and the potential density, respectively. They are
\begin{align*}
 R_a&=a_0(\tau)-a_0(y)-a_0'(y)w\,,\\*
 R_\theta&=S_\theta(y,\tau)-q-2(w_0+yw_0')w/r\,,\\*
 R_V&=V(y,\tau)+G w^2/(4y)\,.
\end{align*}
We can isolate the derivatives in the linear terms by the identities
\begin{equation}\label{eq:remove}
 a_0(\tau)\nabla_*\sigma=a_0(y)\nabla_*w-(R_a,0),\qquad
 H_\theta-S_\theta=\zeta-R_\theta\,.
\end{equation}
Indeed, by~\eqref{eq:labelH} and~$\varphi=-a_0w$,
\begin{equation*}
 a_0(\tau)\partial_y\sigma=-\partial_y\varphi+a_0(y)-a_0(\tau)
 =a_0(y)\partial_y w-R_a\,.
\end{equation*}
The~$z$-derivative gives no error, and the second identity follows from~\eqref{u1u2}. We claim that
\begin{equation}\label{eq:energyerrors}
 \int_\Omega\big(|R_a|^2+|R_\theta|^2+|R_V|\big)\,dx=o(n^2)\,.
\end{equation}

\step{Small and large changes of flux}
Put~$\mathcal R=|R_a|^2+|R_\theta|^2+|R_V|$. Since~$(N_*^{-1})''$ is bounded, Taylor's formula gives~${|\sigma-w|\le C|\varphi|^2}$. By~\eqref{eq:drives} and~$r\partial_r=2y\partial_y$, we have
\begin{equation*}
 G=2yK_B'(y)+4K_B(y),\qquad
 \frac12 K_B'(y)+\frac{K_B(y)}{y}=\frac{G}{4y}\,.
\end{equation*}
Fix~$R\ge1$. By the two formulas in~\eqref{eq:Vtwo}, there exists a modulus of continuity~$\omega_R$ such that for~$0<\delta<1$,
\begin{equation*}
 \mathcal R\le
 \begin{cases}
  \omega_R(\delta)|Z_\varphi|^2,&\quad\text{if }y\le R,\ |\varphi|\le\delta\,,\\
  C_{R,\delta}|Z_\varphi|^3,&\quad\text{if }y\le R,\ |\varphi|>\delta\,,
 \end{cases}
 \qquad \omega_R(\delta)\longrightarrow0\quad(\delta\downarrow0)\,.
\end{equation*}
For the first line use uniform continuity of~$a_0'$, $(s w_0(s))'$ and~$K_B'$ on compact intervals. The coefficient of~$-\sigma^2$ in~$V$ differs from~$G/(4y)$ by a modulus of continuity times $1+1/y$. On this strip $(1+1/y)|\varphi|^2\le C_R|Z_\varphi|^2$. For the second line bounded derivatives give $\mathcal R\le C_R|Z_\varphi|^2$ and~$|Z_\varphi|\ge c_R\delta$.

At an infinite end let~$y>R\ge1$. For~$|\sigma|\le y/2$,~\eqref{eq:decay} on~$[y/2,3y/2]$ gives
\begin{equation*}
 |R_a|\le C y^{-\alpha}|Z_\varphi|,\quad
 |R_\theta|\le C y^{-\alpha/2}|Z_\varphi|,\quad
 |R_V|\le C y^{-\alpha}|Z_\varphi|^2\,.
\end{equation*}
Indeed~$K_B'=O(y^{-2-\alpha})$ and, since~$r^2=2y$,
\begin{equation*}
 \frac{|\varphi|}{\sqrt{6}\,y}\le |Z_\varphi|
   =\frac{|\varphi|}{\sqrt{2y(1+2y)}}\le\frac{|\varphi|}{2y}\,.
\end{equation*}
If~$|\sigma|>y/2$, then~$|\varphi|\ge c y$ and hence~$|Z_\varphi|\ge c'>0$. By~\eqref{eq:profilelip} and the second formula in~\eqref{eq:Vtwo}, we have~${\mathcal R\le C|Z_\varphi|^2\le C'|Z_\varphi|^3}$. Thus for~$n>0$,
\begin{equation*}
 \frac1{n^2}\int_\Omega\mathcal R\,dx
 \le C\omega_R(\delta)+C R^{-\alpha}+C_{R,\delta} n
\end{equation*}
by~\eqref{eq:weightedphi}. On bounded cylinders take~$R\ge\max\{1,y_2\}$ and omit the tail term. Choosing~$R$ large, then~$\delta$ small and finally~$n$ small proves~\eqref{eq:energyerrors} uniformly in the direction of the perturbation.

\step{Remainder estimates}
For~$C^3$ profiles and extensions we have
\begin{equation*}
 |R_a|+|R_\theta|\le C|Z_\varphi|^2,\qquad |R_V|\le C|Z_\varphi|^3\,.
\end{equation*}
For bounded~$y$ use Taylor's formula for~$a_0(s)$, $s w_0(s)$ and~$K_B(s)$, whose second derivatives are bounded. At infinity it remains to treat~$|\sigma|\le y/2$. By Taylor's formula for~$N_*(y+\sigma)$ and~\eqref{eq:decay}, we have~${|\sigma-w|\le Cy^{-1-\alpha}|\varphi|^2}$. For~$s$ between~$y$ and~$\tau$, we also have
\begin{equation*}
 |a_0''(s)|\le C y^{-2-\alpha},\qquad
 |(s w_0(s))''|/r\le C y^{-2-\alpha/2},\qquad
 |K_B''(s)|+|K_B'(s)|/y\le C y^{-3-\alpha}\,.
\end{equation*}
For~$|\sigma|>y/2$ and large~$y$, the bounds follow from~$\mathcal R\le C|Z_\varphi|^2$ and~$|Z_\varphi|\ge c'>0$. Substituting~\eqref{eq:remove} in~\eqref{eq:exactflux} and using~\eqref{eq:metriclinear}, we find that the absolute value of the remainder in~\eqref{eq:varC} is bounded by
\begin{equation*}
 C\left[\sqrt d\,(\|R_a\|_{L^2}+\|R_\theta\|_{L^2})+\int_\Omega\mathcal R\,dx\right]\,.
\end{equation*}
Since~$n^2\le2d$,~\eqref{eq:energyerrors} gives~$o(d)$. For~$C^3$ profiles and extensions, we have by~\eqref{eq:weightedphi}
\begin{equation*}
 \|R_a\|_{L^2}+\|R_\theta\|_{L^2}=O(n^2),\qquad
 \|R_V\|_{L^1}=O(n^3)\,.
\end{equation*}
Hence the remainder is~$O(d^{3/2})$. If~$n=0$, all three errors vanish.

Finally~\eqref{eq:labelcas} gives~$|j_\chi(\tau)-j_\chi(y)-\chi(y)w|\le C_\chi|\varphi|^2$ on bounded strips. Beyond twice the upper end of the support of~$\chi$ this difference vanishes unless~$|\sigma|>y/2$, when it is bounded by~$C_\chi|\varphi/y|^2$. Hardy's inequality gives~\eqref{eq:varJ}.
\end{proof}

For~$\varphi\in Z$ the quadratic part of~\eqref{eq:varC} is half the Hamiltonian form in~\eqref{hamiltonian-RS} by~\eqref{eq:congruence}. If the finite outer trace changes,~\eqref{eq:walltrace} gives the additional quadratic contribution of the boundary term to~$\Delta(E_*+\mathcal C_*)$.

\subsection{Flux moments and nonlinear stability}
For~$R_2<\infty$, set \mbox{$\operatorname{Tr}w=w(y_2,\cdot)=-\varphi_2/a_*$}. The total axial flux determines this scalar, and~$|\operatorname{Tr}w|\le C\|\nabla_*w\|_{L^2}$. At infinity put $\operatorname{Tr}w=0$ by convention. By~\eqref{eq:congruence} and Lemma~\ref{le2.1} the number~$N_0$ in~\eqref{distance-function} satisfies
\begin{equation*}
 N_0=n^-(\mathbb L_0)+\dim\ker\mathbb L_0<\infty\,.
\end{equation*}
Recall that~$\Qzero$ is the radial mean form in~\eqref{eq:radforms}. Its kernel contributes at most one dimension. Indeed $(a_0^2 h_y)_y=-Gh/(2y)$ for~$h\in\ker \Qzero$, so the averaged Wronskian argument in the proof of Corollary~\ref{cor:onset} applies. The kernel must be counted because we seek a strictly positive lower bound. The restriction to the mean applies to the nonpositive spectral subspace. If~$\Qzero(h)<0$, the form~$\mathcal Q$ can also be negative on vectors with nonzero Fourier modes. Indeed, for any fixed nonzero radial $g\in H^r_{mag}$ and all sufficiently small $0<|\delta|$, we have
\begin{equation*}
 (4\pi^2)^{-1}\mathcal Q(h+\delta g\cos z)
       =\Qzero(h)+\frac12\delta^2 Q_1(g)<0\,.
\end{equation*}

\begin{lemma}\label{lem:penalty}
There exist~$N_0$ real functions~$\chi_i\in C_c^\infty(I_y)$ and constants~$c,C,L_*,d_*>0$ such that for~$d\le d_*$,
\begin{equation}\label{eq:penalty}
 cd\le \Delta(E_*+\mathcal C_*)-\mathcal B+
 L_*\left(|\operatorname{Tr}w|^2+\sum_{i=1}^{N_0}|\Delta J_{\chi_i}^*|^2\right)\le Cd\,.
\end{equation}
With fewer moments of the form~\eqref{eq:labelintegrals} the lower bound fails on every full energy ball about the equilibrium, even with the trace term.
\end{lemma}
\begin{proof}
\step{Radial gap}
On the radial subspace of~$Z$ take the inner product
\begin{equation*}
 (h,l)_a=\int_{I_y}a_0^2(\partial_y h)(\partial_y l)\,dy\,.
\end{equation*}
By compactness of the current form in Lemma~\ref{le2.1}, the operator representing $\Qzero$ in this inner product is the identity minus a compact self-adjoint operator. Let~$e_1,\ldots,e_{N_0}$ be an orthonormal basis of its nonpositive spectral subspace. Then there exist~$L_1,c_1>0$ such that
\begin{equation*}
 \Qzero(h)+L_1\sum_{i=1}^{N_0}|(h,e_i)_a|^2\ge c_1(h,h)_a\,.
\end{equation*}
The finite-dimensional correction gives coercivity as in~\cite{LWWrot}. By~\eqref{eq:hardy}, each~$\chi\in C_c^\infty(I_y)$ defines a bounded functional~${h\mapsto\int_{I_y}\chi h\,dy}$. Any~$h$ annihilated by all these functionals vanishes as a distribution. By the Riesz representation theorem, the functionals are therefore dense in the dual of the radial space. Approximating the finitely many coordinates~$(h,e_i)_a$ sufficiently closely in the dual norm, we obtain
\begin{equation}\label{eq:radgap}
 \Qzero(h)+L_1\sum_{i=1}^{N_0}\left|\int_{I_y}\chi_i h\,dy\right|^2
          \ge\frac12 c_1(h,h)_a\,.
\end{equation}
One may use any~$C_c^1$ tests satisfying such an estimate, including the empty family if~$N_0=0$.

\step{Free outer trace and nonzero modes}
At a finite outer wall we decompose the axial mean of~$w$ as
\begin{equation*}
 \bar w=\frac1{2\pi}\int_0^{2\pi}w(y,z)\,dz
 =h+(\operatorname{Tr}w)\frac{y-y_1}{y_2-y_1},\qquad h\in Z\,.
\end{equation*}
The squared~$L^2(I_y)$ norm of the derivative of the second term is~${|\operatorname{Tr}w|^2/(y_2-y_1)}$. By~\eqref{eq:hardy} and~$\sup|yG|<\infty$, the forms and tests are bounded in the derivative norm on functions with zero inner trace. We apply~\eqref{eq:radgap} to~$h$ and absorb the cross terms by Young's inequality at a cost of at most~$C|\operatorname{Tr}w|^2$. At infinity~$\bar w$ already belongs to~$Z$.

The nonzero modes contribute~$4\pi^2\sum_{k\ne0}Q_{|k|}(\widehat w_k)$ to~$\mathcal Q(w)$ in~\eqref{eq:physicalQ}. Estimate~\eqref{eq:strictQ} controls them uniformly. Each linearized moment depends only on the axial mean of~$w$,
\begin{equation*}
 \int_\Omega\chi_i(y)w\,dx=4\pi^2\int_{I_y}\chi_i(y)\bar w(y)\,dy\,.
\end{equation*}
Hence for sufficiently large~$L_*$ there is a constant~$c_2>0$ such that
\begin{equation}\label{eq:lift}
 \frac12\mathcal Q(w)+L_*
 \left(|\operatorname{Tr}w|^2+\sum_{i=1}^{N_0}
 \left|\int_\Omega \chi_i(y)w\,dx\right|^2\right)
 \ge c_2\|\nabla_*w\|_{L^2}^2\,.
\end{equation}
Each linear term in~\eqref{eq:varJ} is~$O(\sqrt d)$ and its error is~$O(d)$. Thus replacing the square of the linear term by~$|\Delta J_{\chi_i}^*|^2$ introduces an error of size~$O(d^{3/2})$. With~$L_*$ fixed, Lemma~\ref{lem:expansion},~\eqref{eq:metriclinear} and~\eqref{eq:lift} give the lower bound in~\eqref{eq:penalty} for sufficiently small~$d_*$. Boundedness of the forms and trace gives the upper bound.

\step{Minimality of the number of moments}
The nonpositive spectral subspace of the operator representing~$\Qzero$ has dimension~$N_0$. For any family of fewer than~$N_0$ tests, there is a nonzero~$h$ in this subspace annihilated by all the tests. Use only the axial mean and set
\begin{equation*}
 v=0,\qquad \varphi=-tah,\qquad B_\theta=-\frac{q+rq'}{ar^2}\varphi\,.
\end{equation*}
Then~$w=th$, $\zeta=0$, $\operatorname{Tr}w=0$. This is an admissible field in the energy space by~\eqref{eq:shear}. Thus~$d$ is a positive multiple of~$t^2$, whereas~\eqref{eq:varC}--\eqref{eq:varJ} give
\begin{equation*}
 \lim_{t\to0}\frac{\Delta(E_*+\mathcal C_*)-\mathcal B+
                    L_*\sum_i|\Delta J_{\chi_i}^*|^2}{t^2}
       =2\pi^2 \Qzero(h)\le0\,.
\end{equation*}
Thus the lower bound in~\eqref{eq:penalty} fails on every full energy ball about the equilibrium when fewer moments are used.
\end{proof}

\step{The mean on the disk}
For the disk in Example~\ref{ex:disk}, $\Qzero(g)=\int_0^R(\epsilon^2|g'|^2-4\omega_*^2|g|^2)\,dr/r$. The second term is compact in the derivative norm by Lemma~\ref{le2.1}. The radial Dirichlet problem used to derive~\eqref{eq:disk} gives
\begin{equation*}
 N_0=\#\{n\ge1:\mu_n\le4\omega_*^2/\epsilon^2\}\,.
\end{equation*}
Thus~$\Qzero\ge0$ is equivalent on this disk to the pointwise condition of~\cite{VMI} for variations decaying in~$z$, namely~$\epsilon^2\mu_1\ge4\omega_*^2$. Throughout the interval
\begin{equation*}
 \frac{2|\omega_*|}{\sqrt{1+\mu_1}}<|\epsilon|\le
 \frac{2|\omega_*|}{\sqrt{\mu_1}}
\end{equation*}
the linear group is bounded in energy, yet~\eqref{eq:penalty} requires at least one moment. At the right endpoint the first radial eigenfunction lies in~$\ker\Qzero$.

\begin{proof}[Proof of Theorem~\ref{nonlinearstable}]
Write $\mathcal E$ for the middle expression in~\eqref{eq:penalty}. By Lemma~\ref{lem:flux}, $\mathcal B$ and~$\operatorname{Tr}w$ are determined by the total axial flux at a finite outer wall and vanish by convention at infinity. The hypotheses on~$E_*,\mathcal C_*$ and the moments give
\begin{equation*}
 c d(t)\le\mathcal E(t)\le\mathcal E(0)\le C d(0)
 \qquad\text{while }d(0),d(t)\le d_*\,.
\end{equation*}
Choose~$0<\rho<d_*$ with~$C\rho<cd_*$. If~$d(0)<\rho$, a first time at which~$d(t)=d_*$ would give~$cd_*\le Cd(0)<cd_*$. By continuity, $d(t)<d_*$ throughout~$\solinterval$, which proves~\eqref{eq:originalflux}.

It remains to verify the conservation laws for classical solutions of the stated regularity. On bounded cylinders the flux is fixed by~\eqref{timeevolution} and the magnetic integrals by~\eqref{eq:maglaws}. In both geometries put $H_*=H-a_*\ee_z$, $e_*=(|v|^2+|H_*|^2)/2$. Then
\begin{equation*}
 \partial_t e_*+\Div\big[(e_*+p)v-(v\cdot H_*)H\big]=0\,,
\end{equation*}
which gives the bounded-cylinder energy law.

If~$R_2=\infty$, take a radial cutoff~$\chi_R$ equal to one for~$r\le R$ and zero for~$r\ge2R$. Choose it so that~$|\nabla\chi_R|\le C/R$ and~$\|\nabla\chi_R\|_{L^2}\le C$. On~$A_R=\{R<r<2R\}$ the densities in~\eqref{eq:labelintegrals} are bounded uniformly for large~$R$ on compact time intervals. The advective and magnetic errors in~\eqref{eq:maglaws} satisfy the respective bounds
\begin{equation*}
 C\|v\|_{L^2(A_R)},\qquad
 CR^{-1}\|H\|_\infty\|\Phi_*\|_\infty\|v\|_{L^2}\,.
\end{equation*}
The terms in the energy flux without pressure contribute at most \mbox{$CR^{-1}(\|v\|_\infty+\|H\|_\infty)E_*$}. In the pressure term we subtract the annular mean~$p_{A_R}$, since~$\int v\cdot\nabla\chi_R\,dx=0$. The Poincar\'e constant on~$A_R$ is at most $CR$ by horizontal scaling and periodicity, so
\begin{equation*}
 \left|\int_{A_R}(p-p_{A_R})v\cdot\nabla\chi_R\,dx\right|
 \le C\|\nabla p\|_{L^2(A_R)}\|v\|_{L^2(A_R)}\,.
\end{equation*}
Here~$\nabla p\in L^2$ by the momentum equation and the decay of the background derivatives. Time integration and dominated convergence prove the asserted laws throughout the classical lifespan.
\end{proof}

If~$q=0$, then each~$Q_k$, including the mean form, is positive on nonzero vectors and~$N_0=0$. If~$a$ is also constant, then~$E_*=d$ and the relative energy inequality alone gives~$d(t)\le d(0)$ without a smallness condition.

\subsection{Independent extensions of the magnetic functions}
The identity~\eqref{eq:exactflux} uses the particular extensions of~$\widehat\Phi$ and~$\widehat f$ defined in Sect.~\ref{sec:flux}. For smoother profiles, the quadratic estimate allows us to extend the two functions independently. We also construct the moment tests directly in the variable~$\varphi$.

Assume now that the profiles are~$C^3$, with~\eqref{eq:decay} through order three for the same~$\alpha>1$ if~$R_2=\infty$. Let~$\Phi$ and~$f$ be functions of the magnetic flux, with~$f'$ denoting differentiation in that variable. On~$\psi_0(I)$ prescribe
\begin{equation}\label{eq:independent}
 \Phi(\psi_0(r))=-rq(r),\qquad
 f'(\psi_0(r))=-a_0'(y)-\frac{2w_0(y)(w_0(y)+y w_0'(y))}{a_0(y)}\,.
\end{equation}
Extend $\Phi$ and~$f'$ independently as~$C^3$ and~$C^2$ functions on~$\mathbb R$, respectively, so that both vanish sufficiently far along each added half-line. This is possible by Taylor extension and cutoff in the flux variable since~$d\psi_0/dy=-a_0$ is separated from zero. If~$R_2=\infty$, normalize~$f(\psi_0(r))\to0$ as~$r\to\infty$.

Since~$r\partial_r b\to0$ at the singular ends, the Riesz representative of~$L$ on the radial subspace is a compact perturbation of the identity by Lemma~\ref{le2.1}. Let~$h_1,\ldots,h_{N_0}$ be a~\mbox{$Z$-orthonormal} eigenbasis of its nonpositive spectral subspace. Write the eigenvalues as~${1-1/\lambda_i}$ with~\mbox{$0<\lambda_i\le1$}. By~\eqref{defn-F-r}, regularity at the axis and the decay in~\eqref{eq:decay}, $r^4|\mathfrak F|$ is bounded and tends to zero at each singular end. Thus by~\eqref{eq:hardy} and density, the potential representation in~\eqref{defn-F-r} gives
\begin{equation*}
 \langle Lh_i,x\rangle=(h_i,x)_Z+\int_\Omega\mathfrak Fh_i x\,dx
 \qquad (x\in Z)\,.
\end{equation*}
Since the nonzero modes are orthogonal to~$h_i$ for both forms, the eigenvalue equation gives
\begin{equation}\label{eq:meancoords}
 \int_\Omega\mathfrak F h_i x\,dx=-\lambda_i^{-1}(h_i,x)_Z
 \quad(x\in Z),\qquad 0<\lambda_i\le1\,.
\end{equation}
The radial equations~$-\partial_y^2h_i+\lambda_i\mathfrak F h_i=0$ give~$h_i\in C^2(I_y)$ in~$y$ and hence~$h_i\in C^2(I)$ in~$r$. Fix~$\delta>0$ sufficiently small. For each~$i$, choose~$g_i\in C_c^\infty(I)$ so that for every~$x\in Z$,
\begin{equation*}
 \left|\int_\Omega(\mathfrak Fh_i-g_i)x\,dx\right|\le\delta\|x\|_Z\,.
\end{equation*}
Indeed, we first approximate in the dual of the radial space as in Lemma~\ref{lem:penalty}. The estimate extends to all~$x\in Z$ since the integral depends only on the axial mean of~$x$ and averaging is a contraction on~$Z$. Define~$f_i$ up to an additive constant by~$f_i'(\psi_0(r))=g_i(r)$, extending the derivative by zero outside the equilibrium range.

\begin{corol}\label{cor:extensions}
Under these assumptions, no prior choice of~$\chi_i$ is needed. Theorem~\ref{nonlinearstable} holds with its second condition replaced by conservation of
\begin{equation*}
 \int_\Omega\left[\frac{H_\theta\Phi(\psi)-q\Phi(\psi_0)}r
                      +f(\psi)-f(\psi_0)\right]dx\,,
 \qquad J_i=\int_\Omega[f_i(\psi)-f_i(\psi_0)]\,dx\quad(1\le i\le N_0)\,.
\end{equation*}
The extensions and tests are independent of the initial axial flux.
\end{corol}
\begin{proof}
To obtain~$C^3$ extensions in Sect.~\ref{sec:flux}, we use the Taylor polynomials of~$\log|a_0|$ and~$w_0$ at the finite endpoints. If~$R_2<\infty$, choose the additive constant of~$f$ so that~$f$ and~$\widehat f$ agree at one equilibrium flux value. If~$R_2=\infty$, both tend to zero along~$\psi_0(r)$ as~$r\to\infty$. By~\eqref{eq:compat} and~\eqref{eq:independent}, $D_f=f-\widehat f$ and~$D_\Phi=\Phi-\widehat\Phi$ vanish with their first two derivatives on the equilibrium range. Both functions and their first three derivatives are bounded. On bounded $y$-strips, Taylor's formula gives
\begin{equation*}
 |D_f(\psi)|+|qD_\Phi(\psi)/r|\le C |Z_\varphi|^3,\qquad
 |D_\Phi(\psi)/r|\le C |Z_\varphi|^2\,.
\end{equation*}
When~$R_2=\infty$, the equilibrium flux range is a half-line with endpoint zero. A nonzero difference requires~$\psi$ to leave this range, so~$|\varphi|\ge|\psi_0|\ge c(y-y_1)$ for either sign of~$\epsilon$. Thus~$|Z_\varphi|\ge c'>0$ at large~$y$ wherever a difference is nonzero, and boundedness gives the same estimates. By~\eqref{eq:weightedphi} the change to the magnetic integral is at most
\begin{equation*}
 C\big(\|Z_\varphi\|_{L^3}^3+\|B_\theta\|_{L^2}\|Z_\varphi\|_{L^4}^2\big)=O(d^{3/2})\,.
\end{equation*}
This proves absolute convergence and preserves~\eqref{eq:varC} with the same $\mathcal B$.

For~$R_2=\infty$, the angular term and the scalar term in the first integral of the corollary also admit separate second-order expansions. Indeed, applying~$-a_0^{-1}\partial_y$ to~\eqref{eq:independent} and using~\eqref{eq:decay} gives, for~$0\le j\le3$ and large~$y$,
\begin{equation*}
 y^j |f^{(j)}(\psi_0)|\le C y^{-\alpha},\qquad
 y^j|\Phi^{(j)}(\psi_0)|/r\le C y^{-\alpha/2}\,.
\end{equation*}
For~$j=0$, the bound on~$\Phi$ follows directly from~\eqref{eq:independent}. Using $N_*'=-a_0$ and the normalization at $y=\infty$, we obtain
\begin{equation*}
 f(N_*(y))=\int_y^\infty a_0(s) f'(N_*(s))\,ds=O(y^{-\alpha})\,.
\end{equation*}
These bounds are uniform between $\psi_0$ and~$\psi$ when $|\sigma|\le y/2$. The linear terms are integrable by Cauchy--Schwarz and~$\alpha>1$. The quadratic terms are bounded by~$C(|Z_\varphi|^2+|B_\theta Z_\varphi|)$ and are therefore integrable. Let~$T_j F$ denote the Taylor polynomial of~$F$ at~$\psi_0$ through order $j$, evaluated at~$\psi$. Then
\begin{equation*}
 \left|f(\psi)-T_2f\right|+\left|\frac q r(\Phi(\psi)-T_2\Phi)\right|
      \le C |Z_\varphi|^3,\qquad
 \frac{|\Phi(\psi)-T_1\Phi|}r\le C |Z_\varphi|^2\,.
\end{equation*}
For large~$y$ with~$|\sigma|>y/2$, set~$\delta_\varphi=|\varphi|/y$. By the estimates in the proof of Lemma~\ref{lem:expansion}, we have~${0<c\le\delta_\varphi\le\sqrt6\,|Z_\varphi|}$. Boundedness of~$f,\Phi$ and the preceding derivative bounds control the two left sides respectively by
\begin{equation*}
 C(1+\delta_\varphi+\delta_\varphi^2)\le C'|Z_\varphi|^3,\qquad
 C(1+\delta_\varphi)\le C'|Z_\varphi|^2\,.
\end{equation*}
On bounded strips use Taylor's formula. Pairing~$(\Phi(\psi)-T_1\Phi)/r$ with~$B_\theta$ in~$L^2$ and using~\eqref{eq:weightedphi} gives a total error of order~$d^{3/2}$.

For the tests take~$\chi_i(y)=-a_0(y)g_i(\sqrt{2y})$ on~$I_y$ and extend by zero. Then~$\chi_i\in C_c^1(I_y)$ and
\begin{equation*}
 (f_i\circ N_*)'=\chi_i=j_{\chi_i}',\qquad J_i=\Delta J_{\chi_i}^*\,.
\end{equation*}
On the radial subspace set~$x=-ah$. By~\eqref{eq:congruence} the scalar form in~$x$ equals $\Qzero(h)$ up to the factor $4\pi^2$ in the three-dimensional pairing. The coordinates in~\eqref{eq:meancoords} control the full nonpositive subspace and the complement has a positive gap. Thus, for some $c,L_2>0$,
\begin{equation*}
 \langle L x,x\rangle+
    L_2\sum_i\left|\int_\Omega\mathfrak F h_i x\,dx\right|^2\ge c\|x\|_Z^2\,,
\end{equation*}
with~$L$ as in~\eqref{eq:square}. For small $\delta$, replacing $\mathfrak F h_i$ by~$g_i$ preserves a positive gap. Since multiplication by~$a$ is an isomorphism and
\begin{equation*}
 \int_\Omega g_i x\,dx=4\pi^2\int_{I_y}\chi_i h\,dy\,,
\end{equation*}
we have~\eqref{eq:radgap}. The trace lift and the remaining arguments in the proof of Lemma~\ref{lem:penalty} yield~\eqref{eq:penalty} for the new integrals. The continuity argument in the proof of Theorem~\ref{nonlinearstable} then applies.

Condition~(2) requires conservation only of the integrals formed with the chosen extensions and tests. For classical solutions use the cutoff argument in the proof of Theorem~\ref{nonlinearstable}. On an unbounded cylinder, subtract the equilibrium densities inside the cutoff integrals before sending the cutoff radius to infinity. These subtractions leave the time derivatives unchanged. The densities in the flux terms are bounded for large~$r$, and the differences in the integrals are absolutely integrable.
\end{proof}

Let~$f'\in C_c^2(\mathbb R)$ and~$\Phi\in C_c^3(\mathbb R)$, with~$\Phi(0)=0$ if~$R_1=0$. On a bounded cylinder the maps
\begin{equation*}
 H^1_{mag}\ni\psi\longmapsto f(\psi)\in L^1,\qquad
 H^1_{mag}\ni\psi\longmapsto\Phi(\psi)/r\in L^2
\end{equation*}
are~$C^2$. Indeed~\eqref{eq:weightedphi} and its proof give~$\|u/r\|_{L^6}+\|u\|_{L^6}\le C\|u\|_{H^1_{mag}}$. At the axis~$\Phi(0)=0$ ensures~$\Phi(\psi)/r\in L^2$. For~$j=1,2$ and directions~$u_1,\ldots,u_j\in H^1_{mag}$, the pointwise derivatives are~$f^{(j)}(\psi)\prod_{\ell=1}^j u_\ell$ and~$r^{-1}\Phi^{(j)}(\psi)\prod_{\ell=1}^j u_\ell$. These derivatives are Lipschitz in~$\psi$ in the operator norm by H\"older's inequality with at most three~$L^6$ factors, placing~$1/r$ on~$u_1$. Integrating along line segments gives the Fr\'echet derivatives. Integration of the first map and the~$L^2$ pairing of the second with~$H_\theta$ yield the two~$C^2$ functionals, the latter jointly in~$(H_\theta,\psi)$. This argument extends the calculation in~\cite{LWWrot} to~$f'(0)\ne0$ even when~$R_1=0$ and accounts for the weight~$1/r$.

\newpage
\section*{Declarations}
\begingroup
\small
\setlength{\parindent}{0pt}
\setlength{\parskip}{.25em}

\textbf{Funding.} The author is supported in part by the National Natural Science Foundation of China (Grant No.~12401298), the Hunan Provincial Natural Science Foundation of China (Grant No.~2025JJ60069), and the National Key Research and Development Program of China (Grant No.~2021YFA1002900).

\textbf{Use of generative AI.} OpenAI Codex was used to help develop and check parts of the proofs, locate references, draft and revise the text, and prepare the \LaTeX{} source. The author takes full responsibility for the mathematical content and the manuscript.

\bigskip

\raggedbottom

\end{document}